\documentclass[oneside]{amsart}

\usepackage{amsmath,amssymb,amsfonts}
\DeclareMathOperator*{\argmin}{argmin}
\usepackage{esint, cancel}
\usepackage{amsthm}
\usepackage{mathrsfs}
\usepackage{geometry}
\usepackage{verbatim}
\usepackage{graphicx}
\usepackage{color}

\usepackage[colorlinks=true,urlcolor=blue, citecolor=red,linkcolor=blue,
linktocpage,pdfpagelabels, bookmarksnumbered,bookmarksopen]{hyperref}
\usepackage[hyperpageref]{backref}
\newtheorem{theorem}{Theorem}[section]
\newtheorem{lemma}[theorem]{Lemma}
\newtheorem{proposition}[theorem]{Proposition}
\newtheorem{corollary}[theorem]{Corollary}

\theoremstyle{definition}

\newtheorem{remark}[theorem]{Remark}

\newtheorem*{ack}{Acknowledgments}

\newcommand{\MMM}{\color{black}}

\newcommand{\KKK}{\color{black}}

\numberwithin{equation}{section}


\title{Global existence for aggregation diffusion models with nonlinear  field interactions}

\author[Bozzola]{Francesco Bozzola}
\address[F.\ Bozzola]{Grupo de F\'isica Matem\'atica, Instituto Superior T\'ecnico
	\newline\indent Universidade de Lisboa
	\newline\indent Av. Rovisco Pais, 1049-001 Lisboa, Portugal
}
\email{francesco.bozzola@tecnico.ulisboa.pt}
\author{Edoardo Mainini}
\address[E.\ Mainini]{Dipartimento di Matematica
	\newline\indent
	Politecnico di Milano
	\newline\indent
	Piazza Leonardo da Vinci 32, 20133 Milano, Italy}
\email{edoardo.mainini@polimi.it}

\date{\today}

\usepackage{etoolbox}

\makeatletter

\renewcommand{\tocsection}[3]{%
	\indentlabel{\@ifnotempty{#2}{\bfseries\ignorespaces#1 #2\quad}}\bfseries#3}

\renewcommand{\tocsubsection}[3]{%
	\indentlabel{\@ifnotempty{#2}{\ignorespaces#1 #2\quad}}#3}

\def\@tocline#1#2#3#4#5#6#7{\relax
	\ifnum #1>\c@tocdepth 
	\else
	\par \addpenalty\@secpenalty\addvspace{0.03cm}%
	\begingroup \hyphenpenalty\@M
	\@ifempty{#4}{%
		\@tempdima\csname r@tocindent\number#1\endcsname\relax
	}{%
		\@tempdima#4\relax
	}%
	\parindent\z@ \leftskip#3\relax \advance\leftskip\@tempdima\relax
	\rightskip\@pnumwidth plus4em \parfillskip-\@pnumwidth
	#5\leavevmode\hskip-\@tempdima
	\ifcase #1
	\or\or \hskip 2em \or \hskip 3em \else \hskip 4em \fi%
	#6\nobreak\relax
	\dotfill\hbox to\@pnumwidth{\@tocpagenum{#7}}\par
	\nobreak
	\endgroup
	\fi}

\makeatother

\begin{document}

	\begin{abstract}
		We consider an aggregation-diffusion model in which diffusion is of porous-medium type, while the nonlocal aggregation term features the nonlinear Riesz potential. 
	\MMM	In comparison with classical aggregation models that account for purely pairwise interactions, the choice of a nonlinear aggregation potential allows to model a broader class of interactions, including genuine multibody effects as well as general nonlinear self-generated forces. \KKK
		 If  aggregation does not dominate over diffusion, we prove global existence of solutions of the associated Cauchy problem through the Wasserstein gradient flow approach. We also prove that the quadratic porous medium equation can be obtained as a singular limit.  
	\end{abstract}

	\maketitle

	\tableofcontents

	\section{Introduction}
	
		We consider the following aggregation-diffusion problem
		in space dimension $N\ge 2$
		\begin{equation} \label{ivp}
			\begin{cases}
				\begin{aligned}
					\partial_t \rho &= \Delta \rho^m - \chi\,{\rm div}\left(\rho\,\nabla \mathcal{K}_{s,p}(\rho)\right) \quad &&\mbox{ in } (0, +\infty) \times \mathbb{R}^N,
					\\
					\rho &= \rho^0  \quad &&\mbox{ on } \{0\} \times \mathbb{R}^N,
				\end{aligned}
			\end{cases}
		\end{equation}
		where $\rho^0 \in L^1_+(\mathbb R^N)$ is a density of mass  and  we assume $m\ge 2$ so that the diffusion is of porous medium type.
		Concerning the aggregation term,
		here $\mathcal K_{s,p}$ stands for the {\it nonlinear $(s,p)$ Riesz potential}
		\[\mathcal K_{s,p}(\rho)=(-\Delta)^{-s/2}((-\Delta)^{-s/2}\rho)^{\frac{1}{p-1}}),\qquad\quad 0<sp<N,\;\;1<p<+\infty,\]
		and $\chi >0$ is a constant measuring the aggregation strength. The minus sign appearing in the right hand side of the equation \eqref{ivp} indicates the overall attractive nature of the nonlocal drift term, which tends to concentrate the mass, in contrast to the diffusive term.
		In the case $p=2$, we are reduced to classical Riesz potential, i.e., $\mathcal K_{s,2}(\rho)=(-\Delta)^{-s}\rho$, and \eqref{ivp} is therefore reduced to a classical aggregation-diffusion model of Keller-Segel type, that has been already extensively studied in \cite{CCH, CCH2, CHMV, HMVV, DYY}.
		The specific trait of the model \eqref{ivp} is therefore the presence of a nonlinear aggregation potential, which is not in convolution form, and belongs to a more general framework of nonlinear field  theories for interactions to be discussed below. The model \eqref{ivp}  has been introduced in \cite{boz_main}, where radial stationary states of the dynamics have been analyzed and proved  to correspond to extremals of suitable Hardy-Littlewood-Sobolev inequalities.
		
		A key feature of \eqref{ivp} is the gradient flow structure with respect to the natural free energy functional
		\begin{equation}\label{introenergy}
			\mathcal F_{s,p}(\rho)=\frac1{m-1}\int_{\mathbb R^N}\rho^m-\frac{\chi(p-1)}{p}\int_{\mathbb R^N}\rho\,\mathcal K_{s,p}(\rho).
		\end{equation}
		Indeed, as observed in \cite{boz_main}, the equation \eqref{ivp} can be seen as the gradient flow of $\mathcal F_{s,p}$ in the space of mass densities endowed with the Wasserstein distance coming from optimal transport theory, since \eqref{ivp} has the form of a continuity equation whose velocity vector field is the gradient of the functional derivative of $\mathcal F_{s,p}$, i.e.
		\[
		\frac{\delta \mathcal F_{s,p}}{\delta\rho}=\frac{m}{m-1} \rho^{m-1}-\chi \mathcal K_{s,p}(\rho).
		\] 
		Here, we will fully justify this observation, showing that indeed solutions to  \eqref{ivp} can be constructed as limits of the Jordan-Kinderlehrer-Otto (JKO) scheme \cite{JKO} (i.e., the variational time discretization scheme based on the Wasserstein distance) and satisfy the natural energy dissipation inequality (EDI)
		\begin{equation}\label{edi}
			\mathcal F_{s,p}(\rho(T))+\int_0^T
			\int_{\mathbb R^N}\left|\frac{m}{m-1}\nabla \rho(t)^{m-1}-\chi\nabla \mathcal K_{s,p}(\rho(t))\right|^2\rho(t)\,dx\,dt\le \mathcal F_{s,p}(\rho^0)\qquad\mbox{$\forall \;T\ge0$}.
		\end{equation}
		More precisely, given $\rho^0\in L^1_+(\mathbb R^N)$ a mass density of finite energy,  under suitable assumptions on the parameters $s,p,m$, we are able to construct a global-in-time weak solution to \eqref{ivp}  by means of the JKO scheme, in those regimes in which the aggregation term does not dominate so that blow up in finite time does not occur. We refer to the main result in Theorem \ref{mainth} below.

			\subsection{A nonlinear field theory for interactions}
			In order to motivate the nonlinear model appearing in \eqref{ivp},
			let us start by introducing the  general and conventional form of the nonlocal equation governing the macroscopic dynamics of interacting particles/agents taking into account mutual interaction effects, without including local diffusion terms: 
			\begin{equation}\label{basicinteraction}
				\partial_t\rho=\mathrm{div}(\rho\nabla W\ast\rho)\qquad\mbox{in $(0,+\infty)\times\mathbb R^N$.}
			\end{equation}
			Here, the evolution is governed by a radial convolution kernel $W:\mathbb R^N\to \mathbb R$, accounting for short and long range pairwise particle interactions. This general form of interaction model typically appears in mathematical biology and population dynamics \cite{TB, BT, ME, CFTV, Perth}.
			In this setting, the interaction between the agents at positions $x$ and $y$ is attractive if $w'(|x-y|)>0$ and repulsive if $w'(|x-y|)<0$, where $w$ is the radial profile of $W$. The interaction equation \eqref{basicinteraction} is a continuity equation with a gradient velocity vector field $\mathbf v=-\nabla W\ast\rho$ which is therefore linearly depending on the density of particles $\rho$.

			However, in view of several applications it is convenient to introduce a more general, nonlinear way of modeling interactions.
			If $K:\mathbb R^N\to\mathbb R$ denotes a radial convolution kernel, and $\rho$ denotes the mass density in $\mathbb R^N,$ we may introduce
			the collective interaction field
			\begin{equation}\label{coll}
				u=K\ast\rho,
			\end{equation}
			to which we associate an empirical field energy density $G:\mathbb R\to \mathbb R$ and the corresponding total interaction energy
			\begin{equation}\label{ener}
				\mathcal G(\rho)=\int_{\mathbb R^N}G(u(x))\,dx.
			\end{equation}
			Finally, we introduce the effective interaction potential
			\begin{equation}\label{effe}
				\mathcal V_\rho:=\frac{\partial\mathcal G}{\partial\rho}=K\ast G'(u)=K\ast(G'(K\ast\rho)),
			\end{equation}
			where the radial symmetry of $K$ has been taken into account, and the interaction-driven dynamics is therefore given by the equation  (formally the Wasserstein gradient flow of functional $\mathcal G$)
			\begin{equation}\label{WGF}
				\partial_t\rho=\mathrm{div}(\rho\nabla\mathcal V_\rho),\qquad\mathcal V_\rho=\frac{\partial\mathcal G}{\partial\rho}.
			\end{equation}
			Therefore, in this case the basic ingredients of the model are a radial convolution kernel $K$ and  the empirical energy density $G$, inducing a generally nonlinear dependence of the velocity vector field of the continuity equation from the density $\rho$.

			This modeling appears in blob methods for diffusion and  aggregation models with finite size particles \cite{CB, CKP, BE, CEHT, CEW, HP}. In this context, $K$ represents a regularizing convolution kernel, so that $u=K\ast\rho$ represents a regularized density. For instance starting from the  diffusion equation $\partial_t\rho=\Delta\rho^m$, $m>0$, whose associated energy is $\int_{\mathbb R^N}G(\rho(x))\,dx$ with $G(z)=\tfrac1{m-1}z^m$ if $m\neq 1$ and $G(z)=z\log z$ if $m=1$,  one considers the approximated energy given by \eqref{coll}-\eqref{ener}, which is well defined even for concentrated mass, and the corresponding evolution equation \eqref{WGF}. Therefore, a classical nonlinear diffusion equation can be seen as limit of nonlocal diffusions, as $K\sim \delta_0$.  Even more general models including a nonlinear mobility function (still acting on the regularized density $K\ast\rho$) are considered in \cite{HP}.
			
			Related problems also arise in machine learning, and in particular in variational inference \cite{YZ, LCBBR, LJ, HKDM}, where densities of mixture form $K*\rho$, with $K$ a given  regularizing kernel, typically a Gaussian kernel, are used to approximate a target density $\pi$. A suitable discrepancy between $K*\rho$ and $\pi$ is therefore minimized with respect to the mixing measure $\rho$. A typical choice is the Kullback-Leibler divergence, whose associated energy contains an entropic contribution of the form \eqref{ener},  depending on the mixture density $u=K\ast\rho$, with
			$G(u)=u\log u.
			$
			The minimization problem is approached through steepest-descent algorithms, and through Wasserstein gradient flows \cite{LCBBR, LJ}.

			The modeling paradigm \eqref{coll}-\eqref{ener}-\eqref{effe}-\eqref{WGF} can also be derived from the theory of mean-field games \cite{BC, DHL}. It is shown in \cite{BC}  that it can be indeed deduced from suitable mean field game models by considering  the large interest rate limit, representing less and less rational agents. Mean field game systems as in \cite{BC} feature a coupling function $F$ depending on the position $x$ and the density $\rho$ (accounting for the cost an agent at $x$ assigns to the population distribution $\rho$).   In the case of potential mean field games, the coupling  function takes the form $F(x,\rho)=\frac{\delta\mathcal G}{\delta \rho}(x)$ for some energy $\mathcal G$. If we choose $\mathcal G$ to be given by \eqref{ener}, we obtain the double convolution coupling function $F(x,\rho)=K\ast(G'((K\ast\rho)(x)))$, i.e., $F(x,\rho)=\mathcal V_\rho(x)$, where $\mathcal V_\rho$ is given by  \eqref{effe}. We notice that this is a standard choice of coupling function, see \cite[Example 2.3.1]{CDLL}, see also \cite{CLLP, CP, Graber}.  In this perspective, the model \eqref{coll}-\eqref{ener}-\eqref{effe}-\eqref{WGF} can be described as follows: the individual at position $x$ from the particle density $\rho$ is receiving  information on the full population as some suitable weighted average $u(x)=(K\ast\rho)(x)$ of the surrounding ambient, that is, it reacts to the perceived field $u(x)$. Then, the motion is governed by the response each individual gives to its perception, a nonlinear elaboration $R(u)$ of the input $u$. That is, in the aggregation model agents are less rational because they react to the information according to a prescribed rule. If the response of the individual at position $x$ is  $R(u(x))=G'(u(x))$,  then the dynamics is  governed by  the spatially averaged response $\mathcal V_\rho$ from \eqref{effe}.

			Of course, in the case of a linear response function $G'(u)=u$, i.e., in the case 
			of a quadratic field energy density
			$G(u)=\tfrac12 u^2$, one is reduced to the standard pairwise interaction model \eqref{basicinteraction}, where the radial kernel $W$ is given by $K\ast K$. Generalization to other  field energy densities is especially interesting in the case that $G$ is an integer power nonlinearity
			\[
			G(u)=\frac1q u^q,\qquad\ q\in\mathbb N, \; q\ge 2.
			\] 
			In fact, in this case the total interaction energy models $q$-bodies interactions, since
			\[
			\mathcal G(\rho)=\int_{\mathbb R^N} G(K\ast\rho)\,dx=\frac1q\int_{\mathbb R^N}(K\ast \rho)^q\,dx =\frac1q\int_{(\mathbb R^N)^q}\Phi_q(x_1,\ldots, x_q)\rho(x_1)\ldots\rho(x_q)\,dx_1\ldots dx_q,
			\]
			where 
			\begin{equation}\label{qker}
				\Phi_q(x_1,\ldots x_q):=\int_{\mathbb R^N}\prod_{i=1}^qK(x-x_i)\,dx
			\end{equation}
			is the $q$-body interaction kernel. Thanks to the radial symmetry of $K$, the $q$-body kernel $\Phi_q$ is invariant under permutation of its argument. It is also invariant under the action of the Euclidean group, i.e., $\Phi_q(x_1\ldots x_q)=\Phi_q(Tx_1,\ldots,Tx_n)$ for any transformation $T:\mathbb R^N\to\mathbb R^N$ that preserves distances. For instance, in the case $q=2$ it depends only on $|x_1-x_2|$ and indeed we have $\Phi_2(x_1,x_2)=W(|x_1-x_2|)$ where $W=K\ast K$, and for $q=3$ we have that $\Phi_3$ depends on the three distances $|x_1-x_2|, |x_2-x_3|, |x_1-x_3|$. If $q$ is not an integer, we do not have an interpretation of $\mathcal G$ as a multibody interaction energy, and $\mathcal G$ represent a more general overall nonlinear interaction energy for the density $\rho$, based on the self-generated interaction field $K\ast \rho$.
			
			\subsection{The nonlinear Riesz potential}
			
			In this paper, we choose $K$ to be a Riesz kernel,  setting $K=K_{s/2}$. Here, 
			for $0<s<N$, the Riesz kernel $K_{s/2}$ is defined in $\mathbb R^N$ by  
			\begin{equation} \label{riesz_kernel}
				K_{s/2}(x): = c_{N, s/2}\,|x|^{s-N},\qquad	c_{N, s}: = \pi^{-\frac{N}{2}}\,2^{-2\,s}\,\frac{\Gamma\left(\frac{N}{2}-s\right)}{\Gamma(s)},
			\end{equation}
			This is among the most relevant choices in interaction models with singular kernels. It appears in models of diffusion with fractional potential pressure \cite{CV,LMS}, which is given by \eqref{WGF} with $\mathcal V_\rho=K_{s/2}\ast K_{s/2}\ast\rho=K_s\ast\rho$, thanks to the composition properties of the Riesz kernel. 
			
			Under the general power law $G(u)=\tfrac1q u^q$, the choice $K=K_{s/2}$ gives rise to the total interaction energy
			\[
			\mathcal G(\rho)=\int_{\mathbb R^N} G(K_{s/2}\ast\rho)\,dx=\frac1q\int_{\mathbb R^N}(K_{s/2}\ast\rho)^q\,dx
			\] 
			so that the effective interaction potential is 
			\[
			\mathcal V_\rho=\frac{\delta\mathcal G}{\delta\rho}=K_{s/2}\ast(G'(K_{s/2}\ast\rho))=K_{s/2}\ast((K_{s/2}\ast\rho)^{q-1}).
			\]
			That is, $\mathcal V_\rho$ is the nonlinear Riesz potential, appearing in nonlinear potential theory \cite{MH,AH}. It  has been introduced by \cite{MH} and it is defined for $0<sp<N$, $1<p<+\infty$, as 
			\begin{equation}\label{nonlinear_riesz}
				\mathcal K_{s,p}(\rho)=K_{s/2}\ast((K_{s/2}\ast\rho)^{q-1}), \qquad q=\frac{p}{p-1}
			\end{equation}
			The total interaction energy can be therefore expressed as
			\[
			\mathcal G(\rho)=\frac1q\int_{\mathbb R^N}(K_{s/2}\ast\rho)^q\,dx=\frac1q\int_{\mathbb R^N}\rho\,\mathcal K_{s,p}(\rho)\,dx.
			\] 
			If $q=p=2$, we have $\mathcal K_{s,2}(\rho)=K_s\ast\rho$ and we are reduced to the standard pairwise interaction model $\partial_t \rho=\mathrm{div}(\rho\nabla K_s\ast\rho)$, with the classical energy functional
			\[
			\mathcal G(\rho)=\frac12\int_{\mathbb R^N}(K_{s/2}\ast\rho)^2\,dx=\frac12\int_{\mathbb R^N}\int_{\mathbb R^N}K_s(x-y)\rho(x)\rho(y)\,dx\,dy.
			\]
			If $q\ge 2$ is an integer, the $(s,p)$ energy  is a genuine $q$-body interaction energy with $q$-body kernel $\Phi_q$ given by \eqref{qker}, with $K=K_{s/2}$. While $\Phi_2(x_1,x_2)=K_s(x_1-x_2)$, due to the composition properties of the Riesz kernel, for integer $q\ge 3$ in general there is no closed explicit expression of $\Phi_q$. However, there is a remarkable exception: if $q=3$ and $3s=N$, by the star-triangle identity we can explicitly identify $\Phi_3$ as a function of the three distances. Indeed, for $3s=N,$ the star-triangle identity \cite{S} reads
			\[
			c_{N,s/2}^3\int_{\mathbb R^N}|x-x_1|^{s-N}|x-x_2|^{s-N}|x-x_3|^{s-N}\,dx=\frac{(2\pi)^{-3s}}{|x_1-x_2|^s|x_1-x_3|^s|x_2-x_3|^s},
			\]
			so that 
			\[\begin{aligned}
				\mathcal G(\rho)&=\frac13\int_{\mathbb R^N}(K_{s/2}\ast\rho)^3\,dx=\frac13\int_{\mathbb R^N}\int_{\mathbb R^N}\int_{\mathbb R^N}\Phi_3(x_1,x_2,x_3)\rho(x_1)\rho(x_2)\rho(x_3)\,dx_1\,dx_2\,dx_3\\
				&=\frac{(2\pi)^{-3s}}{3}\int_{\mathbb R^N}\int_{\mathbb R^N}\int_{\mathbb R^N}\frac{\rho(x_1)\rho(x_2)\rho(x_3)}{|x_1-x_2|^s|x_1-x_3|^s|x_2-x_3|^s}\,dx_1\,dx_2\,dx_3.
			\end{aligned}\]
			For $N=3$ and thus $s=1$, we obtain the three body kernel $\Phi_3(x_1,x_2,x_3)=|x_1-x_2|^{-1}|x_1-x_3|^{-1}|x_2-x_3|^{-1}$. This kernel has also been considered in gravitational physics in the study of the three-body problem, see \cite{BHF1,BHF2, SAAM}
			
			\subsection{Aggregation vs diffusion}
			Aggregation-diffusion models combine nonlocal interactions with local diffusion effects. The nonlocal interaction is typically attractive and it is in competition with the localized repulsion  of the diffusive process. 
			A paramount example is the Patlak-Keller-Segel chemotaxis model \cite{P, KS, KS2,N, H, H2, JL, BDP}, which in its standard form reads 
			\[
			\partial_t\rho=\Delta\rho^m-\mathrm{div}(\rho \nabla K_1\ast\rho).
			\]
			Here, in view of the radial monotonicity of $K_1$, the minus sign in front of the last term indicates that it is modeling attraction effects, and the choice of $K_s$ with $s=1$ reduces the Riesz potential to the Newtonian potential (which has to be understood as the logarithmic potential in dimension $2$).
			In dimension $N=3$ this model is also known as the Smoluchowski model and appears in gravitational physics \cite{C0,CLL,CM}.
			For the case of $K_s$ with general $0<s<1$, this model has been also extensively investigated as already mentioned \cite{CCH, CCH2, CHMV, HMVV, DYY}.

			Even in this context, we include the more general interaction modeling with nonlinear Riesz kernel thus ending up with the equation
			\[
			\partial_t\rho=\Delta\rho^m-\mathrm{div}(\rho \nabla \mathcal K_{s,p}(\rho)),
			\]
			and the free energy is given by \eqref{introenergy}, i.e.,
			\begin{equation*}
				\mathcal{F}_{s,p}(\rho) = \frac{1}{m-1} \int_{\mathbb{R}^N} \rho^m - \frac\chi{q}\,\int_{\mathbb R^N}(K_{s/2}\ast\rho)^{q},\qquad q=p'=\frac{p}{p-1}.
			\end{equation*}
			This is a homogeneous functional, satisfying for $\rho^\lambda(x):=\lambda^N\rho(\lambda x)$
			$$\mathcal F_{s,p}(\rho^\lambda)=\frac{\lambda^{N\,(m-1)}}{m-1}\,\int_{\mathbb R^N}\rho^m - \lambda^{N\,(m_c-1)}\,\frac{\chi}{q}\,\int_{\mathbb R^N}(K_{s/2} \ast \rho)^{q},$$
			\begin{equation*}\label{mcintro}
				{\mbox{where}\qquad m_c:=q-\frac{s\,q}{N}\quad\mbox{is the critical  exponent}}
			\end{equation*}
			and therefore following \cite{boz_main} we may identify the three regimes
			\begin{itemize}
				\item $m>m_c$: diffusion dominated regime
				\item $m=m_c$: fair competition regime (critical mass $M_c$ appears)
				\item $m<m_c$: aggregation dominated regime
			\end{itemize}
			
			For instance, in the case $p'=3$, $3s=N=3$, by the star-triangle identity we obtain the model energy
			\begin{equation}\label{modelenergy}
				\mathcal F_{1,\tfrac32}(\rho)=\frac1{m-1}\int_{\mathbb R^3}\rho^m-\frac\chi{24\pi^3}\int_{\mathbb R^3}\int_{\mathbb R^3}\int_{\mathbb R^3}\frac{\rho(x_1)\rho(x_2)\rho(x_3)}{|x_1-x_2||x_1-x_3||x_2-x_3|}\,dx_1\,dx_2\,dx_3,
			\end{equation}
			in which case we have $m_c=2$. 
				
			\subsection{Main results}
			In our main result, the parameters $m,s,p,N$ will be required to satisfy one of the following three sets of restrictions. Also we always assume $N\ge 2$ without further mention.
			
			\MMM
			
			\begin{equation}\label{A1}\tag{${\bf{A1}}$}\begin{aligned}
					&0<s<1,\quad 0<sp<N, \quad2\le m<\frac{2-s}{1-s},\\ 
					&2\le p<p_0(m,s,N):=2+\frac{2s(N-s)(m-1)-N(m-2+s)}{2(1-s)(N-s)(m-1)+N(m-2+s)}.
				\end{aligned}
			\end{equation}
			\KKK	
			\MMM
			\begin{equation}\label{A2}\tag{${\bf{A2}}$}\begin{aligned}
					&1/2\le s\le1,\quad 1<p<2,\quad m > N/s,\quad m\ge m_c\quad\mbox{(with $M<M_c$ if $m=m_c$)}.\\ 
				\end{aligned}
			\end{equation}
			\begin{equation}\label{A3}\tag{${\bf{A3}}$}\begin{aligned}
					&1/2\le s<1,\quad 0<sp<N,\quad m\ge2,\\ 
					&2\le p\le p_1(s,N):=2+\frac{(2s-1)(N-2s)}{N-2s+2s^2}\quad\mbox{(with $p<p_1(s,N)$ if $s>1/2$)}.\\
					\end{aligned}
				\end{equation}
					Several remarks about the above conditions are worth.
					First of all, under \eqref{A1} and \eqref{A3} we automatically have $m>m_c$.
					Moreover, \eqref{A3} is a variant of \eqref{A1}, in which we do not impose any upper bound on $m$, at the expense of requiring $s\ge 1/2$. Both assumptions are quite restrictive on $p$, because they both imply $p<3-2s/N$.  In dimension $N\ge 3$ we can replace the condition $p<p_0(m,s,N)$ in \eqref{A1} with the following stronger assumption which does not depend on $m$:
					\[
					2\le p<2+\frac{s^2(N-2)}{2(1-s)(N-s)+Ns(2-s)}.
					\]	
					Assumption \eqref{A2} allows for integer values of $q=p'\ge 3$, coinciding with the interpretation of the global interaction energy as a $q$-body interaction energy. For instance setting $p=3/2$, so that $q=p'=3$, assumption \eqref{A2} covers the explicit three-body interaction energies obtained with the star-triangle identity, in the cases $N=2$, $N=3$. Indeed, the star-triangle identity applies when $3s=N$, therefore we can consider $s=2/3$, $N=2$, and we can also consider $s=1$, $N=3$ thus covering the model energy \eqref{modelenergy} at least if $m>3$. 
					We also notice that if $N/s< m_c$, assumption \eqref{A2}  allows for the fair competition regime, in which case the assumption $M<M_c$ guarantees that functional $\mathcal F_{s,p}$ is bounded from below and global existence of solutions to \eqref{ivp} is still expected. The value of the critical mass $M_c$ has been identified in \cite{boz_main} and is related to the best constant of suitable Hardy-Littlewood-Sobolev inequalities as shown therein. 
					We stress that  we do not claim sharpness of the conditions \eqref{A1}-\eqref{A2}-\eqref{A3}, and the main theorem below is expected to hold under more general ranges of parameters.

					\KKK
						
					The strategy we adopt in order to construct weak solutions to \eqref{ivp} is based on the JKO scheme.
					We introduce the set of centered mass densities in $L^m(\mathbb R^N)$ with total mass $M>0$ 
					\begin{equation*}
						\mathcal{Y}_{M} := \left\{\rho \in L^1_{+}(\mathbb{R}^N) \cap L^m(\mathbb{R}^N) : \int_{\mathbb{R}^N}\rho(x)\,dx = M, \int_{\mathbb{R}^N} x\,\rho(x)\,dx = 0\right\},
					\end{equation*} 
					and the corresponding subset of mass densities with finite second moment
				\begin{equation*}
					\mathcal{Y}_{M, 2} := \left\{\rho \in \mathcal Y_M: \int_{\mathbb{R}^N} |x|^2\,\rho(x)\,dx < \infty\right\}.
				\end{equation*}
				Given $\tau > 0$ and $\rho^0 \in \mathcal{Y}_{M, 2}$, we let recursively
				\begin{equation} \label{min_ricorsione0}
					\rho_\tau^0:=\rho^0,\qquad\qquad\quad		\rho_{\tau}^{k} \in \argmin_{\rho \in \mathcal{Y}_{M, 2}}\left(\mathcal{F}_{s,p}(\rho) +\frac{1}{2\,\tau}\,W_2^2(\rho, \rho_{\tau}^{k-1})\right) \quad \mbox{ for } k\ge 1,
				\end{equation}  
				\MMM	Given any sequence $(\rho_\tau^k)_{k\in\mathbb N}$ satisfying \eqref{min_ricorsione0} we define the corresponding  piecewise constant interpolation, \MMM which we call a discrete solution, as \KKK
				\begin{equation} \label{piecwise_constant_minimizer0}
					\rho_{\tau}(t) := \rho_{\tau}^{\lceil t/\tau \rceil} \quad \mbox{ for } t \ge 0,\qquad\mbox{where $\lceil t/\tau \rceil = \min\left\{h \in \mathbb{Z} : h \ge t/\tau \right\}$.}
				\end{equation}
				
				\MMM
				Before stating the main result,	we recall that a curve $[0,+\infty]\ni t\mapsto \rho(t)\in\mathcal Y_{M,2}$ is narrowly continuous if the map $t\mapsto \int_{\mathbb R^N}\psi(x)\,\rho(t,x)\,dx$ is continuous on $[0,+\infty)$ for every bounded continuous function $\psi:\mathbb R^N\to\mathbb R$. The limit curves of the JKO scheme, i.e., curves $t\mapsto\rho(t)$ obtained as limits of piecewise constant curves \eqref{piecwise_constant_minimizer0} as $\tau\to0$ along some suitable vanishing sequence, will naturally be narrowly continuous. In fact, they also belong to $AC^2_{loc}([0,+\infty);W_2)$, i.e.,   such that $W_2(\rho(t_1),\rho(t_2))\le\int_{t_1}^{t_2}g(t)\,dt$ for every $0\le t_1<t_2<+\infty$, for some suitable $g\in L^2_{loc}([0,+\infty))$.

				\begin{theorem}\label{mainth}
					Assume that at least one of the three hypotheses \eqref{A1}, \eqref{A2},  \eqref{A3} holds. Let $\rho^0 \in \mathcal{Y}_{M,2}$. Then,	for every $\tau > 0$, there exists a sequence $(\rho_{\tau}^k)_{k \in \mathbb{N}}$ satisfying \eqref{min_ricorsione0}. Moreover, 
					for every vanishing sequence $(\tau_n)_{n \in \mathbb{N}}$ of positive numbers and corresponding discrete solutions $\rho_{\tau_n}$  given by \eqref{min_ricorsione0}-\eqref{piecwise_constant_minimizer0}, there exist a subsequence $(\tau_{n_j})_{j\in\mathbb N}$ and  $\rho \in AC^2_{loc}([0,+\infty);W_2)\cap L^\infty((0, +\infty); L^m(\mathbb{R}^N))$ such that	\vskip.2cm \noindent	
					\begin{itemize}
						\item[{\bf (i)}] $\rho_{\tau_{n_j}}(t)$ converge to $\rho(t)$ narrowly and weakly in $L^m(\mathbb R^N)$, for every $t\ge 0$;\vskip.2cm \noindent
						\item[{\bf (ii)}] $\rho_{\tau_{n_j}} \to \rho \mbox{ strongly in } L^2((0, T) \times \mathbb{R}^N)$, for every $T>0$;\vskip.2cm \noindent
						\item[{\bf (iii)}] $\mathcal K_{s,p}(\rho_{\tau_{n_j}})\to\mathcal K_{s,p}(\rho)\mbox{ strongly in } L^{\frac{Np}{N-sp}}((0,T)\times\mathbb R^N$), for every $T>0$;\vskip.2cm \noindent
						\item[{\bf (iv)}] $\nabla \rho_{\tau_{n_j}}^{m-1}\rightharpoonup \nabla\rho^{m-1}\mbox{ weakly in } L^2((0, T) \times \mathbb{R}^N)$, for every $T>0$;\vskip.2cm \noindent
						\item[{\bf (v)}] $\nabla \mathcal K_{s,p}(\rho_{\tau_{n_j}})\rightharpoonup \nabla \mathcal K_{s,p}(\rho)\mbox { weakly in } L^2((0, T) \times \mathbb{R}^N)$, for every $T>0$;\vskip.2cm \noindent
						\item[{\bf (vi)}] $\rho$ is a weak solution to \eqref{ivp} in the sense that $\rho(0)=\rho^0$, and
						for every $\varphi \in C^\infty_0(\mathbb{R}^N)$ and $\eta \in C^\infty_0((0, +\infty))$, we have
						\begin{equation*} 
							\int_{0}^{+\infty}\int_{\mathbb{R}^N}  \eta'(t)\varphi(x)\,\rho(t, x)\,dx\,dt = \int_{0}^{+\infty}\int_{\mathbb{R}^N} \eta(t)\,\nabla \varphi(x) \cdot v(t, x)\,\rho(t, x)\,dx\,dt,
						\end{equation*}
						where we have  set 
						$
						v := \frac{m}{m-1}\,\nabla \rho^{m-1} - \chi\,\nabla \mathcal{K}_{s,p}(\rho);
						$ \vskip.2cm \noindent
						\item[{\bf (vii)}] under assumptions \eqref{A2} or \eqref{A3}, $\rho$ satisfies the energy dissipation inequality \eqref{edi}.
					\end{itemize}
				\end{theorem}

			The result of Theorem \ref{mainth} widely generalizes the ones by \cite{HMVV}. Even in the linear potential case $p=2$, in the setting of \eqref{A1} we are able to treat the case $0<s<1/2$ that was not considered in \cite{HMVV}. The main new ingredients towards the proof of our main theorem are suitable gradient estimates for the nonlinear Riesz potential that will be obtained in Section \ref{sectiongradient} and that may have some interest by their own. Furthermore, in order to write a time discretized version of the equation in a suitable form (see Subsection \ref{elsub} below), it will be natural to work in the framework of the distributional theory of fractional operators, recently investigated in \cite{BCCS, ComiStefani-asym, ComiStefani, ComiStefani2, ShiehSpectorI}.  
			
			A full description of the radial stationary solutions of the dynamics have been pursued in our recent contribution \cite{boz_main}, where it is shown that radial stationary states correspond to extremals of suitable Hardy-Littlewood-Sobolev inequalities, up to rescaling. It is an open problem to prove that such radial stationary states characterize the long time asymptotics of the dynamics, in the diffusion dominated regime. To the best of our knowledge, such a result 	has been proven only in the case $s=1, N=2, p=2,m>1$, that is, for the classical two-dimensional Keller-Segel model with logarithmic pairwise interaction potential and superlinear diffusion, see \cite{CHVY}. We also leave the validity of the energy dissipation inequality \eqref{edi} under assumption \eqref{A1} as an open problem.

			We next include a result about the convergence of solutions, as $s\to 0$, to the solution of the quadratic porous medium equation, in the case $p=m=2$.
				\begin{theorem} \label{cor:main}
				Let $0 < \chi < 2$,  $m = p =2$  and let $\rho^0 \in \mathcal{Y}_{M, 2}$. For every $s\in (0, 1/2)$, let $\rho_s$  be a weak solution to \eqref{ivp}, as provided by {\rm Theorem \ref{mainth}}. Then $\rho_s\to \rho$ strongly in $L^2_{loc}([0, +\infty); L^2(\mathbb{R}^N))$ as $s\to0$, where $\rho$ is the unique $L^2_{loc}([0, +\infty); L^2(\mathbb{R}^N))$ function that is narrowly continuous on $[0,+\infty)$ with values in $\mathcal Y_{M,2}$, that satisfies the initial condition $\rho(0)=\rho^0$ and that solves  the porous medium equation $\partial_t\rho=(1-\frac\chi2)\Delta\rho^2$ in the sense of distributions on $(0,+\infty)\times\mathbb R^N$. \end{theorem}
			Concerning the limiting behavior as $s\to0$, our result in Theorem \ref{cor:main} extends the one of \cite{HMVV} to the case $m=2$, however it is still an open problem to understand the  behavior of solutions as $s\to0$ in the case that $\chi>2$ so that the limit equation is formally a backward porous medium equation.\\
			
			\textbf{Plan of the paper}. Section \ref{note} provides basic definitions of functional spaces, basic properties of Riesz potentials, and several preliminary lemmas. Section \ref{sectiongradient} is devoted to suitable gradient estimates  for the nonlinear $(s,p)$ Riesz potential that will be crucial for the proof of the main results. In Section \ref{section:JKO} we investigate the main properties of the JKO scheme applied to functional $\mathcal F_{s,p}.$ Section \ref{section:proof} includes the main convergence theorem for the JKO scheme, allowing to obtain the proof of the main results. 
			
			\KKK
			\section{Preliminaries}\label{note}
			\subsection{Notation and main definitions} 
			
			$\mbox{}$	
			
			{\it Functional spaces.}
			Let $\Omega \subseteq \mathbb{R}^N$ be an open set and let $1 \le p \le \infty$. The standard Lebesgue and Sobolev spaces will be denoted by $L^p(\Omega)$ and $W^{1,p}(\Omega)$, respectively. When $\Omega = \mathbb{R}^N$, we use the shortcut notation $\|\cdot\|_p$ in place of $\|\cdot\|_{L^p(\mathbb{R}^N)}$. 
			
			If $0 < s <1$ and $1\le p<+\infty$, the fractional Sobolev space is 
			\begin{equation*}
				W^{s,p}(\Omega) = \left\{u \in L^p(\Omega)\,:\, [u]_{W^{s,p}(\Omega)} < +\infty\right\}, \mbox{ with } [u]_{W^{s,p}(\Omega)} := \left(\iint_{\Omega\times \Omega}\frac{|u(x) - u(y)|^p}{|x-y|^{N+s\,p}}\,dx\,dy\right)^{\frac{1}{p}},
			\end{equation*}
			and the last quantity is the $(s,p)-$Gagliardo-Slobodecki\u{\i} seminorm.
			When $1 < s < 2$, we set 
			\begin{equation*}
				W^{s, p}(\Omega) = \left\{u \in L^p(\Omega)\,:\,\nabla \varphi \in L^p(\Omega) \mbox{ and } [\nabla \varphi]_{W^{1-s, p}(\Omega)} < +\infty\right\}.
			\end{equation*}
			If $\Omega = \mathbb{R}^N$, again we use the shortcut notation $[u]_{s,p} := [u]_{W^{s,p}(\mathbb{R}^N)}$.
			
			In this paper, we adopt the definitions given in \cite{Leoni_fractional} for the {\it homogeneous Sobolev spaces}: for $1\le p<+\infty$ we let  
			\MMM  \[\begin{aligned}
				&\dot{W}^{1,p}(\mathbb R^N):= \left\{u \in L^p_{\rm loc}(\mathbb R^N)\,:\, \nabla u \in L^p(\mathbb R^N)\right\},\\
				& \dot{W}^{s,p}(\mathbb R^N):=\left\{u \in L^p_{\rm loc}(\mathbb R^N)\,:\, [u]_{s,p}< \infty\right\}\qquad\mbox{ if $0<s<1$,}\\
				& \dot W^{s,p}(\mathbb R^N):=\left\{u\in W^{1,p}_{loc}(\mathbb R^N): [u]_{s-1,p}<+\infty\right\}\qquad\mbox{ if $1<s<2$.}
			\end{aligned}\]
			where $\nabla$ stands for the distributional gradient. 
			For $s= 0$, we adopt the convention $W^{0,p}(\mathbb R^N):= \dot{W}^{0,p}(\mathbb R^N) := L^p(\mathbb R^N)$.  \MMM
			
			For $0<s<1$, $1\le p<+\infty$ and $1\le q<+\infty$, the Besov space $B^{s}_{p,q}(\mathbb R^N)$ is defined as the set of all $L^p(\mathbb R^N)$ functions $f$ such that 
			\begin{equation}\label{besovnorm}
				\|f\|_{B^s_{p,q}(\mathbb{R}^N)}:=\|f\|_{L^p(\mathbb{R}^N)}
				+
				\left(\int_{\mathbb{R}^N}\frac{\left(\int_{\mathbb{R}^N}|f(x+h)-f(x)|^p\,dx\right)^{q/p}}{|h|^{N+sq}}\,dh\right)^{1/q}<+\infty.
			\end{equation}
			\KKK
			
			{\it Fractional operators.}
			We denote with $\mathcal{S}(\mathbb{R}^N)$ the space of rapidly decreasing functions on $\mathbb{R}^N$ and with $\mathcal{S}'(\mathbb{R}^N)$ its dual, namely the space of tempered distributions. For $u \in \mathcal{S}(\mathbb{R}^N)$, the Fourier transform and the inverse Fourier transform are given by $\mathcal{F}(u)(\xi) = \widehat{u}(\xi) := \int_{\mathbb{R}^N} e^{-i\,x\,\cdot\,\xi} u(x)\,dx$ and $\mathcal{F}^{-1}(u)(\xi) :=(2\pi)^{-N}\mathcal F(u)(-\xi)$, respectively. Both $\mathcal{F}$ and $\mathcal{F}^{-1}$ extend to isomorphisms of $\mathcal{S}'(\mathbb{R}^N)$ onto itself, see \cite{Leoni, Taheri1}.
			\par 
			
			\MMM For $s>0$\KKK, the {\it $s-$fractional Laplacian} is the operator given by $$\widehat{(-\Delta)^s u}(\xi) := |\xi|^{2\,s}\,\widehat{u}(\xi),\qquad u \in \mathcal{S}(\mathbb{R}^N).$$ This operator can be extended on a subspace of $\mathcal{S}'(\mathbb{R}^N)$ containing the spaces $L^q(\mathbb{R}^N)$, for $1 \le q \le \infty$, for details see \cite[Chapter 14]{Leoni_fractional} and the references therein. 
			We also recall that, by Plancherel identities, we have
			\begin{equation*} \label{fondamentale}
				\|\nabla u\|_2 = \|(-\Delta)^{\frac{1}{2}} u\|_2, \quad \mbox{ for } u \in W^{1,2}(\mathbb{R}^N),
			\end{equation*}
			and \MMM for $0<s<1$\KKK
			\begin{equation} \label{din-pal-val}
				[u]^2_{s,2} = \iint_{\mathbb{R}^N \times \mathbb{R}^N} \frac{|u(x) - u(y)|^2}{|x-y|^{N+2\,s}}\,dx\,dy = \frac{2}{\gamma_{N, s}}\,\|(-\Delta)^{\frac{s}{2}} u\|^2_{2}, \quad \mbox{ for } u \in W^{s,2}(\mathbb{R}^N)
			\end{equation}
			where 
			\begin{equation*}
				\gamma_{N, s} = \left(\int_{\mathbb{R}^N} \frac{1-\cos(x_N)}{|x|^{N+2\,s}}\,dx\right)^{-1}=\pi^{-\frac{N}{2}}\,2^{2\,s}\,s\,\frac{\Gamma\left(\frac{N+2s}{2}\right)}{\Gamma(1-s)}.
			\end{equation*}
			see for instance \cite{DiNPalVal, Gar, Leoni_fractional}. In particular $\gamma_{N, s} \sim s$ as $s \searrow 0$. 
			
			For $0<s<1$, $\nabla^s$ will denote the {\it weak s-fractional gradient}, see \cite{BCCS, ComiStefani, ComiStefani-asym, ComiStefani2, ShiehSpectorI} and  references therein, given by	\begin{equation*}
		\widehat{\nabla^s f}(\xi) = i\,\xi\,|\xi|^{s-1}\,\widehat{f}(\xi),\qquad f\in\mathcal S(\mathbb R^N), 
	\end{equation*}
	while the  {\it weak s-fractional divergence} for vector valued functions will be denoted by ${\rm div}^s$ and it can be defined in a similar way as
	$$\mathrm{div}^s g=i|\xi|^{s-1}\xi\cdot\hat g(\xi),\qquad g\in\mathcal S(\mathbb R^N;\mathbb R^N).$$
	In particular we have $\mathrm{div}^s\nabla^s f=-(-\Delta)^s f$ and 
	\[
	\int_{\mathbb R^N} f\mathrm{div}^sg=-\int_{\mathbb R^N}g\cdot\nabla^sf.
	\]
	The following Leibniz rule for the distributional divergence holds, see \cite[Lemma 2.7]{ComiStefani}, \cite[Theorem 1.2]{ComiStefani2},
	\begin{equation}\label{sleib}
		\mathrm{div}^s(fg)=f\mathrm{div}^sg+g\cdot\nabla^s f+\mathrm{div}_{NL}^s(f,g),\qquad f\in\mathcal S(\mathbb R^N),\;g\in \mathcal S(\mathbb R^N;\mathbb R^N),
	\end{equation}
	where the nonlocal divergence is defined for every $x\in\mathbb R^N$ as
	\begin{equation}\label{divNL}
		\mathrm{div}^s_{NL}(f,g)(x):=(N+s-1)c_{N, (1-s)/2}\int_{\mathbb R^N}\frac{(y-x)\cdot (g(y)-g(x))(f(y)-f(x))}{|x-y|^{N+s+1}}\,dy.
	\end{equation}

	{\it Riesz potentials.}
	For $0<s<N$, the {\it Riesz kernel} $K_{s/2}$ is defined by \eqref{riesz_kernel}. Equivalently, in terms of Fourier transform	 $\widehat{K}_s(\xi) = |\xi|^{-s}$.  The limiting behavior of the normalization constant $c_{N,s}$ is given by 
	$	c_{N,s} \sim s, \quad \mbox{ as } s \searrow 0.  $
	A fundamental property of Riesz potentials is given by the Hardy-Littlewood-Sobolev theorem, see for instance \cite[Chapter V]{Steinbook}: 
	if $0<s<N$, $1< r<N/s$ and $f\in L^{r}(\mathbb R^N)$, then  $K_{s/2}\ast f\in L^{r_s^*}(\mathbb R^N)$ with
	\begin{equation}\label{hardy}
		\|K_{s/2}\ast f\|_{{r_s^*}}\le\overline H_{N,s,r}\|f\|_{r},
	\end{equation}	
	where $\overline{H}_{N,s,r}$ is a suitable constant, only depending on $N,s,r$, and where our notation  for the Sobolev critical exponents is the following
	\begin{equation*}
		p^*_s := \begin{cases}
			N\,p/(N-s\,p), \quad &\mbox{ if } s\,p < N,\\
			+\infty, \quad &\mbox{ if } s\,p \ge N,
		\end{cases}\qquad\qquad\qquad \mbox{for $1\le p<+\infty$}.
	\end{equation*}
	The operator $\nabla^s$ can be defined in terms of Riesz potentials, as we have indeed for $0<s<1$
	\begin{equation} \label{weak_grad}
		\nabla^s f =  \nabla\,(K_{(1-s)/2}*f), \qquad f\in \mathcal S(\mathbb R^N).
	\end{equation}
	\KKK
	
	For $1<p<+\infty$ and $0<sp<N$, the nonlinear Riesz potential of $\rho\in\mathcal S(\mathbb R^N)$ is defined by \eqref{nonlinear_riesz}.
	For $p=2$, by classical composition formula for Riesz kernels (see \cite[formula (1.1.3)]{Landkof}), we get that $\mathcal{K}_{s,2}(\rho)$ coincides with the  {Riesz potential} $K_s\ast\rho$, see for instance \cite[Chapter V]{Steinbook}, \cite[Section 14.2]{Leoni_fractional} or also \cite{Taheri1}.

		\subsection{Some basic properties}
		
		Several preliminary lemmas are gathered here. The first one is a standard continuity property of the superposition with Lispchitz functions for fractional Sobolev functions.
		\begin{proposition} \label{prop:nemitski}
			Let $1 \le q < \infty$, $0 < \sigma < 1$ and let $\Omega \subseteq \mathbb{R}^N$ be an open set. Let $f : \mathbb{R} \to \mathbb{R}$ be a Lipschitz function and we further assume that $f(0)=0$, when $\Omega$ has infinite measure. Then the operator $u \mapsto f \circ u$ maps continuously $W^{\sigma, q}(\Omega)$ into itself.
		\end{proposition}
		\begin{proof}
			By \cite[Theorem 6.27]{Leoni_fractional}, we have $f \circ u \in W^{\sigma, q}(\Omega)$ for every $u \in W^{\sigma, q}(\Omega)$. We want to prove that given a sequence $(u_n)_{n \in \mathbb{N}} \subseteq W^{\sigma, q}(\Omega)$ and $u \in W^{\sigma, q}(\Omega)$ such that 
			\begin{equation} \label{conv_sequence}
				\lim_{n \to \infty}\|u_n-u\|_{L^q(\Omega)} = 0,\qquad \lim_{n \to \infty} \left[u_n-u\right]_{W^{\sigma, q}(\Omega)} = 0, 
			\end{equation} 
			then 
			\begin{equation} \label{conv-sob}
				\lim_{n \to \infty} \|f(u_n) - f(u)\|_{L^q(\Omega)} = 0, \qquad \lim_{n \to \infty} \left[f(u_n)-f(u)\right]_{W^{\sigma, q}(\Omega)} = 0. 
			\end{equation}
			The first convergence in \eqref{conv-sob} is a simple consequence of the Lipschitzianity of $f$, we only deal with the second convergence. For simplicity, we set 
			\begin{equation*}
				w(x,y):=\frac{f(u(x)) - f(u(y))}{|x-y|^{\frac{N}{q} + \sigma}}, \qquad w_n(x, y):= \frac{f(u_n(x)) - f(u_n(y))}{|x-y|^{\frac{N}{q}+\sigma}}, \quad n \in \mathbb{N}.
			\end{equation*}
			By contradiction, assume that there exists $\varepsilon_0 > 0$ and a subsequence $(f(u_{n_k}))_{k \in \mathbb{N}}$ such that 
			\begin{equation} \label{contro}
				\left[f(u_{n_k}) - f(u)\right]_{W^{\sigma, q}(\Omega)} \ge \varepsilon_0, \quad \mbox{ for all } k \in \mathbb{N}.
			\end{equation}
			In light of \eqref{conv_sequence}, we can extract a subsequence of $(u_{n_k})_{k \in \mathbb{N}}$, say $(u_{n_{k_h}})_{h \in \mathbb{N}}$, which converges almost everywhere to $u$. In particular, by the continuity of $f$, we get 
			\begin{equation*}
				\quad w_{n_{k_h}} \longrightarrow w \quad \mbox{ a.e. in } \Omega \times \Omega.
			\end{equation*}
			Moreover, by (a generalized version of) the Lebesgue's Dominated Convergence Theorem (see \cite[Theorem 10.1c]{DiB}), we obtain
			\begin{equation*} \label{dib}
				\lim_{h \to \infty}\|w_{n_{k_h}}\|_{L^q(\Omega \times \Omega)} = \|w\|_{L^q(\Omega \times \Omega)}, \quad \mbox{ i.e.} \quad \lim_{h \to \infty} [f(u_{n_{k_h}})]_{W^{\sigma, q}(\Omega)} = [f(u)]_{W^{\sigma, q}(\Omega)}.
			\end{equation*} 
			By spending the last two information, we are in position to infer, by a classical result of Real Analysis (see for instance \cite[Exercise (13.49)]{HewStro} or also \cite[Exercise 4.17]{Bre}), that  
			\begin{equation*}
				\lim_{h \to \infty} \|w_{n_{k_h}} - w\|_{L^q(\Omega \times \Omega)} = 0, \quad \mbox{ i.e. } \quad \lim_{h \to \infty}\left[f(u_{n_{k_h}}) - f(u)\right]_{W^{\sigma, q}(\Omega)} = 0,
			\end{equation*}
			which contadicts \eqref{contro}. 
		\end{proof}
		
		The next two statements will be useful to obtain suitable continuity properties of the nonlinear potential energy.
		\begin{proposition}\label{prop:traslazioni}
			Let $1 < p < \infty$ with $0 < s\,p < N$ and let $m > (p^*_s)'$, where $(p_s^*)'$ is the H\"older conjugate of $p_s^*$. For every bounded sequence $(\rho_n)_{n \in \mathbb{N}} \subseteq  L^{1}(\mathbb{R}^N) \cap L^{m}(\mathbb{R}^N)$, we have 
			\begin{equation*} \label{equi-integrability}
				\lim_{|h| \to 0} \left(\sup_{n \in \mathbb{N}} \int_{\mathbb{R}^N} \left|(K_{s/2}*\rho_n)(x+h) - (K_{s/2}*\rho_n)(x)\right|^{p'} dx\right)= 0. 
			\end{equation*}
		\end{proposition}
		\begin{proof}
			For any measurable function $f:\mathbb{R}^N \to \mathbb{R}$ and a vector $h \in \mathbb{R}^N$, we set $\tau_h(f)(x) := f(x+h)$ as $ x \in \mathbb{R}^N$. We decompose the Riesz kernel as follows
			\begin{equation*}
				K_{s/2}(x) = c_{N, s/2}\,|x|^{s-N}\,1_{B_1}(x) + c_{N, s/2}\,|x|^{s-N}\,1_{B^c_1}(x) =:K^{0}_{s/2}(x) + K_{s/2}^\infty(x), \quad x \in \mathbb{R}^N,
			\end{equation*} 
			and recall that
			\begin{equation*}
				K^0_{s/2} \in L^r(\mathbb{R}^N) \quad \mbox{ for every } r < \frac{N}{N-s}, \qquad 	K^\infty_{s/2} \in L^t(\mathbb{R}^N) \quad \mbox{ for every } t > \frac{N}{N-s}.
			\end{equation*}
			Then, by the triangle inequality 
			\begin{equation} \label{conv_forte_lemma}
				\begin{split}
					\|\tau_h(K_{s/2}*\rho_n) - K_{s/2}*\rho_n\|_{p'} &= \left\|\left[\left(\tau_h(K^0_{s/2}) - K^0_{s/2} \right) + \left(\tau_h(K^\infty_{s/2}) - K^\infty_{s/2}\right)\right]*\rho_n\right\|_{p'}\\
					&\le \left\|\left(\tau_h(K^0_{s/2}) - K^{0}_{s/2}\right)*\rho_n\right\|_{p'} + \left\|\left(\tau_h(K^\infty_{s/2}) - K^\infty_{s/2}\right)*\rho_n\right\|_{p'}\\
					&=: \mathcal{I}_1 + \mathcal{I}_2.
				\end{split}
			\end{equation}
			Since $K^\infty_{s/2} \in L^{p'}(\mathbb{R}^N)$, Young's inequality for convolution yields
			\begin{equation*}
				\mathcal{I}_2 \le \|\tau_h(K^\infty_{s/2}) - K^\infty_{s/2}\|_{p'}\,\|\rho_n\|_1.
			\end{equation*}
			By the continuity of the translation operator in $L^{p'}(\mathbb{R}^N)$ and since $(\rho_n)_{n \in \mathbb{N}}$ is bounded in $L^1(\mathbb{R}^N)$, this entails that $\lim_{|h| \to 0} \mathcal{I}_2 = 0$. To estimate $\mathcal{I}_1$, we take 
			\begin{equation} \label{delta_s}
				0 < \delta_s < \min\left\{p' - (p^*_s)', m - (p^*_s)'\right\}, 
			\end{equation}  
			and we consider the unique number $r$ determined by the relation
			\begin{equation*}
				\frac{1}{p'} = \frac{1}{r} + \frac{1}{(p^*_s)'+\delta_s} - 1, \quad \mbox{ i.e. } r := \left(1-\left(\frac{1}{(p^*_s)'+\delta_s} - \frac{1}{p'}\right)\right)^{-1}.
			\end{equation*} 
			By our assumptions, we can infer that $1 < r < N/(N-s) $, and so
			\begin{equation*}
				\mathcal{I}_1 \le \left\|\tau_h\left(K^0_{s/2}\right) - K^0_{s/2}\right\|_r\,\|\rho_n\|_{(p^*_s)'+\delta_s},
			\end{equation*} 
			by using again Young's inequality for convolution. By recalling \eqref{delta_s} and by using our assumptions on $(\rho_n)_{n \in \mathbb{N}}$, we then obtain that $\lim_{|h| \to 0} \mathcal{I}_1 = 0$. By spending the previous information in \eqref{conv_forte_lemma}, we conclude. 
		\end{proof}
		\begin{proposition} \label{lm:tight}
			Let $(\rho_n)_{n \in \mathbb{N}} \subseteq L^1_{+}(\mathbb{R}^N)$ be a tight sequence, namely, 
			\begin{equation} \label{tightness}
				\lim_{R \to \infty} \left(\sup_{n \in \mathbb{N}} \int_{B^c_R} \rho_n\,dx \right) = 0. 
			\end{equation} 
			Moreover, assume that $(\rho_n)_{n \in \mathbb{N}}$ is bounded in $L^1(\mathbb{R}^N) \cap L^r(\mathbb{R}^N)$, for some $r > 1$. Then $(\rho_n^\alpha)_{n \in \mathbb{N}}$ is also tight, for every $1 < \alpha < r$.
		\end{proposition}
		\begin{proof}
			We set $\beta = (r-1)/(r-\alpha) > 1$ and observe that $\beta'\,(\alpha-1/\beta) = r-\alpha$. By H\"older's inequality 
			\[
			\int_{B^c_R} \rho_n^\alpha\,dx = \int_{B^c_R} \rho_n^{\frac{1}{\beta}}\,\rho_n^{\alpha - \frac{1}{\beta}}\,dx \le \left(\int_{B^c_R} \rho_n\, dx\right)^{\frac{1}{\beta}}\,\left(\int_{\mathbb{R}^N} \rho_n^{r-\alpha}\,dx\right)^{\frac{1}{\beta'}},
			\] 
			for every $R > 0$. By taking into account our assumptions on $(\rho_n)_{n \in \mathbb{N}}$, we get the conclusion.   
		\end{proof}
		
		\MMM
		The next lemma shows a basic property of functional $\mathcal F_{s,p}$, i.e., its boundedness from below on $\mathcal Y_M$, $M>0$, in the diffusion dominated regime $m>m_c$. It also holds in the fair competition regime $m=m_c$ under the additional assumption $M<M_c$, see \cite[Proposition 2]{boz_main}.\KKK
		\begin{lemma} \label{lm:prel_min_mov}
			Let $1 < p < \infty$ and $0 < s\,p < N$ \MMM and let $m > m_c$. \KKK For every $\rho \in \mathcal{Y}_M$, we have 
			\begin{equation} \label{seconda_stima_min_mov_prel}
				\frac{\|\rho\|_m^m}{2\,(m-1)} \le \mathcal{F}_{s,p}(\rho) + \mathscr{C},
			\end{equation}
			for a constant $\mathscr{C} = \mathscr{C}(N,p,s, m, M, \chi) > 0.$ \MMM In the particular case $p=m=2$, $0<\chi<2$ we also have
			\begin{equation}\label{fracchi}
				\frac{2-\chi}{2+\chi}\|\rho\|_2^2\le \mathcal F_{s,p}(\rho)+\mathscr C_2,
			\end{equation}
			where \begin{equation}\label{mathc2}\mathscr C_2:=\frac{2s}{N}\left(\frac{2+\chi}{4}\right)^{\frac N{2s}}\,M^2\,S_{N,s}^{\frac{N}{2s}},\qquad S_{N,s}:=(4\pi)^{-s}\frac{\Gamma(-s+N/2)}{\Gamma(s+N/2)}\left(\frac{\Gamma(N/2)}{\Gamma(N)}\right)^{-2s/N}.\end{equation}
			\KKK
		\end{lemma}
		\begin{proof} We make use of Hardy-Littlewood-Sobolev inequalities. By applying \eqref{hardy} with $r=(p_s^*)'$,
			letting $H_{N,s,p}:=\overline H_{N,s,(p_s^*)'}$, along with interpolation and the $\varepsilon-$Young's inequality for the conjugate exponents $q, q'$ and $\varepsilon$ given by
			\begin{equation*}
				q := \frac{m}{p'\,(1-\vartheta_0)} = \frac{p^*_s}{p'}\,(m-1), \qquad \varepsilon := \frac{1}{2}\,\frac{p^*_s}{p'},
			\end{equation*} 
			being $\vartheta_0 = 1- m'/p^*_s$, we get 
			\begin{equation*}
				\begin{split}
					\frac{\chi}{p'}\,\|K_{s/2} * \rho\|_{p'}^{p'} \le \|\rho\|_m^{p'\,(1-\vartheta_0)}\,\left(\left(\frac{\chi}{p'}\right)^{\frac{1}{p'}}\,H_{N,s,p}\,M^{\vartheta_0}\right)^{p'} \le \frac{\|\rho\|_m^m}{2\,(m-1)} + \mathscr{C},
				\end{split}
			\end{equation*}
			for a constant $\mathscr{C} = \mathscr{C}(N,p,s,M, \chi) > 0,$ \MMM where in the application of Young inequality we took advantage of the fact that $p'(1-\vartheta_0)<m$ is equivalent to $m>m_c$. \KKK This yields the claimed estimate \eqref{seconda_stima_min_mov_prel}. \MMM
			Similarly, concerning the case $p=m=2$, $0<\chi<2$, by the sharp Hardy-Littlewood-Sobolev inequality from \cite[Theorem 4.3]{LL} we have
			\begin{equation}\label{shark}
				\|K_{s/2}\ast\rho\|_2^2=\int_{\mathbb R^N}\rho\, K_s\ast\rho\le S_{N,s}\|\rho\|^2_{(2_s^*)'},
			\end{equation}
			where $S_{N,s}$ from \eqref{mathc2} is the best constant,
			therefore by using $L^1$ - $L^{(2_s^*)'}$ - $L^2$ interpolation and Young inequality we get
			\[\begin{aligned}
				\frac\chi2\|K_{s/2}\ast\rho\|^2_2&\le\frac\chi2\,S_{N,s}\,M^{4s/N}\|\rho\|_2^{2(N-2s)/N}\\
				&\le \frac{2s}N\,M^2\,S_{N,s}^{\frac{N}{2s}}\left(\frac{2+\chi}{4}\right)^{\frac{N}{2s}}+\left(\frac{2\chi}{2+\chi}\right)^{\frac{N}{N-2s}}\,\|\rho\|_2^2\le \mathscr C_2+\frac{2\chi}{2+\chi}\,\|\rho\|_2^2.
			\end{aligned}\]
			Therefore
			\[\mathcal F_{s,2}(\rho)=\|\rho\|_2^2-\frac\chi2\|K_{s/2}\ast\rho\|_2^2\ge \|\rho\|_2^2-\mathscr C_2-\frac{2\chi}{2+\chi}\|\rho\|_2^2,\]
			thus proving the desired estimate.
			\KKK
		\end{proof}
		
		\MMM
		
		The Riesz kernel is an approximate identity as $s\searrow0$ and we also have the following simple
		\begin{proposition}\label{ultimo}
			Let $\rho_s\in\mathcal Y_M$ for every $0<s<1/2$ and let $\rho\in \mathcal Y_M$. If $\rho_s\to\rho$ strongly in $L^2(\mathbb R^N)$ as $\to0$, then $K_{s/2}\ast\rho_s\to\rho$ strongly in $L^2(\mathbb R^N)$ as $s\to 0$.
		\end{proposition}
		\begin{proof}
			By interpolation and by the sharp HLS inequality \cite[Theorem 4.3]{LL}, we have
			\[\begin{aligned}
				\|K_{s/2}\ast\rho_s-\rho\|_2&\le \|K_{s/2}\ast(\rho_s-\rho)\|_2+\|K_{s/2}\ast\rho-\rho\|_2
				\le \sqrt{S_{N,s}}\|\rho_s-\rho\|_{(2_s^*)'}+\|K_{s/2}\ast\rho-\rho\|_2
				\\&\le \sqrt{S_{N,s}}(2M)^{2s/N}\|\rho_s-\rho\|_{2}^{(N-2s)/N}+\|K_{s/2}\ast\rho-\rho\|_2.
			\end{aligned}\]
			Taking \eqref{mathc2} into account, the result follows from \cite[Theorem 3]{boz_main}.
		\end{proof}
		\KKK
		
		\MMM
		We recall the  lifting property of the Riesz potential in the scale of homogeneous Sobolev spaces.
		\begin{proposition} \label{prop:lift}
			Let $0<s<1$, $1<r<N/s$ and $u\in L^r(\mathbb R^N)$.	Let $1 < p < \infty$, $0 < \sigma < 1$ and $s+\sigma\neq1$. If $u\in \dot W^{\sigma,p}(\mathbb R^N)$, then $K_{s/2}\ast u \in \dot W^{\sigma+s,p}(\mathbb R^N)$ and
			$$
			[K_{s/2}\ast u]_{\sigma+s,p}\le C[u]_{\sigma,p},
			$$
			for a suitable constant $C=C(N,s,p,\sigma)$, not depending on $u$. If either $\sigma=1$ or $\sigma=0$, the same result holds under the restriction $p\ge 2$. If $0<\sigma<1$  and $\sigma+s=1$, it holds under the restriction $p\le 2$.
			\KKK
		\end{proposition}   
		\begin{proof}
			The result follows from the lifting properties of the Riesz potential in homogeneous Besov spaces, see \cite[Section 5.2.3, Theorem 1]{Triebel_book}, taking into account the equivalence of the $(\sigma,p)$-Gagliardo seminorm with the Besov $B^\sigma_{p,p}$ seminorm in the case that $\sigma$ is not an integer, see {\cite[Theorem 12.20 \& Remark 12.23]{Leoni_fractional}}. If either $\sigma=0$ or $\sigma=1$, the   $(\sigma,p)$-Gagliardo seminorm is instead equivalent to the seminorm of the Triebel-Lizorkin space $F^\sigma_{p,2}$, see \cite[Section 5.2.3, Theorem 1]{Triebel_book}, and for $p\ge 2$ the result follows thanks to the embedding properties among homogeneous Besov and Triebel-Lizorkin spaces, see \cite[Remark 4]{BMS}, \cite[Section 5]{RZ}. If $0<\sigma<1$  and $\sigma+s=1$, the same argument shows that the required restriction is $p\le2$.  
		\end{proof}
		\KKK
		
		The following is the {\it Gagliardo-Nirenberg interpolation inequality} involving Gagliardo-Slobodecki\u{\i} seminorms and proved in \cite[Theorem 11.42]{Leoni_fractional}. It reads as follows
		\begin{proposition} \label{lm:gn}
			Let $1 < q_1, q_2 < \infty$, $0 \le \sigma_1 < \sigma_2$ and $0 < \vartheta < 1$ be such that 
			\begin{equation*}  \label{conditions}
				\frac{1}{q} = \frac{\vartheta}{q_1} + \frac{1-\vartheta}{q_2}, \qquad \sigma = \vartheta\,\sigma_1 + (1-\vartheta)\,\sigma_2.
			\end{equation*}
			Then, for every $ v \in \dot{W}^{\sigma_1, q_1}(\mathbb{R}^N) \cap \dot{W}^{\sigma_2, q_2}(\mathbb{R}^N)$ we have $v \in \dot{W}^{\sigma, q}(\mathbb{R}^N)$ and there holds
			\begin{equation} \label{gn_ineq}
				[v]_{\sigma, q} \le \mathcal{C}\,[v]^{\vartheta}_{\sigma_1, q_1}\,[v]^{1-\vartheta}_{\sigma_2, q_2}, 
			\end{equation}
			for a constant $\mathcal{C} = \mathcal{C}(N,s,p, q_1,q_2, \sigma, \sigma_1, \sigma_2) > 0$. Moreover, if $q = q_1=q_2 = 2$, we can take $\mathcal{C} = 1$.
		\end{proposition}
		We also need the following 
		\begin{proposition}\label{mirlemma} \MMM
			Let $0 < \sigma\le 1$,  $0<\alpha < 1$ and $1 < q < \infty$. For every nonnegative $u \in \dot{W}^{\sigma, q}(\mathbb{R}^N)$, we have $u^\alpha \in \dot{W}^{\alpha\,\sigma, q/\alpha}(\mathbb{R}^N)$ with the following estimate 
			\begin{equation*} \label{mironescu}
				[u^\alpha]_{\alpha\,\sigma, q/\alpha} \le C\,[u]^\alpha_{\sigma, q},
			\end{equation*}
			where $C$ only depends on $N,\sigma, \alpha, q$, and $C=1$ if $\sigma<1$.
		\end{proposition}
		\begin{proof}
			\MMM	Let $u \in \dot{W}^{\sigma, q}(\mathbb{R}^N)$ be nonnnegative. Since $u\in L^q_{loc}(\mathbb R^N)$ we clearly have $u^{\alpha}\in L^{q/\alpha}_{loc}(\mathbb R^N)$. If $\sigma<1$,  by using the following elementary inequality $$|a^\alpha - b^\alpha| \le |a-b|^\alpha, \quad 0 < \alpha < 1,\; a\ge 0,\;b\ge 0$$ we infer that \KKK
			\begin{equation*} 
				\begin{split}
					[u^\alpha]_{\alpha\,\sigma, q/\alpha} &= \left(\iint_{\mathbb{R}^N \times \mathbb{R}^N} \frac{|u(x)^\alpha - u(y)^\alpha|^{q/\alpha}}{|x-y|^{N+\sigma\,q}}\,dx\,dy\right)^{\frac{\alpha}{q}} \\
					&\le \left(\iint_{\mathbb{R}^N \times \mathbb{R}^N} \frac{|u(x) - u(y)|^{q}}{|x-y|^{N+\sigma\,q}}\,dx\,dy\right)^{\frac{\alpha}{q}} = [u]^\alpha_{\sigma, q},
				\end{split}
			\end{equation*} 
			\MMM	as desired. If $\sigma=1$, the result is proved in \cite{Mir}, see formula (2) therein. \KKK
		\end{proof}

		\section{Gradient estimates for the nonlinear Riesz potential}\label{sectiongradient}
		
		Under each of the three  assumptions \eqref{A1}-\eqref{A2}-\eqref{A3}, we can infer that $\mathcal{K}_{s,p}(u) \in \dot{W}^{1,2}(\mathbb{R}^N)$, for every suitably regular function $u$.  This is the content of the following results.

		\begin{lemma} \label{lm:inferno}
			Assume \eqref{A1}. For every $u \in L^1_{+}(\mathbb{R}^N)\cap L^{m-1}(\mathbb R^N)$ such that $\nabla u^{m-1} \in L^{2}(\mathbb{R}^N)$, we have $K_{s/2} * u \in W^{1,2\,(m-1)}(\mathbb{R}^N)$. Moreover, $\mathcal{K}_{s,p}(u) \in \dot{W}^{1,2}(\mathbb{R}^N)$ and 
			there holds
			\begin{equation} \label{inferno}
				\|\nabla \mathcal{K}_{s,p}(u)\|_2 \le \mathcal{C}\,\|u\|_1^{\alpha}\,\|\nabla u^{m-1}\|_2^{\beta},
			\end{equation}
			for a constant $\mathcal{C} = \mathcal{C}(N,s,p,m)> 0$ and positive exponents 
			\begin{equation}\label{expo}
				\alpha=\frac{(N-2)(m-p')+2sp'(m-1)}{2N(m-1)+2-N},\qquad \beta=\frac{2p'(N-s)+2-3N}{2N(m-1)+2-N}.
			\end{equation}
		\end{lemma}
		\begin{proof}
			Since $u^{m-1}\in L^{1}(\mathbb R^N)$ and $\nabla u^{m-1}\in L^2(\mathbb R^N)$, if $N\ge 3$ by the classical Sobolev inequality we have $\|u^{m-1}\|_{2^*}\le S_N\|\nabla u^{m-1}\|_2$, thus $u\in L^r(\mathbb R^N)$ for every $1\le r\le 2^*(m-1)$. Else if $N=2$, the classical Gagliardo Nirenberg Sobolev inequalities entail $\|u^{m-1}\|_r\le G_{r,N}\|u^{m-1}\|_1^{1/r}\|\nabla u^{m-1}\|_2^{1-1/r}$ for every $1\le r<+\infty$. Summing up we always have
			\begin{equation} \label{integrability}
				u \in L^r(\mathbb{R}^N)\quad \mbox{ for every   } 1 \le r < 2^*\,(m-1).
			\end{equation}

			{\bf Case $\boldsymbol{p=m=2}$}. We first discuss this special case, giving explicit expression to the constants involved in all the estimates.
			
			By \eqref{hardy} and \eqref{integrability} we see that $\mathcal K_{s,2}(u)=K_{s}\ast u \in L^r(\mathbb R^N)$ for every $1_{2s}^*<r<(2^*)_{2s}^*$. Since $(2^*)_{2s}^*>2$, we deduce $\mathcal K_{s,2}(u)\in L^2_{loc}(\mathbb R^N)$. By \eqref{hardy} and \eqref{integrability} we also have $K_{s/2}\ast u \in L^{r}(\mathbb R^N)$ for every $1_s^*<r<(2^*)_s^*$, and since $2$ is within this interval we deduce $K_{s/2}\ast u \in L^2(\mathbb R^N)$.
			
			By Plancherel's Theorem	and H\"older inequality we have
			\begin{equation}\label{nuovafirst}
				\begin{aligned}
					\|\nabla K_{s/2}\ast u\|_2^2 &= \|(-\Delta)^{\frac{1-s}{2}} u\|_2^2=(2\pi)^{-N}\int_{\mathbb R^N}|\xi|^{2(1-s)}|\hat u(\xi)|^2\,d\xi\\&\le (2\pi)^{-N}\left(\int_{\mathbb R^N}|\hat u(\xi)|^2\,d\xi\right)^s\left(\int_{\mathbb R^N}|\xi|^2|\hat u(\xi)|^2\,d\xi\right)^{1-s}=\|u\|_2^{2s}\|\nabla u\|_2^{2(1-s)},
				\end{aligned}
			\end{equation}
			and we deduce that indeed $K_{s/2}\ast u\in W^{1,2}(\mathbb R^N)$.
			In the same way, we have
			\begin{equation}\label{nuovasecond}
				\begin{split}
					\|\nabla \mathcal{K}_{s,2}(u)\|_2^2 &= \|(-\Delta)^{\frac{1-s}{2}} (K_{s/2}*u)\|_2^2 
					\le \|K_{s/2}*u\|_2^{2\,s}\,\|\nabla K_{s/2}*u\|_2^{2\,(1-s)}\\&
					\le  S_{N,s}^{s}\|u\|_{(2_s^*)'}^{2\,s}\|\nabla K_{s/2}\ast u\|_2^{2(1-s)}
				\end{split}
			\end{equation}
			where in the last line we used the sharp Hardy-Littlewood-Sobolev inequality \eqref{shark}, where $S_{N,s}$ is the best constant and it is given by \eqref{mathc2}. 
			By combining \eqref{nuovasecond} and \eqref{nuovafirst}, we get
			\begin{equation} \label{p=m=2}
				\begin{split}
					\|\nabla \mathcal{K}_{s,2}(u)\|_2^2 
					\le S_{N,s}^{s}\,\|u\|^{2\,s}_{(2^*_s)'}\,\|u\|_2^{2\,s\,(1-s)}\,\|\nabla u\|_2^{2\,(1-s)^2}.
				\end{split}
			\end{equation}
			Then, if $N \ge 3$, we can interpolate the norms of $u$ between the $L^1$ and $L^{2^*}$ norms and use the Sobolev inequality $\|u\|_{2^*}\le S_N\|\nabla u\|_2$, obtaining 
			\begin{equation} \label{caso1}
				\begin{split}
					\|\nabla \mathcal{K}_{s, 2} (u)\|_2 \le S_N^{\mu}\,S_{N,s}^{s/2}\,\|u\|_1^{\alpha}\,\|\nabla u\|_{2}^{\beta},
				\end{split}
			\end{equation}
			where $S_N$ is the sharp constant in the Sobolev's inequality, and the exponents are given by
			\begin{equation*}
				\alpha = 4\,s/(N+2), \quad \beta= (N-4\,s+2)/(N+2), 
			\end{equation*}
			and
			\begin{equation}\label{muexp}
				\mu = \mu(N, s) := \frac{1}{2}\,\left(\frac{s\,((2^*_s)'-1)\,2^*}{(2^*-1)\,(2^*_s)'} + \frac{s\,(1-s)\,2^*}{2\,(2^*-1)}\right)=\MMM\frac{s(2N-sN-2s)}{N+2}\KKK.
			\end{equation}
			Else if $N = 2$, in order to estimate the right hand side of \eqref{p=m=2},  we introduce the interpolation inequality $\|u\|_{(2_s^*)'}\le \|u\|_1^{s}\,\|u\|_2^{1-s}$, thus getting	
			\[\|\nabla \mathcal{K}_{s,2}(u)\|_2^2\le S_{N,s}^{s}\,\|u\|^{2\,s^2}_{1}\,\|u\|_2^{4s-4s^2}\,\|\nabla u\|_2^{2\,(1-s)^2},
			\]
			and then by the classical Nash inequality $\|u\|_2^2\le S_2\|u\|_1\,\|\nabla u\|_2$ we obtain
			\begin{equation} \label{caso2}
				\begin{split}
					\|\nabla \mathcal{K}_{s, 2} (u)\|_2 \le S_2^{\mu}\,S_{N,s}^{s/2}\,\|u\|^\alpha_1\,\|\nabla u\|^{\beta}_2,
				\end{split}
			\end{equation}
			where $S_2$ is the best constant of the Nash inequality, and where
			$\alpha = s$, $\beta =1- s$, $\mu=\mu(2,s):=s-s^2$, as desired.
			\vskip.2cm \noindent
			{\bf Case: $\boldsymbol{p'<m}$}. In the following estimates, $C, a,b,c$ will denote positive constants only depending  on $N,s,p,m$, that will not be relabeled and may vary even within the same formula. 
			
			We first claim that
			\begin{equation} \label{claim_gradient}
				K_{s/2} * u \in {W}^{1,2\,(m-1)}(\mathbb{R}^N) \cap L^r(\mathbb{R}^N), \quad \mbox{ for   } 1^*_s < r < (2^*\,(m-1))^*_s,
			\end{equation}
			and in particular that
			\begin{equation}\label{primopassaggio}
				\|\nabla K_{s/2}\ast u\|_{2(m-1)}\le  C \,\|u\|_{2(m-1)}^{1-(1-s)(m-1)}\,\|\nabla u^{m-1}\|_2^{1-s}.
			\end{equation}
			\KKK
			By Proposition \ref{mirlemma}, such a claim  also implies that 
			\begin{equation*} \label{posso0}
				\left(K_{s/2} * u\right)^{p'-1} \in {W}^{p'-1, 2\,(m-1)/(p'-1)}(\mathbb{R}^N) \cap L^{r/(p'-1)}(\mathbb{R}^N),\,\, \mbox{ for } 1^*_s < r < (2^*\,(m-1))^*_s,
			\end{equation*}
			where we notice that $\tfrac{1_s^*}{p'-1}<\tfrac N s$ since $sp<N$, and then by \eqref{hardy} we deduce that
			\[
			\mathcal K_{s,p}(u)\in L^r(\mathbb R^N), \,\,\mbox{ for } \left(\frac{1_s^*}{p'-1}\right)_s^*<r<\left(\frac{(2^*(m-1))_s^*}{p'-1}\right)_s^*,
			\]
			where a computation shows that
			\[
			\left(\frac{1_s^*}{p'-1}\right)_s^*=\frac{N(p-1)}{N-sp},\qquad \left(\frac{(2^*(m-1))_s^*}{p'-1}\right)_s^*=\left\{\begin{array}{ll}
				\frac{2N(m-1)(p-1)}{N-2-2sp(m-1)}&\quad\mbox{ if }\; 2sp(m-1)<N-2\\
				+\infty&\quad\mbox{otherwise}
			\end{array}\right.
			\]
			and the second quantity above is always greater than $2$, so that $\mathcal K_{s,p}(u)\in L^2_{loc}(\mathbb R^N)$.
		\KKK In order to prove the claim, we notice that indeed from  \eqref{hardy} and from \eqref{integrability} we  have 
		\begin{equation*} \label{inizio!}
			K_{s/2} * u \in  L^r(\mathbb{R}^N), \quad \mbox{ for } 1^*_s < r < (2^*\,(m-1))^*_s, 
		\end{equation*}
		and so as $1_s^*<2\le 2(m-1)$ we get in particular $K_{s/2}*u \in L^{2\,(m-1)}(\mathbb{R}^N)$, 
		and then Proposition \ref{prop:lift} entails, since $m\ge 2$, 
		\begin{equation}\label{la1}
			[K_{s/2}\ast u]_{s,2(m-1)}\le C\|u\|_{2(m-1)}.
		\end{equation}
		\KKK
		Moreover, by Proposition \ref{mirlemma} we have
		\begin{equation}\label{la2}
			[u]^{m-1}_{1/(m-1), 2(m-1)}\le C \|\nabla u^{m-1}\|_2,
		\end{equation}
		where the right hand side is finite by assumption,
		\KKK
		thus
		$
		u \in W^{1/(m-1), 2\,(m-1)}(\mathbb{R}^N), 
		$
		and by  taking into account Assumption \eqref{A1},  which yields $\tfrac1{m-1}>1-s$, we may invoke again Proposition \ref{prop:lift} to get 
		\begin{equation}\label{la3}
			[K_{s/2}\ast u]_{s+ 1/(m-1), 2(m-1)}\le C[u]_{1/(m-1),2(m-1)}.
		\end{equation}
		Since $s<1<s+1/(m-1)<2$, from Proposition \ref{lm:gn} we get
		\begin{equation}\label{la4}
			[K_{s/2}*u]_{1,2(m-1)}\le C \,[K_{s/2}*u]_{s,2(m-1)}^{1-(1-s)(m-1)}\,[K_{s/2}*u]^{(1-s)(m-2)}_{s+1/(m-1),2(m-1)}.
		\end{equation}
		By joining together \eqref{la1}-\eqref{la2}-\eqref{la3}-\eqref{la4}, we deduce \eqref{primopassaggio} and thus the claim is proven.
		\KKK
		
		On the other hand, the assumptions on $p,m$ imply that $p'-1\le 1$ and that $p<\tfrac{1-s}{2-s}$, thus $\tfrac{1-s}{p'-1}<1$, therefore Proposition \ref{mirlemma} entails
		\begin{equation}\label{secondopassaggio}
			[(K_{s/2}\ast u)^{p'-1}]_{1-s,2}^2\le [K_{s/2}\ast u]^{2(p'-1)}_{(1-s)/(p'-1),2(p'-1)}.
		\end{equation}
		Moreover, recalling \eqref{claim_gradient}, we may apply Propostion \ref{gn_ineq} with
		\begin{equation*}
			\sigma := \frac{1-s}{p'-1}, \quad q := 2\,(p'-1), \quad \sigma_1 := 0, \quad q_1 := \frac{2(m-1)(p'-2+s)}{m-2+s}, \quad \sigma_2 := 1, \quad q_2 := 2\,(m-1),
		\end{equation*}
		having noticed  that $p'-2+s>0$ since $\tfrac{1-s}{p'-1}<1$,  that $q_1>1_s^*$ is equivalent to the assumption $p<p_0(m,s,N)$ from \eqref{A1}, and  that since $p'<m$ we also have $1_s^*<q_1<q<q_2=2(m-1)<(2(m-1))_s^*$: we obtain
		\begin{equation}\label{terzopassaggio}
			\begin{aligned}
				[K_{s/2}\ast u]_{(1-s)/(p'-1),2(p'-1)}&\le C\|K_{s/2}\ast u\|^{ a}_{q_1}\,[K_{s/2}\ast u]_{1,2(m-1)}^{ b}.
			\end{aligned}
		\end{equation}		
		Moreover, since $1_s^*<q_1<(2(m-1))_s^*$, there exists $1<\ell<2(m-1)$ such that $q_1=\ell_s^*$ and thus, by using \eqref{hardy}, from \eqref{terzopassaggio}  we get
		\begin{equation}\label{quartopassaggio}
			[K_{s/2}\ast u]_{(1-s)/(p'-1),2(p'-1)}\le C\| u\|^{a}_{\ell}\,[K_{s/2}\ast u]_{1,2(m-1)}^{b}.
		\end{equation}	
		
		Combining \eqref{primopassaggio}, \eqref{secondopassaggio} and \eqref{quartopassaggio} we get
		\begin{equation*}
			[(K_{s/2}\ast u)^{p'-1}]^2_{1-s,2}\le C\,\|u\|_{\ell}^a\,\|u^{m-1}\|_2^b\,\|\nabla u^{m-1}\|_2^c.
		\end{equation*}	
		By including the $L^1$ - $L^\ell$ - $L^{2(m-1)}$ interpolation inequality $\|u\|_\ell\le \|u\|_1^\theta\|u\|_{2(m-1)}^{1-\theta}$, $\theta=\tfrac{2(m-1)-\ell}{\ell(2m-3)}$, we infer
		\begin{equation}\label{quintopassaggio}
			[(K_{s/2}\ast u)^{p'-1}]^2_{1-s,2}\le C\,\|u\|_{1}^a\,\|u^{m-1}\|_2^b\,\|\nabla u^{m-1}\|_2^c.
		\end{equation}		
		
		We now claim that
		\begin{equation}\label{eventual}
			[(K_{s/2}\ast u)^{p'-1}]^2_{1-s,2}\le C\,\|u\|_{1}^a \, \|\nabla u^{m-1}\|_2^b.
		\end{equation}		
		Indeed, suppose that $N\ge 3$: by $L^1$ - $L^{2(m-1)}$ - $L^{2^*(m-1)}$ interpolation and by the classical Sobolev inequality that is satisfied by $u^{m-1}$, we deduce
		\[
		\|u\|_{2(m-1)}\le \|u\|_1^a\|u^{m-1}\|_{2^*}^b\le C \|u\|_1^a\|\nabla u^{m-1}\|_2^b,
		\]				
		which can be inserted into \eqref{quintopassaggio} to get \eqref{eventual}. 
		Else if $N=2$, by combining  the Nash inequality $$\|u^{m-1}\|_2\le S_2^{1/2}\|u^{m-1}\|^{1/2}_1\|\nabla u^{m-1}\|_2^{1/2}$$ with the H\"older inequality $$\|u^{m-1}\|_1\le \|u\|_{1}^{(m-1)/(2m-3)}\|u^{m-1}\|_2^{(2m-4)/(2m-3)},$$ we obtain
		\[
		\|u^{m-1}\|_2\le C \,\|u\|_1^a\,\|\nabla u^{m-1}\|_2^b
		\]
		which can also be inserted into \eqref{quintopassaggio} to still deduce the validity of \eqref{eventual}. The claim is proven.
		
		From  Plancherel's Theorem and \eqref{din-pal-val} we can write 
		\begin{equation} \label{inizio1} 
			\begin{split}
				\|\nabla \mathcal{K}_{s,p}(u)\|^2_2 = \|(-\Delta)^{\frac{1 - s}{2}} (K_{s/2}*u)^{p'-1}\|^2_2 &= C\,[(K_{s/2}*u)^{p'-1}]^2_{1-s, 2},
			\end{split}
		\end{equation}
		so that finally from \eqref{eventual} we get
		\begin{equation}\label{hom}
			\|\nabla \mathcal{K}_{s,p}(u)\|_2\le C\,\|u\|_{1}^a \, \|\nabla u^{m-1}\|_2^b.
		\end{equation}
		We have thus proved that \eqref{hom} holds true for all $u\in L^1_+(\mathbb R^N)\cap L^{m-1}(\mathbb R^N)$ with $\nabla u^{m-1}\in L^2(\mathbb R^N)$, with suitable constants $C,a,b$ only depending on $N,s,p,m$.
		We conclude by means of a homogeneity argument, by considering the family of functions $u_{1,2}(x):=\lambda_1 u(\lambda_2 x)$, $\lambda_1>0$, $\lambda_2>0$, that  satisfy the same estimate 	\eqref{hom}. Therefore
		\[
		\lambda_1^{p'-1}\lambda_2^{1-sp'-N/2}\|\nabla \mathcal K_{s,p}(u)\|_2\le\lambda_1^{a+(m-1)b}\lambda_2^{b-Na-bN/2}\|u\|_1^a\|\nabla u^{m-1}\|_2^b,
		\]
		which forces $p'-1=a+(m-1)b$ and $1-sp'-N/2=b-Na-bN/2$. Therefore  $a=\alpha$, $b=\beta$, with $\alpha,\beta$ given by \eqref{expo}.
	\end{proof}

	\MMM\begin{remark} \label{rmk:inferno}
		For $p=m=2$, by inspecting the proof and by considering \eqref{caso1} and \eqref{caso2}, we can explicitly discuss the limiting behavior of the constants involved in the estimate \eqref{inferno}, as $s \searrow 0$.  We have $\mathcal C=S_N^\mu S_{N,s}^{s/2}$ in this case, and
		$	\alpha = 4\,s/(N+2),$ $\beta=  (N-4\,s+2)/(N+2)$. Moreover, $\mu$ is given by \eqref{muexp}.
		This yields, taking \eqref{mathc2} into account, that  $\mathcal C$ from \eqref{inferno} converge to $1$ as $s\searrow0$, while $\alpha\to0,$ $\beta\to1$.
		\end{remark}\KKK

		\begin{lemma} \label{lm:case_p_minore2}
			Let $1/2\le s\le 1$, $1<p<2$,  $m > N/s$.
			For every $u \in L_{+}^1(\mathbb{R}^N) \cap L^m(\mathbb{R}^N)$, we have $\mathcal K_{s,p}(u)\in \dot W^{1,2}(\mathbb R^N)$ and
			\begin{equation} \label{stima_p_minore2}
				\|\nabla \mathcal{K}_{s,p}(u)\|_2 \le 
				\mathcal{C}\,\|u\|_1^{\alpha}\,\|u\|_m^{\beta},  
			\end{equation}
			for a suitable constant $\mathcal{C} = \mathcal{C}(N,s,p,m) > 0$ and 
			\[
			\alpha=\frac{p'(ms-N)-m+N(1+m/2)}{N(m-1)},\qquad\beta=\frac{m(p'(N-s)+1-3N/2)}{N(m-1)}.
			\]
			\KKK
		\end{lemma}
		\begin{proof}
			In the estimates below, the constant $C$ is a generic positive constant only depending on $N,s,p,m$, and it will not be relabeled. From Proposition \ref{prop:lift}, by our assumptions and by \cite[Lemma 6.17]{Leoni_fractional}, we can infer that 
			\begin{equation*}
				K_{s/2}*u \in W^{s, 2}(\mathbb{R}^N) \hookrightarrow \dot{W}^{1-s, 2}(\mathbb{R}^N).
			\end{equation*}
			Moreover, from \cite[Lemma 1]{boz_main} we know that $K_{s/2}* u \in L^\infty(\mathbb{R}^N)$.
			\MMM	It is shown in particular in \cite[Lemma 1]{boz_main} that $\|K_{s/2}\ast u\|_\infty\le C_1\|u\|_1+C_2\|u\|_m$, where $C_1,C_2$ are positive constants only depending on $m,s,N$. By applying the latter to the rescaled function $u_\lambda(x)=u(\lambda x)$, $\lambda>0$, and using homogeneity we obtain that $\|K_{s/2}\ast u\|_\infty\le C_1\lambda^{s-n}\|u\|_1+C_2\lambda^{s-N/m}\|u\|_m$ for every $\lambda>0$. By optimizing the right hand side with respect to $\lambda>0$ we deduce
			\begin{equation}\label{omogeneizzata}
				\|K_{s/2}\ast u\|_\infty\le  C\|u\|_1^{(sm-N)/(N(m-1))}\|u\|_m^{(N-s)m/(N(m-1))}.
			\end{equation}
			\KKK
			Since $K_{s/2}\ast u\in L^\infty(\mathbb R^N)$, by  taking into account that $1<p<2$ so that $p'>2$  and the superposition principle \cite[Theorem 6.27]{Leoni_fractional}, we then infer 
			\begin{equation*}
				\left(K_{s/2}*u \right)^{p'-1} \in \dot{W}^{1-s, 2}(\mathbb{R}^N),
			\end{equation*} 
			and so $\mathcal{K}_{s,p}(u) \in \dot{W}^{1, 2}(\mathbb{R}^N)$, again by the lifting properties of the Riesz potential, see Proposition \ref{prop:lift}. Hence, by arguing as in \eqref{inizio1}, we can write
			\begin{equation} \label{come-sempre}
				\begin{split}
					\|\nabla \mathcal{K}_{s,p}(u)\|^2_2 = \|(-\Delta)^{\frac{1 - s}{2}} (K_{s/2}*u)^{p'-1}\|^2_2 &= C\,[(K_{s/2}*u)^{p'-1}]^2_{1-s, 2}.
				\end{split}
			\end{equation} 
			From the following elementary inequality
			\begin{equation*} \label{elementary_ineq2}
				|a^\alpha - b^\alpha| \le \alpha\,(a+b)^{\alpha-1} |a-b|, \quad \mbox{ for } a,b \ge 0, \quad \alpha \ge 1,
			\end{equation*}
			and by using \eqref{omogeneizzata} we can deduce
			\begin{equation*}
				\begin{split}
					&\left|(K_{s/2}*u)(x)^{p'-1} - (K_{s/2}*u)(y)^{p'-1}\right| \\ &\le (p'-1)\,\left(2\,\|K_{s/2}*u\|_{\infty}\right)^{p'-2} \left|(K_{s/2}*u)(x) - (K_{s/2}*u)(y)\right|
					\\
					&\le C\,\|u\|^{(p'-2)\,(s\,m-N)/(N\,(m-1))}_1\,\|u\|_m^{(p'-2)\,(N-s)\,m/(N\,(m-1))}\left|(K_{s/2}*u)(x) - (K_{s/2}*u)(y)\right|,
				\end{split} 
			\end{equation*}
			for a.e. $(x,y) \in \mathbb{R}^N \times \mathbb{R}^N$. By spending the last inequality in \eqref{come-sempre}, we obtain 
			\begin{equation} \label{quasi_finito}
				\begin{split}
					\|\nabla \mathcal{K}_{s,p}(u)\|_2^2 &\le C\,\|u\|^{2(p'-2)\,(s\,m-N)/(N\,(m-1))}_1\,\|u\|_m^{2(p'-2)\,(N-s)\,m/(N\,(m-1))}\,[K_{s/2}*u]^2_{1-s, 2}\\
					&\le C\,\|u\|^{2(p'-2)\,(s\,m-N)/(N\,(m-1))}_1\,\|u\|_m^{2(p'-2)\,(N-s)\,m/(N\,(m-1))}\,\|(-\Delta)^{\frac{1-2\,s}{2}} u\|_2^2,
				\end{split}
			\end{equation}
			where in the last line we used \eqref{din-pal-val} as well.
			If $s = 1/2$, the previous estimate reads as 
			\begin{equation*} 
				\begin{split}
					\|\nabla \mathcal{K}_{1/2,p}(u)\|_2^2 \le C\,\|u\|^{2(p'-2)\,(m/2-N)/(N\,(m-1))}_1\,\|u\|_m^{2(p'-2)\,(N-1/2)\,m/(N\,(m-1))}\,\|u\|_2^2,
				\end{split}
			\end{equation*}
			and the  estimate 
			\begin{equation}\label{ok1}
				\|\nabla\mathcal K_{s,p}(u)\|_2\le C\|u\|_1^a\|u\|_m^b,\end{equation}
			where $a,b$ are suitable positive quantities only depending on $N,s,p,m$,
			follows by interpolation of the $L^2$ norm between $L^1$ and $L^m$, being $2 < 2N < m$.
			Else
			\MMM if $1/2 < s \le 1$\KKK, since  $m>N/s$ implies $m>2>(2_{2s-1}^*)'$, by  \eqref{hardy} we get
			\begin{equation*}
				\|(-\Delta)^{\frac{1-2\,s}{2}} u\|_2^2 = \|K_{(2\,s-1)/2}*u\|_2^2 \le C\,\|u\|^2_{(2^*_{2\,s-1})'} \le C\,\|u\|_1^{2\,\theta} \|u\|_m^{2\,(1-\theta)},\qquad \theta= \frac{m-(2_{2s-1}^*)'}{(2_{2s-1}^*)'(m-1)},
			\end{equation*}
			and then from \eqref{quasi_finito} we get \eqref{ok1}. 
		By applying \eqref{ok1} to the functions $u_{1,2}(x):=\lambda_1u(\lambda_2x)$ we deduce the claimed inequality by means of a homogeneity argument as in the proof of Lemma \ref{lm:inferno}. \KKK
	\end{proof}

	\begin{lemma} \label{lm:gradient3}
		\MMM Suppose that $1/2\le s<1$,  $0<sp<N$, 
		$2\le p\le p_1(s,N)$, where $p_1$ is defined in \eqref{A3}. If $s>1/2$, assume in addition that $p<p_1(s,N)$. \KKK For every $u \in L^1_+(\mathbb{R}^N) \cap L^2(\mathbb{R}^N)$ we have $\mathcal K_{s,p}(u)\in \dot W^{1,2}(\mathbb R^N)$ and
		\begin{equation*}
			\|\nabla \mathcal{K}_{s,p}(u)\|_2 \le \mathcal{C}\,\|u\|_1^\alpha\,\|u\|_2^\beta,
		\end{equation*}
		for a constant $\mathcal{C} = \mathcal{C}(N,p,s) > 0$ and 
		\[
		\alpha=\frac{p'(2s-N)+2N-2}N,\qquad\beta=\frac{2p'(N-s)-3N+2}N.
		\] 
	\end{lemma}
	
	\begin{proof}
		By the same argument in the proof of Lemma \ref{lm:inferno}, we obtain $\mathcal K_{s,p}(u)\in L^r(\mathbb R^N)$ for every 
		\[\frac{N(p-1)}{N-sp}<r<\left(\frac{2_s^*}{p'-1}\right)_s^*,\]
		and since the above right hand side is greater than $2$, we deduce $\mathcal K_{s,p}(u)\in L^2_{loc}(\mathbb R^N)$.	Through the rest of the proof, $C,a,b$ denote  positive constants, only depending on $s,p,N$, that will not be relabeled.

		Let us first assume that $s>1/2$ so that $p<p_1(s,N)$. 
		It is easy to check that our assumptions  imply $\tfrac{1-s}{p'-1}<s<1$, so that by Plancherel's Theorem, by \eqref{din-pal-val} and by Proposition \ref{mirlemma} we have
		\begin{equation} \label{bessel2}
			\begin{split}
				\|\nabla \mathcal{K}_{s,p}(u)\|_2 = \left\|(-\Delta)^{\frac{1-s}{2}} \left(K_{s/2}*u\right)^{p'-1}\right\|_2\le C\,[K_{s/2}*u]^{p'-1}_{\frac{1-s}{p'-1}, 2\,(p'-1)},
			\end{split}
		\end{equation} 
	Then, we apply the interpolation estimate \eqref{gn_ineq} with the following choices
	\begin{equation*}
		\sigma= \frac{1-s}{p'-1}, \quad \sigma_1 = 0,\quad \sigma_2=s, \quad q = 2\,(p'-1), \quad q_1 = \frac{2(1-p+sp)}{(p-1)(2s-1)}, \quad q_2= 2,
	\end{equation*}
and we notice that the assumption $p<p_1(N,s)$ is equivalent to $q_1>1_s^*$: we obtain from
\eqref{bessel2} and Plancherel's Theorem
\[
\|\nabla \mathcal{K}_{s,p}(u)\|_2\le C \|K_{s/2}*u\|_{q_1}^a\,[K_{s/2} *u]^b_{s, 2}\le C \|K_{s/2}*u\|_{q_1}^a\,\|u\|^b_{2}.
\]
Since $1_s^*<q_1<2<2_s^*$, there exists $r>1$ such that $r_s^*=q_1$, in particular we get
\[
r=\frac{2N(1-p+sp)}{N(p-1)(2s-1)+2s(1-p+sp)}.
\]
By applying \eqref{hardy} we obtain
$
\|\nabla \mathcal{K}_{s,p}(u)\|_2\le C \|u\|_{r}^a\,\|u\|^b_{2},
$
and since we have $r<r_s^*=q_1<2$, interpolating between $L^1$ and $L^2$ norms we infer
\[
\|\nabla \mathcal{K}_{s,p}(u)\|_2\le C\|u\|_1^a\|u\|_2^b.
\]
The usual homogeneity argument, as in the proof of Lemma \ref{lm:inferno}, allows to conclude.

It remains to check the validity of the result in the case $s=1/2$, $p=2$, but in this case it follows immediately from Plancherel's Theorem.
\end{proof}

\section{Analysis of the JKO scheme} \label{section:JKO}
We are going to apply the JKO scheme to construct a gradient flow solution to \eqref{ivp}. The free-energy functional associated to \eqref{ivp} is 
\begin{equation*}
\mathcal{F}_{s,p}(\rho) = \frac{1}{m-1}\int_{\mathbb{R}^N} \rho^m\,dx - \frac{\chi}{p'}\,\int_{\mathbb{R}^N} \left(K_{s/2} \ast \rho\right)^{p'}\,dx.
\end{equation*}
The first step is proving the existence of a {\it discrete minimizer} for a time step $\tau$, which solves the problem 
\begin{equation} \label{discreto}
\inf_{\rho \in \mathcal{Y}_{M,2}} \left(\mathcal{F}_{s,p}(\rho) + \frac{1}{2\,\tau}\,W^2_2(\rho, \rho^0)\right),
\end{equation}
where $W_2$ stands for the Wasserstein distance for the quadratic cost. 
\subsection{Existence and basic properties of discrete minimizers}
We start by proving well-posedness of the minimization problem \eqref{discreto} along with basic estimates and convergence properties of the JKO scheme.
\begin{proposition}[Existence of discrete minimizers] \label{prop:existence}
\MMM Let $1<p<+\infty$ and $0<sp<N$. \KKK
Let $M > 0$ and $m \ge m_c$. If $m = m_c$, assume in addition $M < M_c$. Let $\tau > 0$ and $\rho^0 \in \mathcal{Y}_{M, 2}$. There exists $\rho_* \in \mathcal{Y}_{M, 2}$ attaining the infimum \eqref{discreto}.
\end{proposition}
\begin{proof}
By \cite[Proposition 3]{boz_main}, we infer that the functional to be minimized in \eqref{discreto} is bounded from below over $\mathcal{Y}_{M, 2}$. Let $(\rho_n)_{n \in \mathbb{N}} \subseteq \mathcal{Y}_{M, 2}$ be a minimizing sequence. The sequence $(\rho_n)_{n \in \mathbb{N}}$ is bounded in $L^1(\mathbb{R}^N) \cap L^m(\mathbb{R}^N)$. \MMM This is a consequence of \cite[Proposition 2]{boz_main} if $m=m_c$ and $M<M_c$, and of Lemma \ref{lm:prel_min_mov} if $m>m_c$. \KKK  Possibly up to passing to a not relabeled subsequence, there exists $\rho_* \in L^1_{+}(\mathbb{R}^N) \cap L^m(\mathbb{R}^N)$ such that  $\rho_n \rightharpoonup \rho_*$ in $L^q(\mathbb{R}^N)$, for every $q \in (1, m]$. Moreover, by the triangle inequality 
$$
\sup_{n \in \mathbb{N}} \int_{\mathbb{R}^N} |x|^2\,\rho_n\,dx = \sup_{n \in \mathbb{N}} W_2^2(\rho_n, M\,\delta_0) \le 2\,\left(\sup_{n \in \mathbb{N}} W^2_2(\rho_n, \rho^0) + \int_{\mathbb{R}^N} |x|^2\,\rho^0\,dx\right) < \infty,
$$
we have that $(\rho_n)_{n \in \mathbb{N}}$ is tight, i.e., it satisfies \eqref{tightness}. Then, by Prokhorov's Theorem (see for instance \cite[Theorem 5.1.3]{AGS}, or \cite[pag. 5]{Santambro}), we can also assume that $(\rho_n)_{n \in \mathbb{N}}$ narrowly converges to $\rho_*$ and in particular $\|\rho_*\|_1 = M$. By \cite[Lemma 1.8]{Santambro}, we also have that $\rho_*$ has barycenter in the origin. Moreover, by the lower semicontinuity of the second moments with respect to the narrow convergence (see for instance \cite[Proposition 7.4]{Santambro}), we have $\rho_* \in \mathcal{Y}_{M, 2}$. We claim that $((K_{s/2}*\rho_n)^{p'})_{n \in \mathbb{N}}$ is tight. Indeed, by the triangle inequality 
\[
(K_{s/2}*\rho_n)^{p'}(x) \le 2^{p'-1}\,\left(\left(K_{s/2} * \rho_n\,1_{B_{R/2}}\right)^{p'}(x) +  \left(K_{s/2} * \rho_n\,1_{B^c_{R/2}}\right)^{p'}(x)\right), 
\] 
for $R > 0$ and $x \in \mathbb{R}^N$, thus by integrating over $B^c_R$
\begin{equation} \label{ineq:tight_pot}
\begin{split}
	2^{-\frac{1}{p}}\,\|K_{s/2} *\rho_n\|_{L^{p'}(B^c_R)} &\le \|K_{s/2} * \rho_n\,1_{B_{R/2}}\|_{L^{p'}(B^c_R)} + \|K_{s/2} * \rho_n\,1_{B^c_{R/2}}\|_{L^{p'}(B^c_R)} \\
	&=: \mathcal{A}_1 + \mathcal{A}_2.
\end{split}
\end{equation}
We estimate the last two terms separately. For the first one, we note that
\[
|x-y| \ge |x| - |y| \ge \frac{|x|}{2} + \left(\frac{|x|}{2} - \frac{R}{2}\right) \ge \frac{|x|}{2}, \quad \mbox{ for } x \in B^c_R,\,\,y \in B_{R/2},
\]
thus 
\begin{equation*}
\begin{split}
	\mathcal{A}_1 &= c_{N,s/2}\left(\int_{B^c_{R}} \left(\int_{B_{R/2}} |x-y|^{s-N} \rho_n(y)\,dy\right)^{p'} dx\right)^{\frac{1}{p'}} \\&\le c_{N,s}\sup_{n \in \mathbb{N}} \|\rho_n\|_{1}\,\left(\int_{B^c_{R}}\left(\frac{|x|}{2}\right)^{(s-N)\,p'}dx \right)^{\frac{1}{p'}},
\end{split}
\end{equation*}
which tends to $0$ as $R \nearrow \infty$, being $(s-N)\,p' < -N$.
For the second term, we have 
\[
\mathcal{A}_2 \le \|K_{s/2} * \rho_n\,1_{B^c_{R/2}}\|_{p'} \le \overline{H_s}\,\|\rho_n\,1_{B^c_{R/2}}\|_{(p^*_s)'},
\]
having used the HLS inequality \eqref{hardy} with $r=(p_s^*)'$. Moreover, by Proposition \ref{lm:tight} and since $m > (p^*_s)'$, the thightness of $(\rho_n)_{n \in \mathbb{N}}$ implies the thightness of $\left(\rho_n^{(p^*_s)'}\right)_{n \in \mathbb{N}}$, so we get that $\mathcal{A}_2$ tends $0$ as $R \nearrow \infty$, as well. By recalling \eqref{ineq:tight_pot}, from the last two facts we get our claim. In light of Proposition \ref{prop:traslazioni}, we are now in position to apply the Riesz-Fr\'echet-Kolmogorov theorem obtaining  
\begin{equation} \label{strong_pot}
\lim_{n \to \infty} \|K_{s/2}*\rho_n - K_{s/2}*\rho_*\|_{p'} = 0.
\end{equation}
By \eqref{strong_pot}, by the weak lower semicontinuity of $\|\cdot\|_m$ and by the lower semicontinuity of $W_2(\cdot, \rho^0)$ with respect to the narrow convergence (see for instance \cite[Proposition 7.4]{Santambro}), we get
\[
\mathcal{F}_{s,p}(\rho_*) + \frac{1}{2\,\tau}\,W_2^2(\rho_*, \rho^0) \le \liminf_{n \to \infty} \left(\mathcal{F}_{s,p}(\rho_n) + \frac{1}{2\,\tau}\,W_2^2(\rho_n, \rho^0)\right),
\] 
that is $\rho_*$ attains the infimum of \eqref{discreto}.
\end{proof}
\begin{proposition} \label{prop:min_discreti}
Let $1<p<+\infty$ and $0<sp<N$.
Let $M > 0$ and $m \ge m_c$. If  $m = m_c$, assume in addition $M < M_c$. Let $\tau > 0$ and $\rho^0 \in \mathcal{Y}_{M, 2}$. We set $\rho^0_\tau := \rho^0$ and we let $(\rho^k_{\tau})_{k \in \mathbb{N}}$ be a sequence such that
\begin{equation} \label{min_ricorsione}
\rho^k_{\tau} \in \argmin_{\rho \in \mathcal{Y}_{M, 2}}\left(\mathcal{F}_{s,p}(\rho) +\frac{1}{2\,\tau}\,W_2^2(\rho, \rho_{\tau}^{k-1})\right), \quad k \ge 1,
\end{equation}  
whose existence is guearanteed by {\rm Proposition \ref{prop:existence}}. Then, the following estimates hold for every $k\ge 1$
\begin{equation} \label{step_1_min_mov}
\mathcal{F}_{s,p}(\rho_{\tau}^k) + \frac{1}{2\,\tau}\,\sum_{h=1}^{k} W^2_2(\rho_{\tau}^h, \rho_{\tau}^{h-1}) \le \mathcal{F}_{s,p}(\rho^0) \le \frac{\|\rho^0\|^m_m}{m-1},
\end{equation}
\MMM
\begin{equation} \label{seconda_stima_min_mov}
\frac{\|\rho^k_{\tau}\|_m^m}{2\,(m-1)} \le \frac{\|\rho^0\|_m^m}{m-1} + \mathscr{C} \qquad\mbox{if $m>m_c$}
\end{equation}
\begin{equation}\label{ter_stima_min_mov}
\|\rho^k_{\tau}\|_m^m\le \mathscr C_*\|\rho^0\|_m^m\qquad\mbox{if $m=m_c$ and $M<M_c$},
\end{equation}
where  $\mathscr{C}, \mathscr{C}_*$ are suitable positive constants, only depending on $N,p,s,m,M,\chi$, \KKK and
\begin{equation} \label{momenti}
\int_{\mathbb{R}^N} |x|^2\,\rho^k_\tau(x)\,dx \le 4\,k\,\tau\,\mathcal{F}_{s,p}(\rho^0) + 2\,\int_{\mathbb{R}^N} |x|^2\,\rho^0(x)\,dx.
\end{equation}
\MMM In the case $p=m=2$, $0<\chi<2$, we also have
\begin{equation}\label{quarta_stima_min_mov}
\frac{2-\chi}{2+\chi}\|\rho_\tau^k\|_2^2\le\|\rho^0\|_2^2+\mathscr C_2,
\end{equation}
where $\mathscr C_2$ is defined by \eqref{mathc2}. \KKK	
\end{proposition}
\begin{proof}
By the minimality of each $\rho^h_\tau$, we infer that 
\begin{equation*}
\left(\mathcal{F}_{s,p}(\rho_{\tau}^h) - \mathcal{F}_{s,p}(\rho_{\tau}^{h-1})\right) + \frac{1}{2\,\tau}\,W^{2}_2(\rho_{\tau}^h, \rho_{\tau}^{h-1}) \le 0, \quad \mbox{ for } h = 1, \ldots, k,
\end{equation*}
thus by summing over $h$, we get \eqref{step_1_min_mov}. Inequality \eqref{seconda_stima_min_mov} then follows by \eqref{step_1_min_mov} and \eqref{seconda_stima_min_mov_prel}, being $\mathscr C$ the constant appearing in \eqref{seconda_stima_min_mov_prel}. \MMM Similarly, \eqref{quarta_stima_min_mov} follows from \eqref{step_1_min_mov} and \eqref{fracchi}. \KKK Moreover, \eqref{ter_stima_min_mov} follows from \eqref{step_1_min_mov} and \cite[Proposition 2]{boz_main}. The second moments estimate follows by arguing as in \cite[Proposition 4.2]{HMVV}.
\end{proof}

\begin{proposition} \label{prop:costante_a_tratti}
Let $1<p<+\infty$ and $0<sp<N$.
Let $M > 0$ and $m \ge m_c$. If  $m = m_c$, assume in addition $M < M_c$.
Let $\rho^0 \in \mathcal{Y}_{M, 2}$ and for every $\tau > 0$, let $(\rho^k_{\tau})_{k \in \mathbb{N}}$ be a sequence provided by {\rm Proposition \ref{prop:min_discreti}}. We let 
$\rho_{\tau}(t)$ be defined by \eqref{piecwise_constant_minimizer0}.
For every vanishing sequence of positive numbers $(\tau_n)_{n \in \mathbb{N}}$, there exists a (not relabeled) subsequence  and a function $\rho \in L^\infty((0, +\infty); L^m(\mathbb{R}^N))\cap AC^2_{loc}([0,+\infty);W_2)$ such that  
$\rho_{\tau_n}(t)$ narrowly converge to $\rho(t)$ for every $t \ge 0$.

\end{proposition}
\begin{proof}\MMM
The proof of pointwise narrow convergence to a limit $AC^2_{loc}$ curve in the Wasserstein space is standard and   the same of \cite[Proposition 4.3]{HMVV}, by taking into account  \eqref{step_1_min_mov} and the boundedness from below of functional $\mathcal F_{s,p}$ over $\mathcal Y_{M,2}$  following from \eqref{seconda_stima_min_mov_prel} and \cite[Proposition 2]{boz_main}. \MMM
It is obtained with an the application of the Ascoli-Arzel\`a theorem to the family of piecewise constant solution $\{\rho_\tau(t):\tau\in (0,1);\; t\in[0,T]\}\subset\mathcal Y_{M,2}$, based on the validity of the usual approximate $C^{0,1/2}$ estimate
\begin{equation}\label{equic0}
W_2^2(\rho_\tau(t_1),\rho_\tau(t_2))\le 2 C(t_2-t_1+\tau),\qquad\mbox{ for every $0\le t_1\le t_2\le T$}.
\end{equation}
Indeed, if $m>m_c$, \eqref{equic0} holds by applying \eqref{step_1_min_mov} and \eqref{seconda_stima_min_mov_prel}, with
$C=\tfrac{1}{m-1}\|\rho^0\|_m^m+\mathscr C$ and $\mathscr C$ is the constant appearing in \eqref{seconda_stima_min_mov_prel}. If $m=m_c$, \eqref{equic0} is obtained from \eqref{step_1_min_mov}, taking into account that $\mathcal F_{s,p}\ge 0$ as seen from \cite[Proposition 2]{boz_main}.	The uniform bounds on $L^m(\mathbb R^N)$ norms of $\rho$ follow from \eqref{seconda_stima_min_mov}-\eqref{ter_stima_min_mov}.
\KKK
\end{proof}
\MMM	\begin{remark}\label{uniformremark}\rm
In the case $p=m=2$, assuming $0<\chi<2$, \eqref{equic0} holds with $C=\|\rho^0\|_2^2+\mathscr C_2$, where $\mathscr C_2$ is the constant from \eqref{mathc2}, which is easily seen to vanish as $s\to0$ under the assumption $0<\chi<2$. This can be obtained by combining \eqref{step_1_min_mov} and \eqref{fracchi}, recalling that $0<\chi<2$ so that \eqref{fracchi} entails $\mathcal F_{s,2}(\rho)\ge-\mathscr C_2$.
In particular, in this case the constant $C$ in \eqref{equic0} is seen to stay bounded as $s\to0$.
\end{remark} \KKK

We next obtain a weak form of the Euler-Lagrange equation satisfied by discrete minimizers. The strong form will be proved at the end of this section.

\begin{proposition} 
Let $1 < p< \infty$ and $0 < s\,p < N$. Let $M> 0$ and $m \ge m_c$. If  $m = m_c$, assume in addition $M < M_c$.  Let $\rho^0 \in \mathcal{Y}_{M, 2}$ and $\tau > 0$. If $\rho_* \in \mathcal{Y}_{M, 2}$ attains the infimum \eqref{discreto} and $T_*$ is the unique optimal transport map from $\rho_*(x)\,dx$ to $\rho^0(x)\,dx$, then  
\begin{equation} \label{eq-euler-lagrange}
\begin{split}
	&\frac{1}{\tau}\int_{\mathbb{R}^N} (T_*-I)\cdot \nabla \varphi\,\rho_*\,dx =- \int_{\mathbb{R}^N}  \left(\rho_*^m + \frac{\chi}{p'} \left(K_{s/2} * \rho_*\right)^{p'} \right) \Delta \varphi\,dx \\
	&\quad-\chi\int_{\mathbb{R}^N}\left(K_{s/2}*\rho_*\right)^{p'-1}(x)\left(\int_{\mathbb{R}^N}\nabla K_{s/2}(x-y)\cdot \left(\nabla \varphi(x) - \nabla \varphi(y)\right) \rho_*(y) dy\right) dx, 
\end{split}
\end{equation} 
for every $\varphi \in C^\infty_0(\mathbb{R}^N)$, where $I$ is the identity map on $\mathbb R^N$. 
\end{proposition}
\medskip
\begin{proof}
We take $\varphi \in C^\infty_0(\mathbb{R}^N)$ satisfying 
\begin{equation} \label{compatibile}
\int_{\mathbb{R}^N} \rho_*\,\nabla \varphi\,dx = 0,
\end{equation}
and set \[
\varphi_\varepsilon(x) := x + \varepsilon\,\nabla \varphi(x), \quad x \in \mathbb{R}^N.
\]
We observe that, by arguing as in the end of the proof of \cite[Proposition 4.4]{HMVV}, \eqref{compatibile} is not a restrictive assumption. We consider the push-forward measure $(\varphi_\varepsilon)_{\#}(\rho_*(x)dx)$ of $\rho_*(x)dx$ induced by $\varphi_\varepsilon$. By the change of variable formula for integrals, we can infer that 
\begin{equation} \label{push-meas-density}
(\varphi_\varepsilon)_{\#}(\rho_*(x)dx) = \rho_\varepsilon(y)dy, \quad \mbox{ where } \rho_\varepsilon(y) := \rho_*(\varphi_\varepsilon^{-1}(y))\,|{\rm det}\left(J(\varphi_\varepsilon^{-1})(y)\right)| \in \mathcal{Y}_M.
\end{equation}  
The claimed conclusion will follow by imposing the first order criticality condition 
\begin{equation} \label{condizione-el}
\frac{d}{d\varepsilon}\left(\mathcal{F}_{s,p}(\rho_\varepsilon) + \frac{1}{2\,\tau} W_2^2(\rho_\varepsilon, \rho^0)\right) \biggr\rvert_{\varepsilon = 0} = 0.
\end{equation} 
Observe that, since $J(\varphi_\varepsilon) = I + \varepsilon\,\nabla^2 \varphi$, we have 
\begin{equation} \label{exp-taylor}
{\rm det}\left(J(\varphi_\varepsilon)\right) = 1 + \varepsilon\,\Delta \varphi + o(\varepsilon), \quad \mbox{ uniformly as } \varepsilon \rightarrow 0,
\end{equation}
see for instance \cite[Lemma 17.4]{Mag}. By arguing as in \cite[Proposition 4.4]{HMVV}, we have 
\begin{equation} \label{derivata-por-medium}
\frac{d}{d\varepsilon} \left(\frac{1}{m-1}\,\int_{\mathbb{R}^N} \rho_\varepsilon(x)^mdx\right)  \biggr\rvert_{\varepsilon = 0} = - \int_{\mathbb{R}^N} \rho_*^m\Delta\varphi\, dx,
\end{equation}
and 
\begin{equation} \label{derivata-wass}
\frac{d}{d\varepsilon} \left(\frac{1}{2\,\tau} W_2^2(\rho_\varepsilon, \rho^0)\right)  \biggr\rvert_{\varepsilon = 0} = \frac{1}{\tau}\int_{\mathbb{R}^N} (I-T_*)\cdot \nabla \varphi \,\rho_*\, dx.
\end{equation}
We just need to compute $\frac{d}{d\varepsilon} \|K_{s/2} * \rho_\varepsilon\|_{p'}^{p'}$. By \eqref{exp-taylor}, if
\begin{equation} \label{chang-var}
x = \varphi_\varepsilon(u), \quad y = \varphi_\varepsilon(v) 
\end{equation}
we have 
\begin{equation*}
\begin{split}
	dx = \left(1 + \varepsilon \Delta \varphi(u) + o(\varepsilon)\right)du, \quad	dy = \left(1 + \varepsilon \Delta \varphi(v) + o(\varepsilon)\right)dv
\end{split}
\end{equation*}
for small $|\varepsilon|$ . Then, by performing the change of variables \eqref{chang-var} and using \eqref{push-meas-density}
\begin{equation*}
\begin{split}
	&\int_{\mathbb{R}^N} \left(K_{s/2} * \rho_\varepsilon\right)^{p'} dx = \int_{\mathbb{R}^N} \left(\int_{\mathbb{R}^N} c_{N, s/2}\,|x - y|^{s-N} \rho_\varepsilon(y) dy\right)^{p'}dx \\
	&= \int_{\mathbb{R}^N} \left(\int_{\mathbb{R}^N} c_{N, s/2}\,|(u-v) + \varepsilon\left(\nabla \varphi(u) - \nabla \varphi(v)\right)|^{s-N}\rho_*(v)dv\right)^{p'} du \\&\qquad + \varepsilon \int_{\mathbb{R}^N} \left(\int_{\mathbb{R}^N} c_{N, s/2}\,|(u-v) + \varepsilon (\nabla \varphi(u) - \nabla \varphi(v))|^{s-N} \rho_*(v)dv\right)^{p'} \Delta \varphi(u) du \\
	&\qquad + o(\varepsilon) \int_{\mathbb{R}^N} \left(\int_{\mathbb{R}^N} c_{N, s/2}\,|(u-v) + \varepsilon (\nabla \varphi(u) - \nabla \varphi(v))|^{s-N} \rho_*(v)dv\right)^{p'}du \\
	&=: \mathcal{A}_1 + \mathcal{A}_2 + \mathcal{A}_3. 
\end{split} 
\end{equation*}
We now take $|\varepsilon| < (2\,\|\nabla \varphi\|_\infty)^{-1}$ so that, by the triangle inequality and by using the Lipschitz continuity of $\varphi$, we get 
\begin{equation*}
\begin{split}
	\left|(u-v) + \varepsilon\,(\nabla \varphi(u) - \nabla \varphi(v))\right| \ge \Big||u-v| - |\varepsilon|\,|\nabla \varphi(u) - \nabla \varphi(v)|\Big|
	\ge 2\,|u-v|,
\end{split}
\end{equation*}
for $u, v \in \mathbb{R}^N$, $u \neq v$. By spending the last estimate and using that $\|K_{s/2}*\rho_*\|_{p'} < \infty$ (by the HLS inequality), we can use Lebesgue's Dominated Convergence Theorem for all the three integrals above. This yields   
\begin{equation*}
\left(\frac{d}{d\varepsilon} \mathcal{A}_2\right) \biggr \rvert_{\varepsilon = 0} = \int_{\mathbb{R}^N} \left(K_{s/2}*\rho_*\right)^{p'} \Delta \varphi\,du, \qquad 	\left(\frac{d}{d\varepsilon} \mathcal{A}_3\right) \biggr \rvert_{\varepsilon = 0} = 0.
\end{equation*}
For $\mathcal{A}_1$, by using also Fubini's Theorem, we get 
\begin{equation*}
\begin{split}
	&\left(\frac{d}{d\varepsilon} \mathcal{A}_1\right) \biggr \rvert_{\varepsilon = 0} = \\&= 
	p'(s-N)\int_{\mathbb{R}^N}\left(K_{s/2}*\rho_*\right)^{p'-1}(u)\left(\int_{\mathbb{R}^N} |u-v|^{s-N-2} (u-v)\cdot \left(\nabla \varphi(u) - \nabla \varphi(v)\right) \rho_*(v) dv\right) du\\ 
	&=p'\int_{\mathbb{R}^N}\left(K_{s/2}*\rho_*\right)^{p'-1}(u)\left(\int_{\mathbb{R}^N}\nabla K_{s/2}(u-v)\cdot \left(\nabla \varphi(u) - \nabla \varphi(v)\right) \rho_*(v) dv\right) du.
\end{split}
\end{equation*}
Thus, by  \eqref{condizione-el} and by \eqref{derivata-por-medium}-\eqref{derivata-wass}, this yields \eqref{eq-euler-lagrange}.
\end{proof}

\subsection{Regularity of discrete minimizers} We consider the entropy functional 
\begin{equation} \label{defi_functional_G}
\mathcal{G}_m(\rho) := \begin{cases}
\displaystyle \int_{\mathbb{R}^N} \rho\,\log \rho\,dx, &\quad \mbox{ if } m=2, \\
\\
\displaystyle  \frac{1}{m-2}\,\int_{\mathbb{R}^N} \rho^{m-1}\,dx, &\quad \mbox{ if } m > 2, 
\end{cases}
\end{equation} 
for $\rho \in L^1_{+}(\mathbb{R}^N)$ with $\int_{\mathbb{R}^N} |x|^2\,\rho(x)\,dx < \infty$. 
\MMM	In order to obtain improved regularity of discrete minimizers of the JKO scheme, we shall take advantage of the flow interchange technique introduced in \cite{MMS}. We refer in particular to the formulation in \cite[Proposition 4.3]{LMS} and \cite[Proposition 3.3]{LM}, that can be applied thanks to the geodesic convexity property of functional $\mathcal G_m$ from \eqref{defi_functional_G}. \KKK
We first derive a regularity result for minimizers under assumption \eqref{A1}. In the special case $p=m=2$, we can include an analysis of the limiting behavior as $s \searrow 0$ for the relevant constants involved in the estimates. 

\begin{proposition}\label{prop:improved_p_maggiore2}
Assume \eqref{A1}, let $M>0$,  $\tau > 0$, $\rho^0 \in \mathcal{Y}_{M, 2}$ and let
$$\rho_* \in \argmin_{\rho \in \mathcal{Y}_{M,2}} \left(\mathcal{F}_{s,p}(\rho) + \frac{1}{2\,\tau}\,W^2_2(\rho, \rho^0)\right).$$
Then, we have $\rho_*^{m-1} \in \dot{W}^{1,2}(\mathbb{R}^N)$ \MMM and for every $0 < \delta < 1/(m-1)$ there exists a constant $\mathcal{D} = \mathcal{D}(N,s,m,p, M, \chi,\delta)> 0$ such that
\begin{equation} \label{improved_reg_estimate}
\|\nabla \rho_*^{m-1}\|_{2}^2 \le 
\frac{\mathcal{D}}{\delta}			+ \frac{\mathcal{G}_m(\rho^0) - \mathcal{G}_m(\rho_*)}{\delta\,\tau}.
\end{equation}
\end{proposition}
\begin{proof}
Let $\rho_*$ be as in the statement. Observe that, under our assumptions, we have $m \ge 2 > m_c$, thus its existence is granted by Proposition \ref{prop:existence}, and moreover $\rho_*\in L^2(\mathbb R^N)$.  We consider the unique solution $u(t, x)$ of the following porous medium equation with initial datum $\rho_*$, that is,
\begin{equation} \label{calore}
\begin{aligned}
	\begin{cases}
		\partial_t u &= \Delta u^{m-1}, \\
		u(0) &= \rho_*. 
	\end{cases}
\end{aligned}
\end{equation}
We recall that by \cite[Theorem 9.12 \& Proposition 9.13]{Vazquez}, the equation \eqref{calore} holds pointwisely a.e. $(t, x) \in [0, +\infty) \times \mathbb{R}^N$, $u \in C^0([0, +\infty); L^1(\mathbb{R}^N))$ and $\nabla u^{m-1} \in L^2((0, T) \times \mathbb{R}^N)$, for $T > 0$. The map $t \mapsto \|u(t)\|_m^m$ is nonincreasing, absolutely continuous on $[0, T]$ and 
\begin{equation*}
\frac{1}{m-1}\,\frac{d}{dt} \int_{\mathbb{R}^N} u(t, x)^m dx = -\frac{m}{m-1} \int_{\mathbb{R}^N} |\nabla u(t, x)^{m-1}|^2 dx,
\end{equation*} 
for a.e. $t > 0.$ \MMM Similarly, the map $t\mapsto \|K_{s/2}\ast u(t)\|_{p'}^{p'}$ is absolutely continuous on $[0,T]$. \KKK By using \eqref{calore}, Plancherel's theorem and integrating by parts we get 
\begin{equation*} \label{forse}
\begin{split}
	\frac{1}{p'}\,\frac{d}{dt} \int_{\mathbb{R}^N} (K_{s/2} * u)^{p'}(t,x)\,dx &= \int_{\mathbb{R}^N} \mathcal{K}_{s,p}(u)\,\Delta u^{m-1}(t, x)\,dx \\
	&= - \int_{\mathbb{R}^N} \nabla \mathcal{K}_{s,p}(u)\cdot\nabla u^{m-1}(t, x)\,dx \\
	&\ge - \frac{1}{2\,\eta}\,\|\nabla u^{m-1}(t)\|_2^2 - \frac{\eta}{2}\,\|\nabla \mathcal{K}_{s,p}(u)(t)\|^2_2,
\end{split}
\end{equation*} 
for a.e. $ t > 0$ and for every $\eta > 0$, where in the last line we used Cauchy-Schwarz and Young's inequalities.	By spending the last two information, from the Fundamental Theorem of Calculus we infer that  for every $t>0$
\begin{equation} \label{paradiso}
\begin{split}
	&\frac{\mathcal{F}_{s,p}(\rho^*) - \mathcal{F}_{s, p}(u(t))}{t} = -\frac{1}{t}\,\int_{0}^t \frac{d}{d\,\tau}\mathcal{F}_{s,p}(u(\tau)) \,d\tau\\
	&= \frac{1}{t}\,\frac{m}{m-1}\int_0^t \int_{\mathbb{R}^N} |\nabla u(\tau, x)^{m-1}|^2 dx\,d\tau - \frac{\chi}{t}\,\int_{0}^t \int_{\mathbb{R}^N} \nabla \mathcal{K}_{s, p}(u(\tau, x)) \cdot \nabla u(\tau, x)\,dx\,d\tau\\
	&\ge \frac{1}{t}\,\left[\left(\frac{m}{m-1}-\frac{\chi}{2\,\eta}\right)\,\int_0^t \int_{\mathbb{R}^N} |\nabla u(\tau, x)^{m-1}|^2 dx\,d\tau - \frac{\chi\,\eta}{2}\,\int_0^t \int_{\mathbb{R}^N} |\nabla \mathcal{K}_{s, p}(u(\tau, x))|^2 dx\,d\tau\right].
\end{split}
\end{equation}
To estimate the integrand of the last term, we can use \eqref{inferno} and Young's inequality with conjugate exponents $r := 1/\beta$ and $r' := 1/(1-\beta)$, being $r, r' >1$. We obtain
\begin{equation*}
\begin{split}
	\|\nabla \mathcal{K}_{s,p}(u(t))\|^2_2 \le \varepsilon\,\beta\,\|\nabla u(t)^{m-1}\|^2_2 + \mathcal{C}^2\,(1-\beta)\,\varepsilon^{-\frac{\beta}{1-\beta}}\,\|u(t)\|_1^{\frac{2\,\alpha}{1-\beta}},
\end{split}
\end{equation*}
for every $\varepsilon > 0$ and $t \ge 0$. By spending this information in \eqref{paradiso}, we infer 
\begin{equation*} 
\begin{split}
	\frac{\mathcal{F}_{s,p}(\rho^*) - \mathcal{F}_{s, p}(u(t))}{t} &\ge \frac{1}{t}\,\left(\frac{m}{m-1}- \frac{\chi}{2\,\eta} - \frac{\varepsilon\,\beta\,\chi\,\eta}{2}\right)\,\int_{0}^t \int_{\mathbb{R}^N} |\nabla u(\tau, x)^{m-1}|^2\,dx\,d\tau \\&\qquad - \frac{\mathcal{C}^2\,\chi\,\eta}{2\,t}\,(1-\beta)\,\varepsilon^{-\frac{\beta}{1-\beta}}\,\int_0^t \|u(\tau)\|_1^{\frac{2\,\alpha}{1-\beta}} d\tau\\
	&\ge \frac{1}{t}\,\left(\frac{m}{m-1}- \frac{\chi}{2\,\eta} - \frac{\varepsilon\,\beta\,\chi\,\eta}{2}\right)\,\int_{0}^t \int_{\mathbb{R}^N} |\nabla u(\tau, x)^{m-1}|^2\,dx\,d\tau \\&\qquad - \frac{\mathcal{C}^2\,\chi\,\eta}{2}\,(1-\beta)\,\varepsilon^{-\frac{\beta}{1-\beta}}\,M^{\frac{2\,\alpha}{1-\beta}},
\end{split}
\end{equation*}
for every $\eta, \varepsilon > 0$, where in the last line we take into account that the $L^1$ norm is preserved, being $\rho^* \ge 0$. 
In particular, for every $0 < \delta < 1/(m-1)$, we can take 
\begin{equation*}
\eta = \frac{\chi}{2}, \qquad \varepsilon = \frac{4}{\beta\,\chi^2}\,\left(\frac{1}{m-1}-\delta\right),
\end{equation*} 
thus the last estimate yields 
\begin{equation} \label{derivata_funzionale_lower_bound}
\begin{split}
	\frac{\mathcal{F}_{s,p}(\rho^*) - \mathcal{F}_{s, p}(u(t))}{t} &\ge \frac{\delta}{t}\,\int_{0}^t \int_{\mathbb{R}^N} |\nabla u(\tau, x)^{m-1}|^2\,dx\,d\tau \\&\quad - \frac{\mathcal{C}^2\,\chi^2}{4}\,(1-\beta)\,\left(\frac{4}{\beta\,\chi^2}\,\left(\frac{1}{m-1}-\delta\right)\right)^{-\frac{\beta}{1-\beta}}\,M^{\frac{2\,\alpha}{1-\beta}}.
\end{split}
\end{equation}
In particular
\begin{equation*}
\limsup_{t \to 0} \frac{\mathcal{F}_{s,p}(\rho_*) - \mathcal{F}_{s,p}(u(t))}{t} > -\infty
\end{equation*}
and we can use \cite[Proposition 4.3]{LMS}, as done in \cite[Proposition 4.8]{HMVV}, to infer that 
\begin{equation*}
\begin{split}
	\limsup_{t \to 0} \frac{\mathcal{F}_{s, p}(\rho_*) - \mathcal{F}_{s, p}(u(t))}{t} \le \frac{\mathcal{G}_m(\rho^0) - \mathcal{G}_m(\rho_*)}{\tau}.
\end{split}
\end{equation*}
Then, by \eqref{derivata_funzionale_lower_bound} and by using the generalized de l'Hospital rule for the $\liminf$ of a quotient, we get
\begin{equation*}
\begin{split}
	\liminf_{t \to 0} \int_{\mathbb{R}^N} |\nabla u(t, x)^{m-1}|^{2}dx \le \frac{\mathcal{D}}{\delta}
	+ \frac{\mathcal{G}_m(\rho^0) - \mathcal{G}_m(\rho_*)}{\delta\,\tau}.
\end{split}
\end{equation*}
Eventually, by \MMM the weak lower semicontinuity of the $L^2$ norm, we have the weak $L^2(\mathbb R^N)$ convergence of $\nabla u(t)^{m-1}$ to some $w$ as $t\to 0.$ Since $u(t)\to \rho_*$ strongly in $L^{m-1}(\mathbb R^N)$ by the continuity in $L^{m-1}(\mathbb R^N)$ of the solution to \eqref{calore}, we have the identification of the limit $w=\nabla \rho_*^{m-1}$ 
and we can infer the desired conclusion. \KKK
\end{proof}
\begin{remark} \label{rmk:asym}
The constant $\mathcal{D}$ of \eqref{improved_reg_estimate} is given by 
\begin{equation}
\mathcal{D} = \frac{\mathcal{C}^2\,\chi^2}{4}\,(1-\beta)\,\left(\frac{4}{\beta\,\chi^2}\,\left(\frac{1}{m-1}-\delta\right)\right)^{-\frac{\beta}{1-\beta}}\,M^{\frac{2\,\alpha}{1-\beta}},
\end{equation}
\MMM where $\mathcal{C}, \alpha ,\beta$ are provided \KKK by Lemma \ref{lm:inferno}. In particular, if $p = m = 2$, by recalling the explicit expression of $\mathcal{C}$,  see Remark \ref{rmk:inferno}, we infer that  
\begin{equation*}
0 < \chi < 2 \quad \Longrightarrow \quad \lim_{s \to 0} \mathcal{D} = 0,
\end{equation*}
for $0 < \delta < 1-\chi^2/4.$ On the other hand, we also have  for every $0 < \delta < 1$ 
\begin{equation*}
\chi \ge 2 \quad \Longrightarrow \quad \lim_{s \to 0} \mathcal{D} = +\infty.
\end{equation*}

\end{remark}

\begin{proposition}\label{prop:improved_p_minore_2}
Assume \eqref{A2}, let $\tau > 0,$ $\rho^0 \in \mathcal{Y}_{M, 2}$ and $$\rho_* \in \argmin_{\rho \in \mathcal{Y}_{M,2}} \left(\mathcal{F}_{s,p}(\rho) + \frac{1}{2\,\tau}\,W^2_2(\rho, \rho^0)\right).$$ Then, we have $\rho_*^{m-1} \in \dot{W}^{1,2}(\mathbb{R}^N)$ and 
\begin{equation*}
\|\nabla \rho_*^{m-1}\|_2^2 \le 
\mathcal{E}\,M^{2\,\alpha}\,\|\rho_*\|_m^{2\,\beta}+ \frac{\mathcal{G}_m(\rho^0) - \mathcal{G}_m(\rho_*)}{\tau},
\end{equation*}
for a constant $\mathcal{E} = \mathcal{E}(N,s,m,p, \chi, M)> 0$, \MMM where $\alpha=\alpha(p,m,s,N)$ and $\beta=\beta(p,m,s,N)$ are given in {\rm Lemma \ref{lm:case_p_minore2}}. \KKK
\end{proposition}
\begin{proof}
Let $\rho_*\in L^{m}(\mathbb R^N)$ be as in the statement. Its existence is granted by Proposition \ref{prop:existence}, in light of our assumptions on $m,M$. By arguing as in the beginning of the proof of Proposition \ref{prop:improved_p_maggiore2}, we have 
\begin{equation*} \label{ineq:derivata}
\begin{split}
	\frac{\mathcal{F}_{s,p}(\rho^*) - \mathcal{F}_{s, p}(u(t))}{t} \ge& \frac{1}{t}\,\left(\frac{m}{m-1}-\frac{\chi}{2\,\eta}\right)\,\int_0^t \int_{\mathbb{R}^N} |\nabla u(\tau, x)^{m-1}|^2 dx\,d\tau\\
	&- \frac{1}{t}\,\frac{\chi\,\eta}{2}\,\int_0^t \int_{\mathbb{R}^N} |\nabla \mathcal{K}_{s, p}(u(\tau, x))|^2 dx\,d\tau,
\end{split}
\end{equation*}
for every $\eta > 0$, where $u$ is the unique solution of \eqref{calore}. By \eqref{stima_p_minore2} we get
\begin{equation*}
\begin{split}
	\frac{\mathcal{F}_{s,p}(\rho^*) - \mathcal{F}_{s, p}(u(t))}{t} &\ge \frac{1}{t}\,\left(\frac{m}{m-1}-\frac{\chi}{2\,\eta}\right)\,\int_0^t \int_{\mathbb{R}^N} |\nabla u(\tau, x)^{m-1}|^2 dx\,d\tau \\
	&\quad - \frac{\mathcal{C}^2}{t}\,\frac{\chi\,\eta}{2}\int_0^t \|u(\tau)\|_1^{2\,\alpha}\|u(\tau)\|_m^{2\,\beta}d\tau\\
	&\ge \frac{1}{t}\,\left(\frac{m}{m-1}-\frac{\chi}{2\,\eta}\right)\,\int_0^t \int_{\mathbb{R}^N} |\nabla u(\tau, x)^{m-1}|^2 dx\,d\tau  \\
	& \quad - \frac{\mathcal{C}^2\,\chi\,\eta}{2}\, M^{2\,\alpha}\|\rho_*\|_m^{2\,\beta},
\end{split}
\end{equation*}
for every $\eta > 0$, where in the last line we take into account that $L^m$ norm decreases along the solution of \eqref{calore} and the $L^1$ norm is preserved. Since $m' > 1$, we can take 
\begin{equation*}
\eta= \frac{\chi}{2\,(m'-1)},
\end{equation*}
to infer that 
\begin{equation*}
\begin{split}
	\frac{\mathcal{F}_{s,p}(\rho^*) - \mathcal{F}_{s, p}(u(t))}{t} \ge \frac{1}{t}\,\int_{0}^{t} \int_{\mathbb{R}^N} |\nabla u(\tau, x)^{m-1}|^2 dx\,d\tau - \frac{\mathcal{C}^2\,\chi^2}{4}\,M^{2\,\alpha}\|\rho_*\|_m^{2\,\beta}.
\end{split}
\end{equation*}
This entails the claimed estimate by arguing as in the proof of Proposition \ref{prop:improved_p_maggiore2}. 
\end{proof}
\begin{proposition} \label{prop:improved3}
Under the Assumption \eqref{A3}, let $M>0$, $\tau > 0$, $\rho^0 \in \mathcal{Y}_{M,2}$ and
\begin{equation*}
\rho_* \in \argmin_{\rho \in \mathcal{Y}_{M,2}} \left(\mathcal{F}_{s,p}(\rho) + \frac{1}{2\,\tau}\,W^2_2(\rho, \rho^0)\right).
\end{equation*}
Then, we have have $\rho_*^{m-1} \in \dot{W}^{1,2}(\mathbb{R}^N)$ and 
\begin{equation*}
\|\nabla \rho_*^{m-1}\|_2^2 \le 
\mathcal{B}\,M^\nu\,\|\rho_{*}\|_{m}^{\mu}+ \frac{\mathcal{G}_m(\rho^0) - \mathcal{G}_m(\rho_*)}{\tau},
\end{equation*}
for a suitable constant $\mathcal{B} = \mathcal{B}(N,s,m,p, \chi)> 0$ and suitable exponents $\mu = \mu(N,s,m,p)$, $\nu = \nu(N,s,m,p) > 0$.  
\end{proposition}
\begin{proof}
The proof is the same as  that of Proposition \ref{prop:improved_p_minore_2}, by taking into account Lemma \ref{lm:gradient3}. 
\end{proof}

\subsection{Euler-Lagrange equation in strong form}\label{elsub}

By taking advantage the regularity of minimizers obtained in Propositions \ref{prop:improved_p_maggiore2}-\ref{prop:improved_p_minore_2}-\ref{prop:improved3}, we can rewrite the Euler-Lagrange equation \eqref{eq-euler-lagrange} in a stronger form. It reads as follows
\begin{lemma} 	\label{lm:el_forte}
Assume that at least one of the three hypotheses \eqref{A1}, \eqref{A2},  \eqref{A3} holds. Let $M>0$, $\tau > 0$, $\rho^0 \in \mathcal{Y}_{M,2}$ and
\begin{equation*}
\rho_* \in \argmin_{\rho \in \mathcal{Y}_{M,2}} \left(\mathcal{F}_{s,p}(\rho) + \frac{1}{2\,\tau}\,W^2_2(\rho, \rho^0)\right),
\end{equation*}
and let $T_*$ be the unique optimal transport map from $\rho_*(x)\,dx$ to $\rho^0(x)\,dx$. Then, we have  
\begin{equation} \label{euler-lagrange-improved} 
\begin{split}
	\frac{1}{\tau}\int_{\mathbb{R}^N} (T_*-I)\cdot \nabla &\varphi\,\rho_*\,dx = \int_{\mathbb{R}^N} v_*\cdot \nabla \varphi\,\rho_*\,dx, \quad \forall \varphi \in C^\infty_0(\mathbb{R}^N),
\end{split}
\end{equation} 
where $I$ is the identity map and  
\begin{equation*}
v_* := \frac{m}{m-1}\,\nabla \rho_*^{m-1} - \chi\,\nabla \mathcal{K}_{s,p}(\rho_*).
\end{equation*} 
Moreover, there holds 
\begin{equation} \label{dissipation1}
\int_{\mathbb{R}^N} |v_*|^2\,\rho_*\,dx = \frac{1}{\tau^2}\,W_2^2(\rho_*, \rho^0). 
\end{equation}
\end{lemma}
\begin{proof} 
{\it \underline{Case of assumptions {\rm \eqref{A1} or \eqref{A3}}}.} Let $\varphi \in C^\infty_0(\mathbb{R}^N)$. We will prove that 
\begin{equation} \label{eq:el-approx}
\begin{split}
	&\int \left(K_{s/2}*\rho_*\right)^{p'-1}(x)\left(\int\nabla K_{s/2}(x-y)\cdot \left(\nabla \varphi(x) - \nabla \varphi(y)\right) \rho_*(y) dy\right) dx \\
	&= -\frac{1}{p'}\,\int_{\mathbb{R}^N} \left(K_{s/2}*\rho_{*}\right)^{p'} \Delta \varphi\,dx +\int_{\mathbb{R}^N}\rho_*\,\nabla \varphi\cdot \nabla \mathcal{K}_{s,p}(\rho_*)\,dx.
\end{split}
\end{equation}
In light of Euler-Lagrange equation \eqref{eq-euler-lagrange}, this would give \eqref{euler-lagrange-improved}. 

\MMM		
By either Proposition \ref{prop:improved_p_maggiore2} or Proposition \ref{prop:improved3}, we have $\rho_*^{m-1}\in \dot W^{1,2}(\mathbb R^N)$, therefore $\rho_*$ satisfies the requirements of Lemma \ref{lm:inferno}. By repeating the arguments in the proof of Lemma \ref{lm:inferno}, we deduce $\rho_*\in L^r(\mathbb R^N)$ for every $1\le r<(2^*(m-1))$, $K_{s/2}\ast\rho_*\in L^r(\mathbb R^N)$ for every $1_s^*<r<(2^*(m-1))_s^*$ and $\rho_*\in W^{1/(m-1),2(m-1)}(\mathbb R^N)$. Thus $(K_{s/2}\ast\rho_*)^{p'-1}\in L^{r/(p'-1)}(\mathbb R^N)$ for every $1_s^*<r<(2^*(m-1))_s^*$, in particular $(K_{s/2}\ast\rho_*)^{p'-1}\in L^2(\mathbb R^N)$.
In light of \cite[Corollary 2.7]{ComiStefani2}, the last information implies that 
\begin{equation}\label{NL2}{\rm div}^{1-s}_{\rm NL}\left(\left(K_{s/2}*\rho_{*}\right)^{p'-1}, \nabla \varphi\right) \in L^2(\mathbb{R}^N),\end{equation}
where the nonlocal divergence is defined in \eqref{divNL},
while \cite[Corollary 2.3]{ComiStefani2} implies $\mathrm{div}^{1-s}(\nabla\varphi)\in L^\infty(\mathbb R^N)$.
\KKK	
Therefore, from Fubini's Theorem, by adding and subtracting $\left(K_{s/2}*\rho_{*}\right)^{p'-1}(y)$ and by arguing as in the proof of \cite[Lemma 2.9]{ComiStefani2}, we can write\footnote{In comparison  with the notation of \cite{ComiStefani2}, we have $K_{s/2} = (N-s)\,I_{1-s}$ for the Riesz's kernel and $c_{N, s/2} = \mu_{N, 1-s}/(N-s)$ for the normalization constant.} 
\begin{equation} \label{dai}
\begin{split}
	&\int \left(K_{s/2}*\rho_*\right)^{p'-1}(x)\left(\int\nabla K_{s/2}(x-y)\cdot \left(\nabla \varphi(x) - \nabla \varphi(y)\right) \rho_*(y)\,dy\right) dx \\
	&= -\int \rho_*(y)\,\left({\rm div}_{\rm NL}^{1-s}\left(\left(K_{s/2}*\rho_*\right)^{p'-1}, \nabla \varphi\right)(y) + (K_{s/2}*\rho_*)^{p'-1}(y)\,{\rm div}^{1-s} (\nabla \varphi)(y)\right)\,dy \\
	&= -\int  \rho_{*}(y)\left({\rm div}^{1-s}\left((K_{s/2}*\rho_*)^{p'-1}\,\nabla \varphi\right)(y) - \nabla \varphi(y) \cdot \nabla \mathcal{K}_{s,p}(\rho_{*})(y)\right)\,dy,
\end{split}
\end{equation} 
where in the last line we used the Leibniz rule \cite[Theorem 1.2]{ComiStefani2} for the fractional divergence, see \eqref{sleib}, and the identity $\nabla^{1-s} f = \nabla \left(K_{s/2}*f\right)$. 

Our goal will be to prove that
\begin{equation} \label{claim-p>2}
\begin{split}
	\int \rho_*\,{\rm div}^{1-s}\left(\left(K_{s/2}* \rho_*\right)^{p'-1}\,\nabla \varphi\right)\,dy = \frac{1}{p'}\,\int \left(K_{s/2}*\rho_*\right)^{p'}\,\Delta \varphi\,dy, 
\end{split}
\end{equation}
by a standard (yet delicate) approximation argument. We notice indeed that \eqref{claim-p>2} and \eqref{dai} yield  \eqref{eq:el-approx}. 

In order to prove \eqref{claim-p>2}, let $R'>R> 0$ be such that ${\rm spt}(\varphi) \subset\subset B_R $ and 
\begin{equation} \label{l1}
\int_{B_{R'}} \rho_{*}\,dx \ge \frac{M}{2},
\end{equation}
and let $(\eta_\varepsilon)_{\varepsilon > 0}$ be a family of standard mollifiers, with $\int_{B_\varepsilon}\eta_\varepsilon(x)\,dx=1$. By standard properties of the mollification and by  \cite[Theorem 6.62]{Leoni_fractional}, we have that $\rho_\varepsilon\in C^\infty(\mathbb{R}^N)$,
\begin{equation}\label{mollconv}
\lim_{\varepsilon\to 0}\rho_\varepsilon = \rho_* \mbox{ in } W^{1/(m-1), 2\,(m-1)}(\mathbb{R}^N) \quad \mbox{ and } \quad  \lim_{\varepsilon \to 0}\rho_\varepsilon = \rho \mbox{ in } L^1(\mathbb{R}^N)\MMM\cap L^{2(m-1)}(\mathbb R^N)\KKK,
\end{equation} 
and then from Proposition \ref{prop:lift}, since $m\ge 2$, we get 
\MMM
\begin{equation}\label{sigmaconv} 
\begin{split}
	K_{s/2} *\rho_\varepsilon \rightarrow  K_{s/2} *\rho_*, \quad \mbox{ in } W^{\sigma, 2\,(m-1)}(\mathbb{R}^N),\qquad\mbox{for every }\;\; \frac{1}{m-1}\le \sigma\le \frac{1}{m-1}+s.
\end{split}
\end{equation}
In particular we can select $\sigma\in (1-s,1)$: indeed, under assumption \eqref{A1} we have $\tfrac1{m-1}>1-s$, while under assumption \eqref{A3} we have $s\ge 1/2$.\KKK

From \cite[Lemma 6.17 \& Theorem 11.16]{Leoni_fractional} and by taking into account that $1/(m-1) +s \ge 1$, this entails that
\begin{equation*} \label{lift}
\begin{split}
	K_{s/2} *\rho_\varepsilon \rightarrow  K_{s/2} *\rho_*, \quad \mbox{ in } W^{\sigma, 2\,(m-1)}(\mathbb{R}^N),\quad \mbox{ for every } 0 < \sigma \le 1.
\end{split}
\end{equation*}
Moreover, we observe that for every  $x\in B_{R'}$ there holds
\begin{equation*} \label{12}
\left(	K_{s/2}*\rho_{*}\right)(x) = c_{N,s/2}\,\int_{\mathbb{R}^N} |x-y|^{s-N}\,\rho_{*}(y)\,dy \ge  \left(2\,R'\right)^{s-N}\,\frac{M}{2} =: C_{R', M} > 0,
\end{equation*}
since $x\in B_{R'}$ and $y\in B_{R'}$ imply $|x-y|\le 2R'$, and having
used \eqref{l1}.
This fact, along with the associative properties of convolution, yields that for every $x \in B_R$ and every $0<\varepsilon <R'-R$  
there holds
\begin{equation*} \label{13}
\begin{split}
	\left(	K_{s/2}*\rho_\varepsilon\right)(x) = \left(	(K_{s/2}*\rho_{*})*\eta_\varepsilon\right)(x) = \int_{B_\varepsilon} (K_{s/2}*\rho_{*})(x-y) \eta_\varepsilon(y)\,dy \ge C_{R', M}.
\end{split}
\end{equation*}
\MMM	If we define  the globally Lipschitz continuous  function $f:\mathbb R\to\mathbb R$ as 
\begin{equation*}
f(t):= \begin{cases}
	t^{p'-1}, \quad &\mbox{ if } t \in [C_{R', M}, +\infty), \\
	C_{R',M}^{p'-2}\,t_+, \quad &\mbox{ if } t \in (-\infty, C_{R', M}),
\end{cases}
\end{equation*}
we see therefore that $(K_{s/2}\ast \rho_\varepsilon)^{p'-1}\,\nabla\varphi=f(K_{s/2}\ast\rho_\varepsilon)\,\nabla\varphi$ for every small enough $\varepsilon$ and similarly $(K_{s/2}\ast \rho_*)^{p'-1}\,\nabla\varphi=f(K_{s/2}\ast\rho_*)\,\nabla\varphi$, since ${\rm spt}(\varphi) \subset\subset B_R$. 
By the latter fact, by the embedding properties of Besov spaces, see \cite[Section 2.3.2, Proposition 2]{Triebel_book}, and by the continuity in Besov spaces of the operator $u\mapsto u\nabla\varphi$ for $\varphi \in C^\infty_0(\mathbb R^N)$, see \cite[Section 3.3.1, Lemma]{Triebel_book}, we deduce
\begin{equation}\label{fier}\begin{aligned}
	&\|\left(\left(K_{s/2}*\rho_{\varepsilon}\right)^{p'-1} - \left(K_{s/2}*\rho\right)^{p'-1} \right)\,\nabla \varphi\|_{B^{1-s}_{2\,(m-1), 1}(\mathbb{R}^N)}\\
	&\qquad\le
	C \,\|\left(\left(K_{s/2}*\rho_{\varepsilon}\right)^{p'-1} - \left(K_{s/2}*\rho\right)^{p'-1} \right)\,\nabla \varphi\|_{B^{\sigma}_{2\,(m-1), 2(m-1)}(\mathbb{R}^N)}\\
	&\qquad\le C \|\left(f\left(K_{s/2}*\rho_{\varepsilon}\right) - f\left(K_{s/2}*\rho\right) \right)\,\nabla \varphi\|_{{\sigma,2\,(m-1)}}
	\\
	&\qquad\le C
	\|f(\left(K_{s/2}*\rho_{\varepsilon}\right) - f\left(K_{s/2}*\rho\right) \|_{{\sigma,2(m-1)}},
	\end{aligned}\end{equation}
	where at each step $C$ denotes  a generic not relabeled positive constant, and where we have also used the standard identification of $B^{\sigma}_{2\,(m-1), 2\,(m-1)}(\mathbb R^N)$ with $W^{\sigma,2(m-1)}(\mathbb R^N)$, since $1-s<\sigma<1$, see \eqref{besovnorm}.  From \eqref{fier}, \eqref{sigmaconv} and Proposition \ref{prop:nemitski}, we conclude that 
	\begin{equation}\label{besovconv}\left(K_{s/2}*\rho_{\varepsilon}\right)^{p'-1}\to \left(K_{s/2}*\rho_{*}\right)^{p'-1}\quad \mbox{in  $\;B^{1-s}_{2\,(m-1), 1}(\mathbb R^N)\quad$ as $\varepsilon\to0$}.
	\end{equation}
	\KKK
Since, by the triangle inequality and by using \cite[Corollary 2.3]{ComiStefani2}, we have 
\begin{equation*} \label{unif3}
\begin{split}
	&\left|\int \rho_\varepsilon\,{\rm div}^{1-s}\left(\left(K_{s/2}* \rho_\varepsilon\right)^{p'-1}\,\nabla \varphi\right)\,dy - \int \rho_*\,{\rm div}^{1-s}\left(\left(K_{s/2}* \rho_*\right)^{p'-1}\,\nabla \varphi\right)\,dy\right| \\
	&\le \left|\int \left(\rho_\varepsilon-\rho_*\right)\,{\rm div}^{1-s}\left(\left(K_{s/2}* \rho_\varepsilon\right)^{p'-1}\,\nabla \varphi\right)\,dy\right|  \\&\quad + \left|\int \rho_*\,\left({\rm div}^{1-s}\left(\left(K_{s/2}* \rho_\varepsilon\right)^{p'-1}\,\nabla \varphi\right)-{\rm div}^{1-s}\left(\left(K_{s/2}* \rho_*\right)^{p'-1}\,\nabla \varphi\right)\right)\,dy\right| 
	\\ 
	&\MMM\le C\,\|\rho_{\varepsilon}-\rho_{*}\|_{(2\,(m-1))'} \left[\left(K_{s/2}*\rho_{\varepsilon}\right)^{p'-1}\,\nabla \varphi\right]_{B^{1-s}_{(2\,(m-1)), 1}(\mathbb{R}^N)} \\&\MMM\quad + C\,\|\rho_{*}\|_{(2\,(m-1))'}\,\left[\left(\left(K_{s/2}*\rho_{\varepsilon}\right)^{p'-1} - \left(K_{s/2}*\rho\right)^{p'-1} \right)\,\nabla \varphi\right]_{B^{1-s}_{(2\,(m-1)), 1}(\mathbb{R}^N)},\KKK
\end{split}
\end{equation*}
by \eqref{mollconv} and \eqref{besovconv} we deduce
\begin{equation} \label{unif4}
\lim_{\varepsilon \to 0}\int \rho_\varepsilon\,{\rm div}^{1-s}\left(\left(K_{s/2}* \rho_\varepsilon\right)^{p'-1}\,\nabla \varphi\right)\,dy = \int \rho_*\,{\rm div}^{1-s}\left(\left(K_{s/2}* \rho_*\right)^{p'-1}\,\nabla \varphi\right)\,dy.
\end{equation}
On the other hand,
from \eqref{hardy} and interpolation inequalities, we have 
\begin{equation*}
\begin{split}
	\|K_{s/2}*\left(\rho_{\varepsilon} -\rho_{*}\right)\|_{p'} \le H_s\,\|\rho_{\varepsilon} -\rho_{*}\|_{\left(p^*_s\right)'} \le H_s\,\|\rho_{\varepsilon} -\rho_{*}\|^{\vartheta}_{1}\,\|\rho_{\varepsilon} -\rho_{*}\|^{1-\vartheta}_{2\,(m-1)},
\end{split}
\end{equation*}
for a suitable $\vartheta \in (0,1)$, and so by \eqref{mollconv} we have as $\varepsilon\to 0$
\begin{equation} \label{intermedio}
K_{s/2}*\rho_{\varepsilon} \to K_{s/2}*\rho_{*} \quad \mbox{ in } L^{p'}(\mathbb{R}^N). 
\end{equation}
Then, by using the elementary inequality 
\begin{equation*}
|a^{p'} - b^{p'}|\le p'\,|a-b|\,\left(a^{p'-1} + b^{p'-1}\right), \quad \mbox{ for } a, b \ge 0,
\end{equation*}
and H\"older's inequality, we have 
\begin{equation*}
\left\|\left(K_{s/2}*\rho_\varepsilon\right)^{p'} - \left(K_{s/2}*\rho_*\right)^{p'}\right\|_1 \le p'\,\left\|K_{s/2}*\left(\rho_{\varepsilon}-\rho_*\right)\right\|_{p'}\,\left(\|K_{s/2}*\rho_{\varepsilon}\|^{p'-1}_{p'} + \|K_{s/2}*\rho_{*}\|^{p'-1}_{p'}\right).
\end{equation*}
By \eqref{intermedio}, this yields
$
\left(K_{s/2}*\rho_\varepsilon\right)^{p'} \to \left(K_{s/2}*\rho_*\right)^{p'}$ in  $L^1(\mathbb{R}^N)$,
and then we have
\begin{equation} \label{rhs-claim}
\lim_{\varepsilon \to 0} \int  \left(K_{s/2}*\rho_{\varepsilon}\right)^{p'}\,\Delta \varphi\,dy =  \int  \left(K_{s/2}*\rho_{*}\right)^{p'}\,\Delta \varphi\,dy.
\end{equation} 

Eventually, by exploiting the classical and fractional integration by parts formula of \cite[Lemma 2.5]{ComiStefani} (feasible in light of the regularity of the functions $(\rho_{\varepsilon})_{\varepsilon > 0}$ and $(K_{s/2}*\rho_{\varepsilon})_{\varepsilon > 0}$) and recalling \eqref{weak_grad}, we have 
\begin{equation}
\begin{split}
	\int \rho_\varepsilon\,{\rm div}^{1-s}\left(\left(K_{s/2}* \rho_\varepsilon\right)^{p'-1}\,\nabla \varphi\right)\,dy &=-\int_{B_R} \nabla(K_{s/2}*\rho_{\varepsilon})\left(K_{s/2}* \rho_\varepsilon\right)^{p'-1}\,\nabla \varphi\,dy\\
	&= -\frac{1}{p'}\int_{B_R} \nabla\left(K_{s/2}*\rho_{\varepsilon}\right)^{p'}\,\nabla \varphi\,dy\\
	&= \frac{1}{p'}\int_{B_R} \left(K_{s/2}*\rho_{\varepsilon}\right)^{p'}\,\Delta \varphi\,dy.
\end{split}
\end{equation}

By combining \eqref{unif4} and \eqref{rhs-claim}, we eventually get \eqref{claim-p>2}. As recalled at the beginning of the proof, this yields \eqref{euler-lagrange-improved} which in turn entails that $\tau\,v_*\,\rho_* = \left(T_*-I\right)\,\rho_*$ a.e. in $\mathbb{R}^N$. By using that $W_2^2(\rho_*, \rho^0) = \int_{\mathbb{R}^N} |T_*-I|^2\,\rho_*\,dx$, we also get \eqref{dissipation1}. 
\vskip.2cm \noindent 
{\it \underline{Case of assumptions {\rm \eqref{A2}}}.} Let $\varphi$, $B_R$, $\eta_\varepsilon$ as before. \MMM By taking into account Proposition \ref{prop:improved_p_minore_2} 
we have $\rho_*^{m-1}\in \dot W^{1,2}(\mathbb R^N)$, therefore $\rho_*$ satisfies again the requirements of Lemma \ref{lm:inferno}. By repeating the arguments in the proof of Lemma \ref{lm:inferno}, we still  deduce $\rho_*\in L^r(\mathbb R^N)$ for every $1\le r<(2^*(m-1))$, $K_{s/2}\ast\rho_*\in L^r(\mathbb R^N)$ for every $1_s^*<r<(2^*(m-1))_s^*$ and $\rho_*\in W^{1/(m-1),2(m-1)}(\mathbb R^N)$. By arguing as in the proof of Lemma \ref{lm:case_p_minore2}, since $m>N/s$, we also have $K_{s/2}\ast\rho_*\in L^\infty(\mathbb R^N)$, in particular $(K_{s/2}\ast\rho_*)^{p'-1}\in L^2(\mathbb R^N)$ since the map $t\mapsto t^{p'-1}$ is locally Lipschitz.
Therefore we get \eqref{NL2} and
\KKK we can argue as in the previous case to infer \eqref{dai}. 

Below, we will prove \eqref{claim-p>2} with a slightly different argument, by exploiting this time the superlinearity of the power $p'-1$ and assumption \eqref{A2}. As before, we notice indeed that the validity of \eqref{claim-p>2} allows to get the desired conclusion.

\MMM By Proposition \ref{prop:lift}, we get $K_{s/2}\ast\rho_*\in W^{\sigma_0,2(m-1)}$ for every $\tfrac1{m-1}\le \sigma_0\le \tfrac{1}{m-1}+s $. In particular, since $1/2\le s\le 1$, we get
\begin{equation*} \label{bo1}
K_{s/2}*\rho_{*} \in L^\infty(\mathbb{R}^N) \cap W^{\sigma, 2\,(m-1)}(\mathbb{R}^N), \quad \mbox{ for some }  \sigma \in (1-s,1).  
\end{equation*}
By the previous considerations and \cite[Lemma 1]{boz_main}, we have
\begin{equation}\label{bo-1} 
\begin{split}
	\rho_\varepsilon\rightarrow\rho_*\quad\mbox{ in } L^{(2(m-1))'}(\mathbb R^N),\qquad 	K_{s/2} *\rho_\varepsilon \rightarrow  K_{s/2} *\rho_* \quad \mbox{ in } L^\infty(\mathbb{R}^N) \cap W^{\sigma, 2\,(m-1)}(\mathbb{R}^N).
\end{split}
\end{equation}
Taking into account the uniform $L^\infty(\mathbb R^N)$ bound on $K_{s/2}\ast\rho_\varepsilon$, the fact that $p'>2$ and Proposition \ref{prop:nemitski}, we see that \eqref{fier} is still true, and moreover by \eqref{bo-1} the left hand side of \eqref{fier} vanishes as $\varepsilon\to0$.
We can therefore repeat the arguments of the previous case to deduce \eqref{unif4}. Moreover, \eqref{bo-1} entails \eqref{rhs-claim}. \KKK
As in the previous case, the latter and  \eqref{unif4} entail  \eqref{claim-p>2}.
\end{proof}
On the sequence of discrete minimizers provided by Proposition \ref{prop:min_discreti}, the previous result reads as follows 
\begin{corollary} 
Assume that at least one of the three hypotheses \eqref{A1}, \eqref{A2},  \eqref{A3} holds.  Let $(\rho^k_{\tau})_{k \in \mathbb{N}}$ be a sequence of discrete minimizers from \eqref{min_ricorsione} and let $T_{k}^{k-1}$ be the unique optimal tranport map from $\rho_\tau^{k}\,dx$ to $\rho_{\tau}^{k-1}\,dx$. We set  
\begin{equation*}
v_\tau^k := \frac{m}{m-1}\,\nabla (\rho_\tau^k)^{m-1} - \chi\,\nabla \mathcal{K}_{s,p}(\rho_\tau^k), \quad k \in \mathbb{N}. 
\end{equation*}
Then, we have 
\begin{equation}\label{tothelimit}
\frac{1}{\tau}\int_{\mathbb{R}^N} (T_k^{k-1}-I)\cdot \nabla \varphi\,\rho_\tau^{k}\,dx = \int_{\mathbb{R}^N} v_\tau^k\cdot \nabla \varphi\,\rho_\tau^k\,dx, \quad \forall \varphi \in C^\infty_0(\mathbb{R}^N),
\end{equation}
for every $k \ge 1$, and moreover 
\begin{equation} \label{dissipation}
\int_{\mathbb{R}^N} |v_\tau^k|^2\,\rho_\tau^k\,dx = \frac{1}{\tau^2}\,W_2^2(\rho_\tau^k, \rho_\tau^{k-1}). 
\end{equation}
\end{corollary}
\section{Convergence to a solution and proof of the main results}\label{section:proof}
\subsection{Space-time a prirori estimates and convergence}
We next derive time integrated estimates for the piecewise contant interpolation \eqref{piecwise_constant_minimizer0} of the discrete minimizers, whose existence is ensured by Proposition \ref{prop:existence}. As before, we give two separate statements according to the three different sets of assumptions we are considering.

\begin{proposition} \label{prop:integrated_p_maggiore2}
Under the assumption \eqref{A1}, let $(\rho^k_{\tau})_{k \in \mathbb{N}}$ be a sequence of discrete minimizers from \eqref{min_ricorsione} and let $\rho_{\tau}$ be its piecewise constant interpolation \eqref{piecwise_constant_minimizer0}. 
Then, for every $k \ge1$, we have 
\begin{equation*}
\begin{split}
	\int_{\mathbb{R}^N} |\nabla (\rho_\tau^k(x)^{m-1})|^2dx \le \frac{\mathcal{G}_m(\rho_\tau^{k-1}) - \mathcal{G}_m(\rho_\tau^k)}{\delta\,\tau} + \frac{\mathcal{D}}{\delta}, 
\end{split}
\end{equation*}
for every $0 < \delta < 1/(m-1)$, where the constant $\mathcal{D}$ is the one appearing in {\rm Proposition \ref{prop:improved_p_maggiore2}}.
Moreover, we have 
\begin{equation} \label{integrated_tesi1}
\begin{split}
	\int_{0}^{T} \int_{\mathbb{R}^N} |\nabla (\rho_{\tau}(t, x))^{m-1}|^2 dx\,dt \le \frac{\mathcal{A}_1}{\delta} + \frac{\mathcal{A}_2}{\delta}\,(T + \tau), 
\end{split}
\end{equation}
for every $T>0$ and $0 < \delta < 1/(m-1)$, where $\mathcal{A}_1, \mathcal{A}_2 > 0$ are constants depending only on $N,s,p,m, M, \chi$, $\|\rho^0\|_m$ and $\int_{\mathbb R^N}|x|^2\rho^0(x)\,dx$ (\MMM with $\mathcal A_2$ also depending on $\delta$\KKK).  

\end{proposition}
\begin{proof}
The first claimed estimate follows from Proposition \ref{prop:improved_p_maggiore2}. This also entails that
\begin{equation} \label{integrated_1}
\begin{split}
	&\int_{0}^{T} \int_{\mathbb{R}^N} |\nabla (\rho_{\tau}(t, x))^{m-1}|^2 dxdt \\ &\le \int_{0}^{\lceil T/\tau \rceil\,\tau} \int_{\mathbb{R}^N} |\nabla (\rho_{\tau}(t, x))^{m-1}|^2 dxdt = \tau\sum_{k=1}^{\lceil T/\tau \rceil} \int_{\mathbb{R}^N} |\nabla (\rho_{\tau}^k(x))^{m-1}|^2 dx \\
	&\le \frac{\left(\mathcal{G}_m(\rho^0) - \mathcal{G}_m(\rho_\tau^{\lceil T/\tau \rceil})\right)}{\delta} + \frac{\mathcal{D}}{\delta}\,(T+\tau),
\end{split}
\end{equation} 
where we also used that $\lceil T/\tau \rceil \le (T+\tau)/\tau.$
We now observe that for every $k\ge 0$ there holds
\begin{equation} \label{oss_functional_G}
\mathcal{G}_m(\rho_\tau^k) \le 	\|\rho_\tau^k\|_m^m + c_{m, M},
\end{equation}
for every $m \ge 2$, for a constant $c_{m, M} \ge 0$. Indeed, by recalling \eqref{defi_functional_G}, if $m > 2$ by interpolation and by Young's inequality 
\begin{equation*}
\begin{split}
	\mathcal{G}_m(\rho^k_\tau) \le \frac1{m-2}\,M^{\frac1{m-1}}\,\|\rho^k_\tau\|_m^{\frac{m\,(m-2)}{m-1}} \le \|\rho_\tau^k\|_m^m + c_{m,M}.
\end{split}
\end{equation*}
If $m = 2$, then \eqref{oss_functional_G} is a consequence of the trivial inequality $\rho\,\log \rho \le \rho^2$, and $c_{2,M}=0$.  
By the Carleman's estimate \cite[Lemma 2.2]{BlaCalCar} (only needed if $m=2$) and by using  \eqref{momenti}-\eqref{oss_functional_G}, for every $k \in \mathbb{N}$ we infer that for a constant $\bar c_{N,M}$, we have
\begin{equation} \label{carleman}
\begin{split}
	&|\mathcal{G}_m(\rho_\tau^k)| \le \mathcal{G}_m(\rho_\tau^k) + \frac{1}{2}\int_{\mathbb{R}^N} |x|^2 \rho_\tau^k(x)  dx + \bar c_{N,M}\\
	&\le \|\rho_\tau^k\|_m^m + c_{m, M} +\bar c_{N,M} + 2\,k\,\tau \mathcal{F}_{s,p}(\rho^0) + \int_{\mathbb{R}^N} {|x|^2} \rho^0(x)\,dx 
	\le 2\left(1 + \frac{k\,\tau}{m-1}\right)\|\rho^0\|_m^m + c_{3}, 			\end{split} 
	\end{equation}
	with \[c_3:=2(m-1)\mathscr C+c_{m,M}+\bar c_{N,M}+\int_{\mathbb R^N}|x|^2\rho^0(x)\,dx,
	\]
	\MMM where in the last line of \eqref{carleman} we used \eqref{seconda_stima_min_mov} and $\mathscr C$ is the constant that appears therein. \KKK
	By spending the last estimate and \eqref{oss_functional_G} in \eqref{integrated_1} and using again that $\lceil T/ \tau \rceil \le (T+\tau)/\tau$, we get 
	\begin{equation*}
\begin{split}
	\int_0^T \int_{\mathbb{R}^N} |\nabla \rho_{\tau}^{m-1}|^2 dxdt &\le \frac{1}{\delta}\left(\|\rho^0\|_m^m+c_{m,M}  + 2\,\left(1+ \frac{T+\tau }{m-1}\right)\|\rho^0\|_m^m + c_3\right) + \frac{\mathcal{D}}{\delta}\,(T+\tau),
\end{split}
\end{equation*} 
which yields \eqref{integrated_tesi1} with constants given by 
\begin{equation}\label{a1a2}
\begin{split}
	\mathcal{A}_1:= 3\,\|\rho^0\|_m^m + c_{m,M} + c_3, \qquad \mathcal{A}_2 := \frac{2}{m-1}\|\rho^0\|_m^m + \mathcal{D},
\end{split}
\end{equation}
depending only on  $N,s,p,m, M, \chi$ and $\rho^0$, as desired. 	
\MMM
\end{proof}
\MMM	\begin{remark}\label{nuovounif}\rm
In the case $p=m=2$, assuming $0<\chi<2$, from the first line of \eqref{carleman} we can alternatively estimate with \eqref{fracchi} and get
\[|\mathcal{G}_2(\rho_\tau^k)|\le \left(\frac{2+\chi}{2-\chi}+2k\tau\right)\|\rho^0\|_2^2+\tilde c_3,\qquad\mbox{where}\quad		\tilde c_3=\frac{2+\chi}{2-\chi}\,\mathscr C_2+ \bar c_{N,M}+\int_{\mathbb R^N}|x|^2\rho^0(x)\,dx
\]
and where $\mathscr C_2$ is the constant defined by \eqref{mathc2}, and then from \eqref{integrated_1} we infer
\begin{equation*}
\begin{split}
	\int_0^T \int_{\mathbb{R}^N} |\nabla \rho_{\tau}^{m-1}|^2 dxdt &\le \frac{1}{\delta}\left(\left(1+\frac{2+\chi}{2-\chi}+2(T+\tau)\right)\|\rho^0\|_2^2 + \tilde c_3+\mathcal D(T+\tau)\right),
\end{split}
\end{equation*} 
thus \eqref{integrated_tesi1} holds with $\mathcal A_2$ as in \eqref{a1a2} and with $\mathcal A_1$ this time given by $\mathcal A_1=\frac4{2-\chi}\|\rho^0\|_2^2+\tilde c_3$. Therefore, if
we fix $\delta\in(0,1-\chi^2/4)$, so  that the constant $\mathcal D$ vanishes as $s\to0$ (see Remark \ref{rmk:asym}),  we infer that the constants $\mathcal A_1, \mathcal A_2$ appearing in \eqref{integrated_tesi1}   stay bounded as $s\to0$, since  $\mathscr C_2$ vanishes as $s\to 0$ as already observed in Remark \ref{uniformremark}.
\end{remark} \KKK

\begin{proposition}\label{prop:integrated_p_minore_2}
Under either assumption \eqref{A2} or assumption \eqref{A3}, let $(\rho^k_{\tau})_{k \in \mathbb{N}}$ be a sequence of discrete minimizers from \eqref{min_ricorsione} and let $\rho_{\tau}$ be its piecewise constant interpolation \eqref{piecwise_constant_minimizer0}. 
Then, for every $k \ge1$, we have 
\begin{equation*} 
\int_{\mathbb{R}^N} |\nabla \rho_\tau^k(x)^{m-1}|^2 dx  \le
\frac{\mathcal{G}_m(\rho_\tau^{k-1}) - \mathcal{G}_m(\rho_\tau^k)}{\tau} + \mathcal{A}\,\|\rho_\tau^k\|_m^{\mu},
\end{equation*}
for a constant $\mathcal{A}=\mathcal A(s,M,n,m,\chi,N)$, and for suitable $\mu > 0$ depending only on $N,s,m,p$. Moreover, we have 
\begin{equation*} \label{eq:integrated-minore-2}
\int_0^T \int_{\mathbb{R}^N} |\nabla \rho_\tau(t, x)^{m-1}|^2 dx\,dt  \le
\mathcal{B}_1+ \mathcal{B}_2\,(T+\tau),
\end{equation*}
where $\mathcal{B}_1, \mathcal{B}_2 > 0$ are constants depending only on $N,s,p,m, M, \chi$, $\|\rho^0\|_m$ \MMM and $\int_{\mathbb R^N}|x|^2\rho^0(x)\,dx$. \KKK
\end{proposition}
\begin{proof}
Let us assume \eqref{A2}. The first claimed estimate follow from Proposition \ref{prop:improved_p_minore_2} (\MMM in the following the quantities $\mathcal E$, $\alpha$ and $\beta$ are the ones appearing in  Proposition \ref{prop:improved_p_minore_2}\KKK). We argue as in the proof of Proposition \ref{prop:integrated_p_maggiore2}. \MMM By Proposition \ref{prop:improved_p_minore_2} and \eqref{seconda_stima_min_mov}-\eqref{ter_stima_min_mov}, \KKK we infer that
\begin{equation*}
\begin{split}
	\int_{0}^T \int_{\mathbb{R}^N} |\nabla (\rho_{\tau}(t, x))^{m-1}|^2 dx\,dt
	&\le \tau\,\sum_{k=1}^{\lceil T/\tau \rceil} \int_{\mathbb{R}^N} |\nabla (\rho_{\tau}^k(x))^{m-1}|^2 dx \\
	&\le \mathcal{G}_m(\rho^0) - \mathcal{G}_m(\rho_\tau^{\lceil T/\tau \rceil}) \\&\quad + \mathcal{E}\,M^{2\,\alpha}(c_1\,\|\rho^0\|_m + c_2)^{2\,\beta}\,(T+\tau),
\end{split}
\end{equation*}
for suitable constants $c_1,c_2$ depending only $N,s,p,m,M,\chi$. \MMM Since $m>N/s\ge 2$, we have ${\mathcal G}_m\ge 0$ and we conclude.

In the case of assumption \eqref{A3}, the argument is the same, with the addition of the Carleman inequality if $m=2$ for estimating the negative part of $\mathcal G_2$ as in the proof of Proposition \ref{prop:integrated_p_maggiore2}, and therefore the constant $\mathcal B_1$ will also depend on the second moment of $\rho^0$.
\end{proof}

\begin{theorem}[Convergence] \label{lm:forte} 
\MMM Assume that at least one of the three hypotheses \eqref{A1}, \eqref{A2},  \eqref{A3} holds. 
Let the vanishing sequence $(\tau_n)_{n\in\mathbb N}$, the sequence of discrete solutions $(\rho_{\tau_n})_{n\in\mathbb N}$ and the limit function $\rho\in AC^2_{loc}([0,+\infty);W_2)\cap L^\infty((0,+\infty);L^m(\mathbb R^N))$ be as in {\rm Proposition \ref{prop:costante_a_tratti}}, (i.e., $\rho_{\tau_n}(t)$ narrowly converge to $\rho(t)$ as $n\to\infty$, for every $t\ge 0$).
Then,
\KKK
\begin{equation}\label{lista}
\begin{split}
	&\rho_{\tau_n} \to \rho \mbox{ strongly in } L^2((0, T) \times \mathbb{R}^N);\\
	&K_{s/2}*\rho_{\tau_n} \to K_{s/2}*\rho_{\tau}  \mbox{ strongly in } L^{p'}((0, T)\times \mathbb{R}^N);\\ 
	&\MMM\mathcal K_{s,p}(\rho_{\tau_n})\to\mathcal K_{s,p}(\rho) \mbox{ strongly in } L^{p_s^*}((0, T)\times \mathbb{R}^N);\KKK\\
	&\MMM \nabla \rho_{\tau_n}^{m-1}\to\nabla \rho^{m-1}\mbox{ and }\; \nabla \mathcal K_{s,p}(\rho_{\tau_n})\to\nabla \mathcal K_{s,p}(\rho) \mbox{ weakly in } L^2((0, T) \times \mathbb{R}^N).\KKK
\end{split}
\end{equation}  
\end{theorem}
\begin{proof} 
\MMM	We notice that since $m\ge 2$, by interpolation we get
\begin{equation}\label{L^2L^2}
\int_0^T\|\rho_{\tau_n}(t)\|_2^2\,dt\le M^{(2m-4)/(2m-2)}\int_0^T\|\rho_{\tau_n}(t)\|_m^{m'}\,dt\le C_*T
\end{equation}
where $C_*$ is a suitable positive constant, only depending on $N,p,s,m,M,\chi$ and $\mathcal \|\rho^0\|_m$, which can be obtained by applying \eqref{seconda_stima_min_mov}-\eqref{ter_stima_min_mov}. 
Since we already know that $\rho_{\tau_n}(t)$ narrowly converge to $\rho(t)$ for every $t\ge 0$, we deduce from \eqref{L^2L^2} that $\rho_{\tau_n}\rightharpoonup\rho$ weakly in $L^2((0,T);L^2(\mathbb R^N))$.

By the integrated estimates established in Proposition \ref{prop:integrated_p_maggiore2} and Proposition \ref{prop:integrated_p_minore_2}, we infer that $(\nabla \rho_{\tau_n}^{m-1})_{n \in \mathbb{N}}$ is weakly compact in $L^2((0, T); L^2(\mathbb{R}^N))$ and also that
\begin{equation} \label{boundedness}
\begin{split}
	\left(\frac{1}{T} \int_{0}^T [\rho_{\tau_n}(t)]^{2}_{\frac{1}{m-1}, 2\,(m-1)}\,dt\right)^{m-1} &\le \frac{1}{T}\int_{0}^{T}[\rho_{\tau_n}(t)]^{2\,(m-1)}_{\frac{1}{m-1}, 2\,(m-1)}\,dt\\
	&\le \frac{c_{N,m}}{T}\int_{0}^{T} \|\nabla \rho_{\tau_n}^{m-1}\|_2^2\,dt \le \mathcal{C},
\end{split}
\end{equation}
for a constant $\mathcal{C}$ depending only on $N,s,m,p, M, \chi, \|\rho^0\|_m$, the second moment of $\rho^0$ and $T$, where we also used Jensen's inequality and Proposition \ref{mirlemma}. Moreover, a combination of interpolation inequalities  with Sobolev (for $N\ge 3$) or Nash (for $N=2$) inequality entails
\[\begin{aligned}
M^{-{2(N+2)(m-2)}/{N}}\int_0^T\|\rho_{\tau_n}(t)\|_2^{{2(N+2)(2m-3)}/{N}}\,dt&\le \int_0^T\|\rho_{\tau_n}(t)\|_{2(m-1)}^{2(N+2)(m-1)/N}\,dt\\&\le K_N\,\int_{0}^T\|\rho_{\tau_n}(t)\|_{m-1}^{4/N}\,\|\nabla \rho_{\tau_n}(t)^{m-1}\|_2^2\,dt,
\end{aligned}\]
where $K_N$ is the constant from the Sobolev or the Nash inequality.
By interpolating the $L^{m-1}$ norm between $L^1$ and $L^m$ and by using the uniform bound on $L^m$ norms coming from \eqref{seconda_stima_min_mov}-\eqref{ter_stima_min_mov}, and then using \eqref{boundedness}, we deduce 
\begin{equation}\label{boundedness2}
M^{-{2(N+2)(m-2)}/{N}}\int_0^T\|\rho_{\tau_n}(t)\|_2^{{2(N+2)(2m-3)}/{N}}\,dt\le \int_0^T\|\rho_{\tau_n}(t)\|_{2(m-1)}^{2(N+2)(m-1)/N}\,dt\le \mathcal C_0
\end{equation}
where $\mathcal C_0$ is another constant depending only on $T, N,p,s,m,M,\chi$, $\|\rho^0\|_m$ and the second moment of $\rho^0$.
By \eqref{boundedness}-\eqref{boundedness2}, the sequence $(\rho_{\tau_n})_{n\in\mathbb N}$ is uniformly bounded in $L^2((0,T);W^{1/(m-1),2(m-1)})$. Such a sequence is also uniformly bounded in $L^2((0,T);L^1(\mathbb R^N,(1+|x|^2)dx))$, as indeed the uniform bound on second moments follows from \eqref{equic0}. Since $W^{1/(m-1),2(m-1)}(\mathbb R^N)\cap L^1(\mathbb R^N,(1+|x|^2)dx)$ compactly embeds into $L^2(\mathbb R^N)$, taking into account the time equicontinuity property \eqref{equic0} satisfied by the sequence $(\rho_{\tau_n})_{n\in\mathbb N}$, we are in a position to apply \cite[Theorem 2]{RS}, as done in \cite[Theorem 5.1]{LM}, to infer that $\rho_{\tau_n}$ converge to $\rho$ in $\mathcal M((0,T);L^2(\mathbb R^N))$, i.e., $\|\rho_{\tau_n}(t)-\rho(t)\|_2\to0$ in measure on $(0,T)$. 	But \eqref{boundedness2} implies, since $(N+2)(2m-3)>N$, that $\|\rho_{\tau_n}(t)-\rho(t)\|_2^2$ is uniformly integrable on $(0,T)$. We obtain therefore that $\rho_{\tau_n}\to \rho$ strongly in $L^2((0,T);L^2(\mathbb R^N))$. 

We claim that \begin{equation}\label{sconve}K_{s/2}\ast\rho_{\tau_n}(t)\to K_{s/2}\ast\rho(t)\quad\mbox {strongly in $L^{p'}(\mathbb R^N)$ for a.e. $t\in(0,T)$},\end{equation} up to extraction of a subsequence. Indeed, the strong $L^2((0,T);L^2(\mathbb R^N))$ convergence of $\rho_{\tau_n}$ to $\rho$ implies that $\rho_{\tau_n}(t)$ strongly converge to $\rho(t)$ in $L^2(\mathbb R^N)$,  for a.e. $t\in(0,T)$, up to subsequences.   
The uniform boundedness of $\rho_{\tau_n}(t)$ in $L^m(\mathbb R^N)$ for every $t$ then implies that in the full set of times $t$ for which $\rho_{\tau_n}(t)$ strongly converge to $\rho(t)$ in $L^2(\mathbb R^N)$,  the strong convergence of $\rho_{\tau_n}(t)$ to $\rho(t)$ also occurs in $L^r(\mathbb R^N)$ for every $r\in(1,m)$  and thus \eqref{hardy} entails  $K_{s/2}\ast\rho_{\tau_n}\to K_{s/2}\ast	\rho(t)$ strongly in $L^r(\mathbb R^N)$ for every $r\in(1_s^*,m_s^*)$. We notice that $p'>1_s^*$ since $sp<N$. Moreover, under assumption \eqref{A2} we have $m_s^*=+\infty$ since $m>N/s$, else under assumptions \eqref{A1} and \eqref{A3} we have $p'<2_s^*\le m_s^*$ since $m\ge 2$ and $p\ge 2$. Therefore $p'\in(1_s^*,m_s^*)$ and the claim is proven. 

Form \eqref{sconve} and \eqref{hardy} it follows that
\[\begin{aligned}&(K_{s/2}\ast\rho_{\tau_n}(t))^{p'-1}\to (K_{s/2}\ast\rho(t))^{p'-1}\quad\mbox {strongly in $L^{p}(\mathbb R^N)$ for a.e. $t\in(0,T)$},\\
&\mathcal K_{s,p}(\rho_{\tau_n}(t))\to \mathcal K_{s,p}(\rho(t))\quad\mbox {strongly in $L^{p_s^*}(\mathbb R^N)$ for a.e. $t\in(0,T)$}.\end{aligned}\]
By applying 	\eqref{hardy} twice we see that
$
\|\mathcal K_{s,p}(\rho_{\tau_n}(t))\|_{p_s^*}\le C_{N,s, p}\|\rho_{\tau_n}(t)\|_{(p_s^*)'}^{p'-1}
$ for every $t\ge 0,$
and the same for $\rho$. Since $(p_s^*)'\le m$ is always true, following from $p\ge 2$ under \eqref{A1} and \eqref{A3}, and  from $m>N/s$ in the
case 
of assumption \eqref{A2}, after interpolation between $L^1$ and $L^m$ norms we get therefore
$\|\mathcal K_{s,p}(\rho_{\tau_n}(t))\|_{p_s^*}+\|\mathcal K_{s,p}(\rho(t))\|_{p_s^*}\le \tilde C$
for every $t\ge0$, where $\tilde C$ is a constant only depending on $M,\chi, s,p,m, N$ and $\|\rho^0\|_m$, obtained by applying \eqref{seconda_stima_min_mov}-\eqref{ter_stima_min_mov}. Then the second and third properties of \eqref{lista} follow by dominated convergence. The last property of \eqref{lista} then follows from \eqref{boundedness}-\eqref{boundedness2}, by taking into account also the gradient estimates of Lemma \ref{lm:inferno}, Lemma \ref{lm:case_p_minore2} and Lemma \ref{lm:gradient3}, yielding that $(\nabla \mathcal{K}_{s,p}(\rho_{\tau_n}))_{n \in \mathbb{N}}$ is weakly compact in $L^2((0, T); L^2(\mathbb{R}^N))$.
\KKK
\end{proof}

\subsection{Energy Dissipation Inequality} 

Following \cite[Section 6.2]{LMS}, we introduce the  De Giorgi variational interpolation to get the actual energy dissipation inequality of the dynamics. Namely, given $\tau > 0$ and $\rho^0 \in \mathcal{Y}_{M,2}$, we set $\widetilde{\rho}_\tau(0) := \rho_\tau^0$ and  
\begin{equation} \label{de-giorgi-interpolant}
\widetilde{\rho}_\tau(t) \in \argmin_{\rho \in \mathcal{Y}_{M, 2}}  \left(\mathcal{F}_{s,p}(\rho) + \frac{1}{2\,(t-(k-1)\,\tau)} W_2^2(\rho, \rho^{k-1}_\tau)\right), \quad t \in ((k-1)\,\tau, k\,\tau],\,\, k \ge 1,
\end{equation}
where $(\rho_{\tau}^k)_{k \in \mathbb{N}}$ is a sequence of discrete minimizers provided by Proposition \ref{prop:min_discreti}. For $t > 0$, we also set 
\begin{equation}\label{vv}
v_\tau(t):= \frac{m}{m-1}\,\nabla \rho_{\tau}(t)^{m-1} - \chi\,\nabla \mathcal{K}_{s,p}(\rho_\tau(t)),\quad \widetilde{v}_\tau(t):= \frac{m}{m-1}\,\nabla \widetilde{\rho}_{\tau}(t)^{m-1} - \chi\,\nabla \mathcal{K}_{s,p}(\widetilde{\rho}_\tau(t)).
\end{equation}
where $\rho_{\tau}(t)$ is the piecewise contant interpolation of $(\rho_{\tau}^k)_{k \in \mathbb{N}}$ given by Proposition \ref{prop:costante_a_tratti}.

\begin{proposition}
\MMM
Assume that at least one of the three hypotheses \eqref{A1}, \eqref{A2},  \eqref{A3} holds. \KKK If $\widetilde{\rho}_\tau(t)$ is given by \eqref{de-giorgi-interpolant} we have that $\widetilde{\rho}_\tau(t)^{m-1} \in \dot{W}^{1,2}(\mathbb{R}^N)$, for every $t > 0$. Moreover, there holds the following discrete energy estimate
\begin{equation} \label{ineq:discrete-energy}
\frac{1}{2}\,\int_0^{n\,\tau} \int_{\mathbb{R}^N} |v_\tau|^2 \rho_{\tau}\,dx dt + \frac{1}{2}\,\int_0^{n\,\tau} \int_{\mathbb{R}^N} |\widetilde{v}_\tau|^2\,\widetilde{\rho}_\tau\,dx dt + \mathcal{F}_{s,p}(\rho_\tau(n\,\tau)) \le \mathcal{F}_{s,p}(\rho^0),
\end{equation}
for every $n \in \mathbb{N}$ and $\tau > 0$.
We also have
\begin{equation} \label{dg-interpol2}
\MMM	W_2^2(\widetilde{\rho}_\tau(t), \rho_{\tau}(t)) \le 4\,\tau\,(\mathcal{F}_{s,p}(\rho^0)-\inf_{\mathcal Y_{M,2}}\mathcal F_{s,p}), \quad \mbox{ for } t \in [0, +\infty).  \KKK
\end{equation}
\begin{proof}
By the same arguments of Proposition \ref{prop:improved_p_minore_2}, Proposition \ref{prop:improved_p_maggiore2} and Proposition \ref{prop:improved3},  and by Lemma \ref{lm:el_forte}, we infer that $\widetilde{\rho}_{\tau}(t)^{m-1} \in \dot{W}^{1,2}(\mathbb{R}^N)$ for every $t > 0$ and 
\begin{equation} \label{dg-interpol-1}
	\begin{split}
		\int |\widetilde{v}_\tau|^2\,\widetilde{\rho}_{\tau}\,dx = \frac{1}{(t-(k-1)\,\tau)^2}\,W^2_2\left(\widetilde{\rho}_\tau(t), \rho^{k-1}_\tau(t)\right), \quad t \in ((k-1)\,\tau, k\,\tau],\,\, k \ge 1.
	\end{split}
\end{equation}
Moreover, by arguing as in the  the proof \cite[Lemma 3.2.2]{AGS} and since $\rho^k_\tau(t) = \widetilde{\rho}_\tau(k\,\tau)$ for $t \in ((k-1)\,\tau, k\,\tau]$, we infer that 
\begin{equation*}
	\frac{1}{2}\,\frac{W^2_2(\rho^k_\tau, \rho^{k-1}_\tau)}{\tau} + \frac{1}{2}\,\int_{(k-1)\,\tau}^{k\,\tau} \frac{W^2_2(\widetilde{\rho}_\tau(t), \rho^{k-1}_\tau)}{(t - (k-1)\,\tau)^2}\,dt \le \mathcal{F}_{s,p}(\rho^{k-1}_\tau) - \mathcal{F}_{s,p}(\rho^k_\tau),
\end{equation*}  
for every $k \ge 1$. By summing over $k = 1, \ldots, n$ and by recalling \eqref{dissipation}-\eqref{dg-interpol-1}, we get \eqref{ineq:discrete-energy}. Under our assumptions, the functional $\mathcal{F}_{s,p}$ is bounded from below, therefore \eqref{dg-interpol2} eventually follows by \cite[Remark 3.2.3]{AGS}.
\end{proof}
\end{proposition} 
\begin{theorem}\label{th:edi}
\MMM Assume that either  \eqref{A2} or   \eqref{A3} holds. 
Let the vanishing sequence $(\tau_n)_{n\in\mathbb N}$, the sequence of discrete solutions $(\rho_{\tau_n})_{n\in\mathbb N}$ and  $\rho\in AC^2_{loc}([0,+\infty);W_2)\cap L^\infty((0,+\infty);L^m(\mathbb R^N))$ be as in {\rm Proposition \ref{prop:costante_a_tratti}}.
Then $\rho$ satisfies 
\begin{equation*}
\mathcal{F}_{s,p}(\rho(t)) + \int_0^T \int_{\mathbb{R}^N} |v(t)|^2 \rho(t)\,dx\,dt \le \mathcal{F}_{s,p}(\rho^0), \quad \mbox{ for every } T > 0,
\end{equation*}
where we have set 
\begin{equation*}
v(t):= \frac{m}{m-1}\,\nabla \rho(t)^{m-1} - \chi\,\nabla \mathcal{K}_{s,p}(\rho(t)), \quad t \ge 0. 
\end{equation*}
\end{theorem}
\begin{proof}
\MMM
We need to pass to the limit in \eqref{ineq:discrete-energy}, along the sequence $(\tau_n)_{n\in\mathbb N}$ provided by Proposition \ref{prop:costante_a_tratti} and Theorem \ref{lm:forte}, with $N=\lceil T/\tau_n\rceil$. For every $T>0$, we have
\[\mathcal F_{s,p}(\rho(T))\le \liminf_{n\to\infty}\mathcal F_{s,p}(\rho_{\tau_n}(T))=\liminf_{n\to\infty}\mathcal F_{s,p}(\rho_{\tau_n}(N\tau_n))\]
which is shown as done in the proof of Proposition \ref{prop:existence}, having observed that we have the narrow convergence from Proposition \ref{prop:costante_a_tratti},  the weak $L^m(\mathbb R^N)$ convergence  from the uniform bounds \eqref{seconda_stima_min_mov}-\eqref{ter_stima_min_mov}, and the uniform boundedness of second moments from \eqref{momenti}.
Since $\mathcal F_{s,p}(\rho_{\tau}(t))$ is uniformly bounded from below on $[0,T]$,  from \eqref{ineq:discrete-energy} we deduce that both
\[
\int_0^{T} \int_{\mathbb{R}^N} |v_{\tau_n}(t)|^2 \rho_{\tau_n}(t)\,dx\, dt\quad{\mbox{ and }}\quad  \,\int_0^{T} \int_{\mathbb{R}^N} |\widetilde{v}_{\tau_n}(t)|^2\,\widetilde{\rho}_{\tau_n}(t)\,dx\, dt
\] 
are uniformly bounded with respect to $n$. 
We then pass to the limit in \eqref{ineq:discrete-energy} obtaining
\[
\mathcal F_{s,p}(\rho(T))+\frac12\int_0^{T} \int_{\mathbb{R}^N} |w|^2 \,dx dt + \frac{1}{2}\,\int_0^{T} \int_{\mathbb{R}^N} |\widetilde{w}|^2\,dx dt\le \mathcal F_{s,p}(\rho^0),
\] 
where $w$ (resp. $\widetilde w$) is the weak $L^2((0,T)\times\mathbb R^N)$ limit of $\sqrt{\rho_{\tau_n}}v_{\tau_n}$ (resp. of $\sqrt{\widetilde\rho_{\tau_n}}\,\widetilde v_{\tau_n}$).
We are left to identify both $w$  and $\widetilde w$ with $\sqrt\rho\,v$. This is already done for $w$, since by considering $v_{\tau_n}$ from \eqref{vv}, we already have the weak $L^2((0,T)\times\mathbb R^N)$ convergence of $v_{\tau_n}$ to $v$ from \eqref{lista}, together with $\rho_{\tau_n}\to\rho$ strongly in $L^2((0,T)\times\mathbb R^N)$, still from \eqref{lista}, so that $\sqrt{\rho_{\tau_n}}\to\sqrt\rho$ strongly in $L^2_{loc}((0,T)\times\mathbb R^N)$. Thus by weak vs strong convergence we have indeed $\sqrt{\rho_{\tau_n}}v_{\tau_n}\to \sqrt\rho v$ in $\mathcal D'((0,T)\times\mathbb R^N)$ and so $w=\sqrt\rho v$.

Let us now identify $\widetilde w$. Since $\tilde \rho_{\tau_n}(t)$ for $t\in((k-1)\tau_n,k\tau_n)$ is defined by means of \eqref{de-giorgi-interpolant}, it satisfies   
similar estimates as the ones of  Proposition \ref{prop:improved_p_minore_2} and Proposition \ref{prop:improved3},  having the form
\[
\frac1{2(m-1)}\int_{\mathbb R^N}|\nabla\widetilde\rho_{\tau_n}(t)^{m-1}|^2\,dx\le \frac{\mathcal G_m(\rho_{\tau}^{k-1})-\mathcal G_m(\widetilde{\rho}_{\tau_n}(t))}{t-(k-1)\tau_n}+C_*,	
\]
where $C_*$ is a constant only depending on $N,m,M,\chi,s,p $ and $\|\rho^0\|_m$, obtained by also considering the usual uniform bounds of $L^m$ norms. By setting $\rho_{\tau_n}(t)=\rho^0$ if $t<0$, we deduce
\[
\mathcal G_m(\widetilde{\rho}_{\tau_n}(t))\le \mathcal G_m(\rho_{\tau_n}(t-\tau_n))+\tau C_*,
\]
and integrating in time entails, recalling the definition of $\mathcal G_m$ from \eqref{defi_functional_G},
\begin{equation}\label{gm>2}
\frac{1}{m-2}\int_0^T\int_{\mathbb R^N}\widetilde{\rho}_{\tau_n}(t)^{m-1}\,dx\,dt\le T\tau C_*+\frac{1}{m-2}\int_0^T\int_{\mathbb R^d}\rho_{\tau_n}(t)^{m-1}\,dx\,dt\qquad \mbox{if $m>2$},
\end{equation}
\begin{equation}\label{gm=2}
\int_0^T\int_{\mathbb R^N}\widetilde{\rho}_{\tau_n}(t)\log\widetilde{\rho}_{\tau_n}(t)\,dx\,dt\le T\tau C_*+\int_0^T\int_{\mathbb R^d}\rho_{\tau_n}(t)\log\rho_{\tau_n}(t)\,dx\,dt\qquad \mbox{if $m=2$}.
\end{equation}
If $m>2$,
the  uniform bound on $L^m((0,T);\mathbb R^N)$ norms of $\widetilde{\rho}_{\tau_n}$ entails that $\widetilde {\rho}_{\tau_n}$ weakly converge to $\rho$ in $L^{m-1}((0,T)\times\mathbb R^N)$, while \eqref{gm>2} entails
\begin{equation*}\begin{aligned}
	\int_0^T\int_{\mathbb R^N}{\rho}(t)^{m-1}\,dx\,dt&\le \liminf_{n\to\infty}\int_0^T\int_{\mathbb R^N}\widetilde{\rho}_{\tau_n}(t)^{m-1}\,dx\,dt\\&=\limsup_{n\to+\infty}\int_0^T\int_{\mathbb R^N}{\rho}_{\tau_n}(t)^{m-1}\,dx\,dt= \int_0^T\int_{\mathbb R^N}{\rho}(t)^{m-1}\,dx\,dt,
	\end{aligned}\end{equation*}
	where the last equality is due to the strong $L^{m-1}((0,T)\times\mathbb R^N)$ convergence of $\rho_{\tau_n}$ to $\rho$ provided by Theorem \ref{lm:forte} (that gives strong $L^2$ convergence to be combined with boundedness of $L^m$ norms). 
	Else if $m=2$,  using \eqref{gm=2}, the narrow convergence and the uniform bound on second moments, we can apply \cite[Lemma 7]{PRV}
	and deduce that $\widetilde\rho_{\tau_n}$ strongly converge to $\rho$ in $L^1((0,T);\mathbb R^N)$. We observe that \cite[Lemma 7]{PRV} requires convergence of the second moments, but in order to treat the logarithmic entropy the argument works with the convergence of logarithmic moments only (enforced by the bound on second moments).

	In both cases $m=2$ and $m>2$, using the bound on $L^m$ norms we conclude the strong  $L^{r}((0,T)\times\mathbb R^N)$  converge of $\widetilde{\rho}_{\tau_n}$ to $\rho$, for every $1<r<m$, and the strong $L^1_{loc}((0,T)\times\mathbb R^N)$ convergence as well. In particular, 	$\widetilde{\rho}_{\tau_n}\to\rho$ strongly in $L^{(p_s^*)'}(\mathbb R^N)$, so that by applying \eqref{hardy} twice we obtain that $\mathcal K_{s,p}(\widetilde\rho_{\tau_n})\to\mathcal K_{s,p}(\rho)$ strongly in $L^{p_s^*}(\mathbb R^N)$. As a consequence, the space-time distributional limit of $\nabla\mathcal K_{s,p}(\widetilde\rho_{\tau_n})$ is $\nabla\mathcal K_{s,p}(\rho)$.
	But we have by Lemma \ref{lm:case_p_minore2} and Lemma \ref{lm:gradient3}, and by the uniform bound on $L^m$ norms, that $\int_0^T\|\nabla \mathcal K_{s,p}(\widetilde\rho_{\tau_n}(t))\|_2^2\,dt
	\le \tilde C
	$
	for a suitable constant $\tilde C$ (depending on $M,N,s,p,\chi,m$ and $\|\rho^0\|_m$), thus $\nabla\mathcal K_{s,p}(\widetilde\rho_{\tau_n})$ weakly converge to $\nabla\mathcal K_{s,p}(\rho)$ in $L^{2}((0,T)\times\mathbb R^N)$.
	Since $\widetilde\rho_{\tau_n}\to\rho$ strongly in $L^1_{loc}((0,T)\times\mathbb R^N)$ we have $\sqrt{\widetilde\rho_{\tau_n}}\to\sqrt\rho$ strongly in $L^2_{loc}((0,T)\times\mathbb R^N)$, and thus finally $\sqrt{\widetilde\rho_{\tau_n}}\,\nabla\mathcal K_{s,p}(\widetilde\rho_{\tau_n})$ converge to $\sqrt\rho\,\mathcal K_{s,p}(\rho)$ in $\mathcal D'((0,T)\times\mathbb R^N)$, by weak vs strong convergence. 
	Then, since $\widetilde\rho_{\tau_n}^{\ m-1/2}\to\rho^{\ m-1/2}$ strongly in $L^1((0,T)\times\mathbb R^N)$, from the identity $$\sqrt{\widetilde\rho}\,\widetilde\xi_{\tau_n}=\frac{m-1}{m-1/2}\nabla\widetilde\rho_{\tau_n}^{\ m-1/2}-\chi\sqrt{\widetilde\rho_{\tau_n}}\nabla\mathcal K_{s,p}(\widetilde\rho_{\tau_n})$$
	we my pass to the distributional limit and obtain
	\[
	\widetilde w=\frac{m-1}{m-1/2}\nabla\rho^{ m-1/2}-\chi\sqrt{\rho}\,\nabla\mathcal K_{s,p}(\rho)=\frac m{m-1}\sqrt\rho\,\nabla \rho^{m-1}-\chi\sqrt\rho\,\nabla\mathcal K_{s,p}(\rho)=\sqrt\rho \,v
	\]
	thus concluding the proof.
	\KKK
\end{proof}

\MMM
\begin{proof}[{\rm\bf Proof of  Theorem \ref{mainth}}]
Existence of discrete minimizers is shown in Proposition \ref{prop:existence}. The pointwise narrow convergence to a $AC^2_{loc}$ curve, which is a very standard minimizing movement property, is obtained in Proposition \ref{prop:costante_a_tratti}. The other convergence properties from {\bf (ii)} to {\bf (v)} are given by Theorem \ref{lm:forte}.  If we multiply 
\eqref{tothelimit}
by a test function $\eta\in C_c^\infty((0,T))$ and integrate on $(0,T)$, the left hand side converges to $\int_0^T\int_{\mathbb R^N}\eta'(t)\varphi(x)\,\rho(t,x)\,dx\,dt$ by a standard JKO scheme argument, see \cite[Theorem 11.1.16]{AGS}, see also \cite{HMVV}; on the other hand, the right hand side easily  passes to the desired limit thanks to the already obtained convergence proprties, and this proves {\bf (vi)}. Eventually, assuming either \eqref{A2} or \eqref{A3}, the energy dissipation inequality \eqref{edi} is proven in Theorem \ref{th:edi}
\end{proof}

\KKK
\subsection{The limit as $s \searrow 0$.}
For $s \searrow 0$, the evolution model \eqref{ivp} becomes formally the forward-backward diffusion equation
\begin{equation} \label{formal-limit}
\partial_t \rho = \Delta \rho^m - \frac{\chi}{p} \Delta \rho^{p'},
\end{equation}
see \cite[Section 6]{boz_main}. In the case $m=p=2$, we can now prove the second main result.
\begin{proof}[{\rm \bf Proof of  Theorem \ref{cor:main}}]
\MMM
We consider any sequence $(s_n)_{n\in\mathbb N}\subset(0,1/2)$ and any corresponding sequence $(\rho_n)_{n\in\mathbb N}$  of solutions to \eqref{ivp} with $s=s_n$ (as provided by Theorem \ref{mainth}). 
We check that the sequence $(\rho_n)_n$ admits limit points in the strong $L^2((0,T)\times\mathbb R^N)$ topology and that any limit point is narrowly continuous with values in $\mathcal Y_{M,2}$ and with initial value $\rho^0$, and solves the porous medium equation \eqref{formal-limit} in the sense of distributions. The uniqueness of the solution to the Cauchy problem for the porous medium equation \eqref{formal-limit} shall imply convergence of the whole family $(\rho_s)_s$.

By taking into account \eqref{quarta_stima_min_mov}, Remark \ref{uniformremark} and Remark \ref{nuovounif} we obtain that the sequence $(\rho_n)_n$ is bounded in $L^2((0,T);W^{1,2}(\mathbb R^N))$. Second moments of $\rho_n$ are also uniformly bounded, see \eqref{momenti}. Since for each $n$, we have that $\rho_n(t)$ is for every $t\ge0$ the narrow limit of suitable discrete solutions $(\rho_n)_{\tau_m}(t)$ of the JKO scheme along a suitable vanishing sequence $(\tau_m)_m$, we pass to the limit in \eqref{equic0}, taking advantage of the narrow lower semicontinuity of the Wasserstein distance, and get
\[
W^2_2(\rho_n(t_2),\rho_n(t_1))\le 2 C(t_2-t_1)\qquad \mbox{for every $0\le t_1<t_2\le T$},
\]  
where the constant $C$ is independent of $n$. Indeed, as observed in Remark \ref{uniformremark}, the constant $C$ in \eqref{equic0} stays bounded as $s\to0$.
Therefore, we are in a position to apply the compactness result from \cite{RS}, as done in the proof of Theorem \ref{lm:forte}, to infer that along a not relabeled subsequence there is $\rho_n\to\rho$ in $L^2((0,T)\times\mathbb R^N)$ as $n\to\infty$, where $\rho$ is narrowly continuous and satisfies $\rho(0)=\rho^0$, and  also  that $\nabla\rho_n$ converges to $\nabla \rho$ weakly in $L^2((0,T)\times \mathbb R^N)$. An application of Proposition \ref{ultimo}  shows that $K_{s_n}\ast\rho_n\to\rho$ strongly in $L^2((0,T)\times\mathbb R^N)$. By Remark \ref{rmk:inferno}, we deduce that also $(\nabla K_{s_n}\ast\rho_n)_n$ is a uniformly bounded sequence in $L^2((0,T)\times \mathbb R^N)$, thus $\nabla K_{s_n}\ast\rho_n$ weakly converges to $\nabla\rho$ in $L^2((0,T)\times\mathbb R^N )$. Therefore, from 
\[\begin{aligned}
-\int_0^T\int_{\mathbb R^N}\varphi(x)\eta'(t)\rho_n(t,x)\,dx\,dt&=-\int_0^T\int_{\mathbb R^N}2\eta(t)\rho_n(t,x)\nabla\varphi(x)\cdot\nabla\rho_n(t,x)\,dx\,dt\\&\quad+\chi\int_0^T\int_{\mathbb R^N}\eta(t)\rho_n(t,x)\nabla\varphi(x)\nabla (K_{s_n}\ast\rho_n)(t,x)\,dx\,dt,
\end{aligned}\]
we can pass to the limit by weak vs strong convergence and obtain the desired result. 	\KKK
\end{proof}

\begin{ack}
	F.\, B. is supported by Funda\c{c}\~ao para a Ci\^encia e a Tecnologia (FCT),
	through national funds (FCT/MCTES, PIDDAC) relative to project UID/00208/2025 - IST-ID.
	\par
	F.\, B. is also member of the Gruppo
	Nazionale per l'Analisi Matematica, la Probabilit\`a e le loro
	Applicazioni (GNAMPA) of the Istituto Nazionale di Alta Matematica
	(INdAM) and partially funded by the INdAM-GNAMPA project ``{\it Problemi di
		ottimizzazione di forma in contesti anisotropi e non-locali\,}'', CUP:
	E53C25002010001.
	
	E.M. is member of the Gruppo
	Nazionale per l'Analisi Matematica, la Probabilit\`a e le loro
	Applicazioni (GNAMPA) of the Istituto Nazionale di Alta Matematica
	(INdAM), and 
	 partially supported by the 2026 INdAM-GNAMPA project ``{\it Modelli di aggregazione-diffusione con mobilit\`a non lineare: buona positura, comportamento asintotico}'',  CUP E53C25002010001.
\end{ack}

\end{document}